\documentclass[12pt]{article}
\usepackage{arxiv}
\usepackage{graphicx}
\usepackage{amsmath,amssymb,bm}
\usepackage{longtable,booktabs}
\usepackage[round]{natbib}
\usepackage{amsmath}
\usepackage{amssymb}
\usepackage{mathtools}
\usepackage{stackrel}
\usepackage{eqparbox}
\usepackage{nicefrac}
\usepackage{amsthm}
\usepackage{bbm}
\usepackage[
    colorlinks=true,
    linkcolor=blue,
    citecolor=blue,
    urlcolor=blue
]{hyperref}
\usepackage[nameinlink,capitalize]{cleveref}
\usepackage{caption}
\usepackage{orcidlink}
\numberwithin{equation}{section}
\newtheorem{theorem}{Theorem}[section]
\newtheorem{definition}[theorem]{Definition}
\newtheorem{corollary}[theorem]{Corollary}
\newtheorem{remark}[theorem]{Remark}
\newtheorem{lemma}[theorem]{Lemma}

\newtheorem{assumption}{Assumption}[section]
\AddToHook{env/definition/begin}{\crefalias{theorem}{definition}}
\AddToHook{env/corollary/begin}{\crefalias{theorem}{corollary}}
\AddToHook{env/remark/begin}{\crefalias{theorem}{remark}}
\AddToHook{env/lemma/begin}{\crefalias{theorem}{lemma}}
\AddToHook{env/proposition/begin}{\crefalias{theorem}{proposition}}
\AddToHook{env/conjecture/begin}{\crefalias{theorem}{conjecture}}

\usepackage{xcolor}

\usepackage{tikz}

\usetikzlibrary{
  arrows.meta,
  backgrounds,
  calc,
  decorations.pathreplacing,
  decorations.markings,
  fit,
  positioning,
  shapes.geometric,
  shapes.misc,
}

\colorlet{adjcol}{blue!55!black}
\colorlet{adjfill}{blue!10}
\colorlet{statecol}{orange!75!black}
\colorlet{statefill}{orange!12}
\colorlet{transfercol}{green!45!black}
\colorlet{skipcol}{black!45}
\colorlet{richcol}{violet!65!black}
\colorlet{richfill}{violet!8}
\colorlet{gridcol}{black!55}

\newif\iffegridDiagonals
\newif\iffegridFrame
\newif\iffegridField

\pgfkeys{
  /fegrid/.cd,
  level/.estore in=\fegridLevel,
  size/.estore in=\fegridSize,
  grid color/.estore in=\fegridGridColor,
  frame color/.estore in=\fegridFrameColor,
  face color/.estore in=\fegridFaceColor,
  field color/.estore in=\fegridFieldColor,
  grid width/.estore in=\fegridGridWidth,
  frame width/.estore in=\fegridFrameWidth,
  diagonals/.is if=fegridDiagonals,
  frame/.is if=fegridFrame,
  field/.is if=fegridField,
  no diagonals/.style={diagonals=false},
  no frame/.style={frame=false},
  no field/.style={field=false},
  level=2,
  size=1.6cm,
  grid color=gridcol,
  frame color=black!80,
  face color=white,
  field color=adjcol,
  grid width=0.18pt,
  frame width=0.5pt,
  diagonals=true,
  frame=true,
  field=false,
}

\tikzset{
  pics/fegrid/.style={
    code={%
      \pgfkeys{/fegrid/.cd,
        level=2, size=1.6cm, grid color=gridcol, frame color=black!80,
        face color=white, field color=adjcol, grid width=0.18pt,
        frame width=0.5pt, diagonals=true, frame=true, field=false,
        #1}%
      \pgfmathtruncatemacro{\fgN}{2^\fegridLevel}%
      \pgfmathtruncatemacro{\fgNd}{2*\fgN-1}%
      \colorlet{fgFaceC}{\fegridFaceColor}%
      \colorlet{fgGridC}{\fegridGridColor}%
      \colorlet{fgFrameC}{\fegridFrameColor}%
      \colorlet{fgFieldC}{\fegridFieldColor}%
      \begin{scope}[x={(\fegridSize,0pt)},y={(0pt,\fegridSize)},shift={(-0.5,-0.5)}]
        \fill[fgFaceC] (0,0) rectangle (1,1);
        \begin{scope}
          \clip (0,0) rectangle (1,1);
          \iffegridField
            \shade[inner color=fgFieldC!55,outer color=fgFieldC!3]
              (0.42,0.55) circle (0.62);
          \fi
          \begin{scope}[fgGridC,line width=\fegridGridWidth,line cap=round]
            \foreach \fgI in {0,...,\fgN}{%
              \pgfmathsetmacro{\fgT}{\fgI/\fgN}%
              \draw (\fgT,0) -- (\fgT,1);
              \draw (0,\fgT) -- (1,\fgT);
            }%
            \iffegridDiagonals
              \foreach \fgI in {1,...,\fgNd}{%
                \pgfmathsetmacro{\fgC}{(\fgI-\fgN)/\fgN}%
                \draw (\fgC-0.05,-0.05) -- (\fgC+1.05,1.05);
              }%
            \fi
          \end{scope}
        \end{scope}
        \iffegridFrame
          \draw[fgFrameC,line width=\fegridFrameWidth]
            (0,0) rectangle (1,1);
        \fi
        \coordinate (-south west) at (0,0);
        \coordinate (-south)      at (0.5,0);
        \coordinate (-south east) at (1,0);
        \coordinate (-west)       at (0,0.5);
        \coordinate (-center)     at (0.5,0.5);
        \coordinate (-east)       at (1,0.5);
        \coordinate (-north west) at (0,1);
        \coordinate (-north)      at (0.5,1);
        \coordinate (-north east) at (1,1);
      \end{scope}
    }
  },
  mesh tile/.style={xslant=0.55,yscale=0.52},
}

\newif\ifunetSkips
\newif\ifunetArrows
\newif\ifunetDecoder

\pgfkeys{
  /unet/.cd,
  levels/.estore in=\unetLevels,
  width/.estore in=\unetWidth,
  height/.estore in=\unetHeight,
  block/.estore in=\unetBlock,
  down color/.estore in=\unetDownColor,
  up color/.estore in=\unetUpColor,
  skip color/.estore in=\unetSkipColor,
  arrow color/.estore in=\unetArrowColor,
  skips/.is if=unetSkips,
  arrows/.is if=unetArrows,
  decoder/.is if=unetDecoder,
  encoder only/.style={decoder=false,skips=false},
  no skips/.style={skips=false},
  no arrows/.style={arrows=false},
}

\tikzset{
  pics/unet/.style={
    code={%
      \pgfkeys{/unet/.cd,
        levels=3, width=1.5cm, height=1.1cm, block=0.13,
        down color=adjcol, up color=statecol, skip color=skipcol,
        arrow color=transfercol, skips=true, arrows=true, decoder=true, #1}%
      \pgfmathtruncatemacro{\unLast}{\unetLevels-1}%
      \colorlet{unDownC}{\unetDownColor}%
      \colorlet{unUpC}{\unetUpColor}%
      \colorlet{unSkipC}{\unetSkipColor}%
      \colorlet{unArrowC}{\unetArrowColor}%
      \begin{scope}[x={(\unetWidth,0pt)},y={(0pt,\unetHeight)},
                    line width=0.4pt,rounded corners=0.2pt]
        \pgfmathsetmacro{\unStep}{(0.44-\unetBlock)/max(\unLast,1)}%
        \pgfmathsetmacro{\unDy}{1.0/\unetLevels}%
        \pgfmathsetmacro{\unBh}{0.55*\unDy}%
        \foreach \unI in {0,...,\unLast}{%
          \pgfmathsetmacro{\unXl}{-0.5+\unI*\unStep}
          \pgfmathsetmacro{\unY}{0.5-(\unI+0.5)*\unDy}
          \fill[unDownC!18,draw=unDownC]
            ({\unXl},{\unY-0.5*\unBh}) rectangle ({\unXl+\unetBlock},{\unY+0.5*\unBh});
          \ifunetDecoder
            \fill[unUpC!18,draw=unUpC]
              ({-\unXl-\unetBlock},{\unY-0.5*\unBh}) rectangle ({-\unXl},{\unY+0.5*\unBh});
          \fi
          \ifunetSkips
            \draw[unSkipC,line width=0.3pt,densely dotted]
              ({\unXl+\unetBlock},{\unY}) -- ({-\unXl-\unetBlock},{\unY});
          \fi
          \ifunetArrows
            \ifnum\unI<\unLast\relax
              \pgfmathsetmacro{\unYn}{\unY-\unDy}%
              \draw[unArrowC,line width=0.4pt,
                    -{Stealth[length=1.1mm,width=0.9mm]}]
                ({\unXl+0.5*\unetBlock},{\unY-0.5*\unBh}) --
                ({\unXl+\unStep+0.5*\unetBlock},{\unYn+0.5*\unBh});
              \ifunetDecoder
                \draw[unArrowC,line width=0.4pt,
                      -{Stealth[length=1.1mm,width=0.9mm]}]
                  ({-\unXl-\unStep-0.5*\unetBlock},{\unYn+0.5*\unBh}) --
                  ({-\unXl-0.5*\unetBlock},{\unY-0.5*\unBh});
              \fi
            \fi
          \fi
        }%
        \coordinate (-west)       at (-0.5,{0.5-0.5*\unDy});
        \coordinate (-east)       at (0.5,{0.5-0.5*\unDy});
        \coordinate (-north west) at (-0.5,0.5);
        \coordinate (-north east) at (0.5,0.5);
        \coordinate (-north)      at (0,0.5);
        \coordinate (-south)      at (0,-0.5);
        \coordinate (-center)     at (0,0);
      \end{scope}
    }
  },
}

\tikzset{
  adjstep/.style={
    draw=adjcol, fill=adjfill, rounded corners=1pt, line width=0.6pt,
    minimum height=7mm, minimum width=9mm, inner sep=1.5pt,
    font=\scriptsize, align=center,
  },
  statestep/.style={
    draw=statecol, fill=statefill, rounded corners=1pt, line width=0.6pt,
    minimum height=7mm, minimum width=9mm, inner sep=1.5pt,
    font=\scriptsize, align=center,
  },
  unetbox/.style={
    draw=richcol, fill=richfill, rounded corners=2pt, line width=0.7pt,
    inner sep=3pt,
  },
  sumnode/.style={
    draw=richcol, fill=white, circle, line width=0.6pt,
    inner sep=0pt, minimum size=4.2mm, font=\scriptsize,
  },
  flowarr/.style={-{Stealth[length=2mm,width=1.6mm]}, line width=0.6pt},
  adjarr/.style={flowarr, adjcol},
  statearr/.style={flowarr, statecol},
  transarr/.style={flowarr, transfercol, line width=0.75pt},
  skiparr/.style={flowarr, skipcol, densely dashed, line width=0.55pt},
  richarr/.style={flowarr, richcol, line width=0.7pt},
  lbl/.style={font=\scriptsize, inner sep=1.2pt},
  slbl/.style={font=\tiny, inner sep=1pt},
  levellbl/.style={font=\scriptsize, inner sep=1pt, align=center},
  panellbl/.style={font=\small\bfseries, inner sep=1pt},
  zoomframe/.style={draw=black!60, densely dashed, rounded corners=2pt,
    line width=0.6pt},
}
\usepackage{pgfplots}
\usepgfplotslibrary{groupplots}
\pgfplotsset{compat=1.18}
\definecolor{paperblue}{RGB}{31,119,180}
\pgfplotsset{colormap={paperViridis}{
rgb=(0.267004000,0.004874000,0.329415000);
rgb=(0.268510000,0.009605000,0.335427000);
rgb=(0.269944000,0.014625000,0.341379000);
rgb=(0.271305000,0.019942000,0.347269000);
rgb=(0.272594000,0.025563000,0.353093000);
rgb=(0.273809000,0.031497000,0.358853000);
rgb=(0.274952000,0.037752000,0.364543000);
rgb=(0.276022000,0.044167000,0.370164000);
rgb=(0.277018000,0.050344000,0.375715000);
rgb=(0.277941000,0.056324000,0.381191000);
rgb=(0.278791000,0.062145000,0.386592000);
rgb=(0.279566000,0.067836000,0.391917000);
rgb=(0.280267000,0.073417000,0.397163000);
rgb=(0.280894000,0.078907000,0.402329000);
rgb=(0.281446000,0.084320000,0.407414000);
rgb=(0.281924000,0.089666000,0.412415000);
rgb=(0.282327000,0.094955000,0.417331000);
rgb=(0.282656000,0.100196000,0.422160000);
rgb=(0.282910000,0.105393000,0.426902000);
rgb=(0.283091000,0.110553000,0.431554000);
rgb=(0.283197000,0.115680000,0.436115000);
rgb=(0.283229000,0.120777000,0.440584000);
rgb=(0.283187000,0.125848000,0.444960000);
rgb=(0.283072000,0.130895000,0.449241000);
rgb=(0.282884000,0.135920000,0.453427000);
rgb=(0.282623000,0.140926000,0.457517000);
rgb=(0.282290000,0.145912000,0.461510000);
rgb=(0.281887000,0.150881000,0.465405000);
rgb=(0.281412000,0.155834000,0.469201000);
rgb=(0.280868000,0.160771000,0.472899000);
rgb=(0.280255000,0.165693000,0.476498000);
rgb=(0.279574000,0.170599000,0.479997000);
rgb=(0.278826000,0.175490000,0.483397000);
rgb=(0.278012000,0.180367000,0.486697000);
rgb=(0.277134000,0.185228000,0.489898000);
rgb=(0.276194000,0.190074000,0.493001000);
rgb=(0.275191000,0.194905000,0.496005000);
rgb=(0.274128000,0.199721000,0.498911000);
rgb=(0.273006000,0.204520000,0.501721000);
rgb=(0.271828000,0.209303000,0.504434000);
rgb=(0.270595000,0.214069000,0.507052000);
rgb=(0.269308000,0.218818000,0.509577000);
rgb=(0.267968000,0.223549000,0.512008000);
rgb=(0.266580000,0.228262000,0.514349000);
rgb=(0.265145000,0.232956000,0.516599000);
rgb=(0.263663000,0.237631000,0.518762000);
rgb=(0.262138000,0.242286000,0.520837000);
rgb=(0.260571000,0.246922000,0.522828000);
rgb=(0.258965000,0.251537000,0.524736000);
rgb=(0.257322000,0.256130000,0.526563000);
rgb=(0.255645000,0.260703000,0.528312000);
rgb=(0.253935000,0.265254000,0.529983000);
rgb=(0.252194000,0.269783000,0.531579000);
rgb=(0.250425000,0.274290000,0.533103000);
rgb=(0.248629000,0.278775000,0.534556000);
rgb=(0.246811000,0.283237000,0.535941000);
rgb=(0.244972000,0.287675000,0.537260000);
rgb=(0.243113000,0.292092000,0.538516000);
rgb=(0.241237000,0.296485000,0.539709000);
rgb=(0.239346000,0.300855000,0.540844000);
rgb=(0.237441000,0.305202000,0.541921000);
rgb=(0.235526000,0.309527000,0.542944000);
rgb=(0.233603000,0.313828000,0.543914000);
rgb=(0.231674000,0.318106000,0.544834000);
rgb=(0.229739000,0.322361000,0.545706000);
rgb=(0.227802000,0.326594000,0.546532000);
rgb=(0.225863000,0.330805000,0.547314000);
rgb=(0.223925000,0.334994000,0.548053000);
rgb=(0.221989000,0.339161000,0.548752000);
rgb=(0.220057000,0.343307000,0.549413000);
rgb=(0.218130000,0.347432000,0.550038000);
rgb=(0.216210000,0.351535000,0.550627000);
rgb=(0.214298000,0.355619000,0.551184000);
rgb=(0.212395000,0.359683000,0.551710000);
rgb=(0.210503000,0.363727000,0.552206000);
rgb=(0.208623000,0.367752000,0.552675000);
rgb=(0.206756000,0.371758000,0.553117000);
rgb=(0.204903000,0.375746000,0.553533000);
rgb=(0.203063000,0.379716000,0.553925000);
rgb=(0.201239000,0.383670000,0.554294000);
rgb=(0.199430000,0.387607000,0.554642000);
rgb=(0.197636000,0.391528000,0.554969000);
rgb=(0.195860000,0.395433000,0.555276000);
rgb=(0.194100000,0.399323000,0.555565000);
rgb=(0.192357000,0.403199000,0.555836000);
rgb=(0.190631000,0.407061000,0.556089000);
rgb=(0.188923000,0.410910000,0.556326000);
rgb=(0.187231000,0.414746000,0.556547000);
rgb=(0.185556000,0.418570000,0.556753000);
rgb=(0.183898000,0.422383000,0.556944000);
rgb=(0.182256000,0.426184000,0.557120000);
rgb=(0.180629000,0.429975000,0.557282000);
rgb=(0.179019000,0.433756000,0.557430000);
rgb=(0.177423000,0.437527000,0.557565000);
rgb=(0.175841000,0.441290000,0.557685000);
rgb=(0.174274000,0.445044000,0.557792000);
rgb=(0.172719000,0.448791000,0.557885000);
rgb=(0.171176000,0.452530000,0.557965000);
rgb=(0.169646000,0.456262000,0.558030000);
rgb=(0.168126000,0.459988000,0.558082000);
rgb=(0.166617000,0.463708000,0.558119000);
rgb=(0.165117000,0.467423000,0.558141000);
rgb=(0.163625000,0.471133000,0.558148000);
rgb=(0.162142000,0.474838000,0.558140000);
rgb=(0.160665000,0.478540000,0.558115000);
rgb=(0.159194000,0.482237000,0.558073000);
rgb=(0.157729000,0.485932000,0.558013000);
rgb=(0.156270000,0.489624000,0.557936000);
rgb=(0.154815000,0.493313000,0.557840000);
rgb=(0.153364000,0.497000000,0.557724000);
rgb=(0.151918000,0.500685000,0.557587000);
rgb=(0.150476000,0.504369000,0.557430000);
rgb=(0.149039000,0.508051000,0.557250000);
rgb=(0.147607000,0.511733000,0.557049000);
rgb=(0.146180000,0.515413000,0.556823000);
rgb=(0.144759000,0.519093000,0.556572000);
rgb=(0.143343000,0.522773000,0.556295000);
rgb=(0.141935000,0.526453000,0.555991000);
rgb=(0.140536000,0.530132000,0.555659000);
rgb=(0.139147000,0.533812000,0.555298000);
rgb=(0.137770000,0.537492000,0.554906000);
rgb=(0.136408000,0.541173000,0.554483000);
rgb=(0.135066000,0.544853000,0.554029000);
rgb=(0.133743000,0.548535000,0.553541000);
rgb=(0.132444000,0.552216000,0.553018000);
rgb=(0.131172000,0.555899000,0.552459000);
rgb=(0.129933000,0.559582000,0.551864000);
rgb=(0.128729000,0.563265000,0.551229000);
rgb=(0.127568000,0.566949000,0.550556000);
rgb=(0.126453000,0.570633000,0.549841000);
rgb=(0.125394000,0.574318000,0.549086000);
rgb=(0.124395000,0.578002000,0.548287000);
rgb=(0.123463000,0.581687000,0.547445000);
rgb=(0.122606000,0.585371000,0.546557000);
rgb=(0.121831000,0.589055000,0.545623000);
rgb=(0.121148000,0.592739000,0.544641000);
rgb=(0.120565000,0.596422000,0.543611000);
rgb=(0.120092000,0.600104000,0.542530000);
rgb=(0.119738000,0.603785000,0.541400000);
rgb=(0.119512000,0.607464000,0.540218000);
rgb=(0.119423000,0.611141000,0.538982000);
rgb=(0.119483000,0.614817000,0.537692000);
rgb=(0.119699000,0.618490000,0.536347000);
rgb=(0.120081000,0.622161000,0.534946000);
rgb=(0.120638000,0.625828000,0.533488000);
rgb=(0.121380000,0.629492000,0.531973000);
rgb=(0.122312000,0.633153000,0.530398000);
rgb=(0.123444000,0.636809000,0.528763000);
rgb=(0.124780000,0.640461000,0.527068000);
rgb=(0.126326000,0.644107000,0.525311000);
rgb=(0.128087000,0.647749000,0.523491000);
rgb=(0.130067000,0.651384000,0.521608000);
rgb=(0.132268000,0.655014000,0.519661000);
rgb=(0.134692000,0.658636000,0.517649000);
rgb=(0.137339000,0.662252000,0.515571000);
rgb=(0.140210000,0.665859000,0.513427000);
rgb=(0.143303000,0.669459000,0.511215000);
rgb=(0.146616000,0.673050000,0.508936000);
rgb=(0.150148000,0.676631000,0.506589000);
rgb=(0.153894000,0.680203000,0.504172000);
rgb=(0.157851000,0.683765000,0.501686000);
rgb=(0.162016000,0.687316000,0.499129000);
rgb=(0.166383000,0.690856000,0.496502000);
rgb=(0.170948000,0.694384000,0.493803000);
rgb=(0.175707000,0.697900000,0.491033000);
rgb=(0.180653000,0.701402000,0.488189000);
rgb=(0.185783000,0.704891000,0.485273000);
rgb=(0.191090000,0.708366000,0.482284000);
rgb=(0.196571000,0.711827000,0.479221000);
rgb=(0.202219000,0.715272000,0.476084000);
rgb=(0.208030000,0.718701000,0.472873000);
rgb=(0.214000000,0.722114000,0.469588000);
rgb=(0.220124000,0.725509000,0.466226000);
rgb=(0.226397000,0.728888000,0.462789000);
rgb=(0.232815000,0.732247000,0.459277000);
rgb=(0.239374000,0.735588000,0.455688000);
rgb=(0.246070000,0.738910000,0.452024000);
rgb=(0.252899000,0.742211000,0.448284000);
rgb=(0.259857000,0.745492000,0.444467000);
rgb=(0.266941000,0.748751000,0.440573000);
rgb=(0.274149000,0.751988000,0.436601000);
rgb=(0.281477000,0.755203000,0.432552000);
rgb=(0.288921000,0.758394000,0.428426000);
rgb=(0.296479000,0.761561000,0.424223000);
rgb=(0.304148000,0.764704000,0.419943000);
rgb=(0.311925000,0.767822000,0.415586000);
rgb=(0.319809000,0.770914000,0.411152000);
rgb=(0.327796000,0.773980000,0.406640000);
rgb=(0.335885000,0.777018000,0.402049000);
rgb=(0.344074000,0.780029000,0.397381000);
rgb=(0.352360000,0.783011000,0.392636000);
rgb=(0.360741000,0.785964000,0.387814000);
rgb=(0.369214000,0.788888000,0.382914000);
rgb=(0.377779000,0.791781000,0.377939000);
rgb=(0.386433000,0.794644000,0.372886000);
rgb=(0.395174000,0.797475000,0.367757000);
rgb=(0.404001000,0.800275000,0.362552000);
rgb=(0.412913000,0.803041000,0.357269000);
rgb=(0.421908000,0.805774000,0.351910000);
rgb=(0.430983000,0.808473000,0.346476000);
rgb=(0.440137000,0.811138000,0.340967000);
rgb=(0.449368000,0.813768000,0.335384000);
rgb=(0.458674000,0.816363000,0.329727000);
rgb=(0.468053000,0.818921000,0.323998000);
rgb=(0.477504000,0.821444000,0.318195000);
rgb=(0.487026000,0.823929000,0.312321000);
rgb=(0.496615000,0.826376000,0.306377000);
rgb=(0.506271000,0.828786000,0.300362000);
rgb=(0.515992000,0.831158000,0.294279000);
rgb=(0.525776000,0.833491000,0.288127000);
rgb=(0.535621000,0.835785000,0.281908000);
rgb=(0.545524000,0.838039000,0.275626000);
rgb=(0.555484000,0.840254000,0.269281000);
rgb=(0.565498000,0.842430000,0.262877000);
rgb=(0.575563000,0.844566000,0.256415000);
rgb=(0.585678000,0.846661000,0.249897000);
rgb=(0.595839000,0.848717000,0.243329000);
rgb=(0.606045000,0.850733000,0.236712000);
rgb=(0.616293000,0.852709000,0.230052000);
rgb=(0.626579000,0.854645000,0.223353000);
rgb=(0.636902000,0.856542000,0.216620000);
rgb=(0.647257000,0.858400000,0.209861000);
rgb=(0.657642000,0.860219000,0.203082000);
rgb=(0.668054000,0.861999000,0.196293000);
rgb=(0.678489000,0.863742000,0.189503000);
rgb=(0.688944000,0.865448000,0.182725000);
rgb=(0.699415000,0.867117000,0.175971000);
rgb=(0.709898000,0.868751000,0.169257000);
rgb=(0.720391000,0.870350000,0.162603000);
rgb=(0.730889000,0.871916000,0.156029000);
rgb=(0.741388000,0.873449000,0.149561000);
rgb=(0.751884000,0.874951000,0.143228000);
rgb=(0.762373000,0.876424000,0.137064000);
rgb=(0.772852000,0.877868000,0.131109000);
rgb=(0.783315000,0.879285000,0.125405000);
rgb=(0.793760000,0.880678000,0.120005000);
rgb=(0.804182000,0.882046000,0.114965000);
rgb=(0.814576000,0.883393000,0.110347000);
rgb=(0.824940000,0.884720000,0.106217000);
rgb=(0.835270000,0.886029000,0.102646000);
rgb=(0.845561000,0.887322000,0.099702000);
rgb=(0.855810000,0.888601000,0.097452000);
rgb=(0.866013000,0.889868000,0.095953000);
rgb=(0.876168000,0.891125000,0.095250000);
rgb=(0.886271000,0.892374000,0.095374000);
rgb=(0.896320000,0.893616000,0.096335000);
rgb=(0.906311000,0.894855000,0.098125000);
rgb=(0.916242000,0.896091000,0.100717000);
rgb=(0.926106000,0.897330000,0.104071000);
rgb=(0.935904000,0.898570000,0.108131000);
rgb=(0.945636000,0.899815000,0.112838000);
rgb=(0.955300000,0.901065000,0.118128000);
rgb=(0.964894000,0.902323000,0.123941000);
rgb=(0.974417000,0.903590000,0.130215000);
rgb=(0.983868000,0.904867000,0.136897000);
rgb=(0.993248000,0.906157000,0.143936000)
}}
\pgfplotsset{colormap={paperRdBu}{
rgb=(0.019607843,0.188235294,0.380392157);
rgb=(0.023913879,0.196539792,0.391926182);
rgb=(0.028219915,0.204844291,0.403460208);
rgb=(0.032525952,0.213148789,0.414994233);
rgb=(0.036831988,0.221453287,0.426528258);
rgb=(0.041138024,0.229757785,0.438062284);
rgb=(0.045444060,0.238062284,0.449596309);
rgb=(0.049750096,0.246366782,0.461130334);
rgb=(0.054056132,0.254671280,0.472664360);
rgb=(0.058362168,0.262975779,0.484198385);
rgb=(0.062668205,0.271280277,0.495732411);
rgb=(0.066974241,0.279584775,0.507266436);
rgb=(0.071280277,0.287889273,0.518800461);
rgb=(0.075586313,0.296193772,0.530334487);
rgb=(0.079892349,0.304498270,0.541868512);
rgb=(0.084198385,0.312802768,0.553402537);
rgb=(0.088504421,0.321107266,0.564936563);
rgb=(0.092810458,0.329411765,0.576470588);
rgb=(0.097116494,0.337716263,0.588004614);
rgb=(0.101422530,0.346020761,0.599538639);
rgb=(0.105728566,0.354325260,0.611072664);
rgb=(0.110034602,0.362629758,0.622606690);
rgb=(0.114340638,0.370934256,0.634140715);
rgb=(0.118646674,0.379238754,0.645674740);
rgb=(0.122952710,0.387543253,0.657208766);
rgb=(0.127258747,0.395847751,0.668742791);
rgb=(0.132026144,0.403460208,0.676278354);
rgb=(0.137254902,0.410380623,0.679815456);
rgb=(0.142483660,0.417301038,0.683352557);
rgb=(0.147712418,0.424221453,0.686889658);
rgb=(0.152941176,0.431141869,0.690426759);
rgb=(0.158169935,0.438062284,0.693963860);
rgb=(0.163398693,0.444982699,0.697500961);
rgb=(0.168627451,0.451903114,0.701038062);
rgb=(0.173856209,0.458823529,0.704575163);
rgb=(0.179084967,0.465743945,0.708112265);
rgb=(0.184313725,0.472664360,0.711649366);
rgb=(0.189542484,0.479584775,0.715186467);
rgb=(0.194771242,0.486505190,0.718723568);
rgb=(0.200000000,0.493425606,0.722260669);
rgb=(0.205228758,0.500346021,0.725797770);
rgb=(0.210457516,0.507266436,0.729334871);
rgb=(0.215686275,0.514186851,0.732871972);
rgb=(0.220915033,0.521107266,0.736409073);
rgb=(0.226143791,0.528027682,0.739946175);
rgb=(0.231372549,0.534948097,0.743483276);
rgb=(0.236601307,0.541868512,0.747020377);
rgb=(0.241830065,0.548788927,0.750557478);
rgb=(0.247058824,0.555709343,0.754094579);
rgb=(0.252287582,0.562629758,0.757631680);
rgb=(0.257516340,0.569550173,0.761168781);
rgb=(0.262745098,0.576470588,0.764705882);
rgb=(0.274894271,0.584159938,0.768858131);
rgb=(0.287043445,0.591849289,0.773010381);
rgb=(0.299192618,0.599538639,0.777162630);
rgb=(0.311341792,0.607227989,0.781314879);
rgb=(0.323490965,0.614917339,0.785467128);
rgb=(0.335640138,0.622606690,0.789619377);
rgb=(0.347789312,0.630296040,0.793771626);
rgb=(0.359938485,0.637985390,0.797923875);
rgb=(0.372087659,0.645674740,0.802076125);
rgb=(0.384236832,0.653364091,0.806228374);
rgb=(0.396386005,0.661053441,0.810380623);
rgb=(0.408535179,0.668742791,0.814532872);
rgb=(0.420684352,0.676432141,0.818685121);
rgb=(0.432833526,0.684121492,0.822837370);
rgb=(0.444982699,0.691810842,0.826989619);
rgb=(0.457131872,0.699500192,0.831141869);
rgb=(0.469281046,0.707189542,0.835294118);
rgb=(0.481430219,0.714878893,0.839446367);
rgb=(0.493579393,0.722568243,0.843598616);
rgb=(0.505728566,0.730257593,0.847750865);
rgb=(0.517877739,0.737946943,0.851903114);
rgb=(0.530026913,0.745636294,0.856055363);
rgb=(0.542176086,0.753325644,0.860207612);
rgb=(0.554325260,0.761014994,0.864359862);
rgb=(0.566474433,0.768704344,0.868512111);
rgb=(0.577393310,0.775009612,0.871972318);
rgb=(0.587081892,0.779930796,0.874740484);
rgb=(0.596770473,0.784851980,0.877508651);
rgb=(0.606459054,0.789773164,0.880276817);
rgb=(0.616147636,0.794694348,0.883044983);
rgb=(0.625836217,0.799615532,0.885813149);
rgb=(0.635524798,0.804536717,0.888581315);
rgb=(0.645213379,0.809457901,0.891349481);
rgb=(0.654901961,0.814379085,0.894117647);
rgb=(0.664590542,0.819300269,0.896885813);
rgb=(0.674279123,0.824221453,0.899653979);
rgb=(0.683967705,0.829142637,0.902422145);
rgb=(0.693656286,0.834063822,0.905190311);
rgb=(0.703344867,0.838985006,0.907958478);
rgb=(0.713033449,0.843906190,0.910726644);
rgb=(0.722722030,0.848827374,0.913494810);
rgb=(0.732410611,0.853748558,0.916262976);
rgb=(0.742099193,0.858669742,0.919031142);
rgb=(0.751787774,0.863590927,0.921799308);
rgb=(0.761476355,0.868512111,0.924567474);
rgb=(0.771164937,0.873433295,0.927335640);
rgb=(0.780853518,0.878354479,0.930103806);
rgb=(0.790542099,0.883275663,0.932871972);
rgb=(0.800230681,0.888196847,0.935640138);
rgb=(0.809919262,0.893118032,0.938408304);
rgb=(0.819607843,0.898039216,0.941176471);
rgb=(0.825451749,0.900807382,0.942252980);
rgb=(0.831295656,0.903575548,0.943329489);
rgb=(0.837139562,0.906343714,0.944405998);
rgb=(0.842983468,0.909111880,0.945482507);
rgb=(0.848827374,0.911880046,0.946559016);
rgb=(0.854671280,0.914648212,0.947635525);
rgb=(0.860515186,0.917416378,0.948712034);
rgb=(0.866359093,0.920184544,0.949788543);
rgb=(0.872202999,0.922952710,0.950865052);
rgb=(0.878046905,0.925720877,0.951941561);
rgb=(0.883890811,0.928489043,0.953018070);
rgb=(0.889734717,0.931257209,0.954094579);
rgb=(0.895578624,0.934025375,0.955171088);
rgb=(0.901422530,0.936793541,0.956247597);
rgb=(0.907266436,0.939561707,0.957324106);
rgb=(0.913110342,0.942329873,0.958400615);
rgb=(0.918954248,0.945098039,0.959477124);
rgb=(0.924798155,0.947866205,0.960553633);
rgb=(0.930642061,0.950634371,0.961630142);
rgb=(0.936485967,0.953402537,0.962706651);
rgb=(0.942329873,0.956170704,0.963783160);
rgb=(0.948173779,0.958938870,0.964859669);
rgb=(0.954017686,0.961707036,0.965936178);
rgb=(0.959861592,0.964475202,0.967012687);
rgb=(0.965705498,0.967243368,0.968089196);
rgb=(0.969088812,0.966474433,0.964936563);
rgb=(0.970011534,0.962168397,0.957554787);
rgb=(0.970934256,0.957862361,0.950173010);
rgb=(0.971856978,0.953556324,0.942791234);
rgb=(0.972779700,0.949250288,0.935409458);
rgb=(0.973702422,0.944944252,0.928027682);
rgb=(0.974625144,0.940638216,0.920645905);
rgb=(0.975547866,0.936332180,0.913264129);
rgb=(0.976470588,0.932026144,0.905882353);
rgb=(0.977393310,0.927720108,0.898500577);
rgb=(0.978316032,0.923414072,0.891118800);
rgb=(0.979238754,0.919108035,0.883737024);
rgb=(0.980161476,0.914801999,0.876355248);
rgb=(0.981084198,0.910495963,0.868973472);
rgb=(0.982006920,0.906189927,0.861591696);
rgb=(0.982929642,0.901883891,0.854209919);
rgb=(0.983852364,0.897577855,0.846828143);
rgb=(0.984775087,0.893271819,0.839446367);
rgb=(0.985697809,0.888965782,0.832064591);
rgb=(0.986620531,0.884659746,0.824682814);
rgb=(0.987543253,0.880353710,0.817301038);
rgb=(0.988465975,0.876047674,0.809919262);
rgb=(0.989388697,0.871741638,0.802537486);
rgb=(0.990311419,0.867435602,0.795155709);
rgb=(0.991234141,0.863129566,0.787773933);
rgb=(0.992156863,0.858823529,0.780392157);
rgb=(0.990772780,0.850519031,0.769780854);
rgb=(0.989388697,0.842214533,0.759169550);
rgb=(0.988004614,0.833910035,0.748558247);
rgb=(0.986620531,0.825605536,0.737946943);
rgb=(0.985236448,0.817301038,0.727335640);
rgb=(0.983852364,0.808996540,0.716724337);
rgb=(0.982468281,0.800692042,0.706113033);
rgb=(0.981084198,0.792387543,0.695501730);
rgb=(0.979700115,0.784083045,0.684890427);
rgb=(0.978316032,0.775778547,0.674279123);
rgb=(0.976931949,0.767474048,0.663667820);
rgb=(0.975547866,0.759169550,0.653056517);
rgb=(0.974163783,0.750865052,0.642445213);
rgb=(0.972779700,0.742560554,0.631833910);
rgb=(0.971395617,0.734256055,0.621222607);
rgb=(0.970011534,0.725951557,0.610611303);
rgb=(0.968627451,0.717647059,0.600000000);
rgb=(0.967243368,0.709342561,0.589388697);
rgb=(0.965859285,0.701038062,0.578777393);
rgb=(0.964475202,0.692733564,0.568166090);
rgb=(0.963091119,0.684429066,0.557554787);
rgb=(0.961707036,0.676124567,0.546943483);
rgb=(0.960322953,0.667820069,0.536332180);
rgb=(0.958938870,0.659515571,0.525720877);
rgb=(0.957554787,0.651211073,0.515109573);
rgb=(0.954555940,0.641753172,0.505728566);
rgb=(0.949942330,0.631141869,0.497577855);
rgb=(0.945328720,0.620530565,0.489427143);
rgb=(0.940715110,0.609919262,0.481276432);
rgb=(0.936101499,0.599307958,0.473125721);
rgb=(0.931487889,0.588696655,0.464975010);
rgb=(0.926874279,0.578085352,0.456824298);
rgb=(0.922260669,0.567474048,0.448673587);
rgb=(0.917647059,0.556862745,0.440522876);
rgb=(0.913033449,0.546251442,0.432372165);
rgb=(0.908419839,0.535640138,0.424221453);
rgb=(0.903806228,0.525028835,0.416070742);
rgb=(0.899192618,0.514417532,0.407920031);
rgb=(0.894579008,0.503806228,0.399769319);
rgb=(0.889965398,0.493194925,0.391618608);
rgb=(0.885351788,0.482583622,0.383467897);
rgb=(0.880738178,0.471972318,0.375317186);
rgb=(0.876124567,0.461361015,0.367166474);
rgb=(0.871510957,0.450749712,0.359015763);
rgb=(0.866897347,0.440138408,0.350865052);
rgb=(0.862283737,0.429527105,0.342714341);
rgb=(0.857670127,0.418915802,0.334563629);
rgb=(0.853056517,0.408304498,0.326412918);
rgb=(0.848442907,0.397693195,0.318262207);
rgb=(0.843829296,0.387081892,0.310111496);
rgb=(0.839215686,0.376470588,0.301960784);
rgb=(0.833679354,0.365397924,0.296732026);
rgb=(0.828143022,0.354325260,0.291503268);
rgb=(0.822606690,0.343252595,0.286274510);
rgb=(0.817070358,0.332179931,0.281045752);
rgb=(0.811534025,0.321107266,0.275816993);
rgb=(0.805997693,0.310034602,0.270588235);
rgb=(0.800461361,0.298961938,0.265359477);
rgb=(0.794925029,0.287889273,0.260130719);
rgb=(0.789388697,0.276816609,0.254901961);
rgb=(0.783852364,0.265743945,0.249673203);
rgb=(0.778316032,0.254671280,0.244444444);
rgb=(0.772779700,0.243598616,0.239215686);
rgb=(0.767243368,0.232525952,0.233986928);
rgb=(0.761707036,0.221453287,0.228758170);
rgb=(0.756170704,0.210380623,0.223529412);
rgb=(0.750634371,0.199307958,0.218300654);
rgb=(0.745098039,0.188235294,0.213071895);
rgb=(0.739561707,0.177162630,0.207843137);
rgb=(0.734025375,0.166089965,0.202614379);
rgb=(0.728489043,0.155017301,0.197385621);
rgb=(0.722952710,0.143944637,0.192156863);
rgb=(0.717416378,0.132871972,0.186928105);
rgb=(0.711880046,0.121799308,0.181699346);
rgb=(0.706343714,0.110726644,0.176470588);
rgb=(0.700807382,0.099653979,0.171241830);
rgb=(0.692272203,0.092272203,0.167704729);
rgb=(0.680738178,0.088581315,0.165859285);
rgb=(0.669204152,0.084890427,0.164013841);
rgb=(0.657670127,0.081199539,0.162168397);
rgb=(0.646136101,0.077508651,0.160322953);
rgb=(0.634602076,0.073817762,0.158477509);
rgb=(0.623068051,0.070126874,0.156632065);
rgb=(0.611534025,0.066435986,0.154786621);
rgb=(0.600000000,0.062745098,0.152941176);
rgb=(0.588465975,0.059054210,0.151095732);
rgb=(0.576931949,0.055363322,0.149250288);
rgb=(0.565397924,0.051672434,0.147404844);
rgb=(0.553863899,0.047981546,0.145559400);
rgb=(0.542329873,0.044290657,0.143713956);
rgb=(0.530795848,0.040599769,0.141868512);
rgb=(0.519261822,0.036908881,0.140023068);
rgb=(0.507727797,0.033217993,0.138177624);
rgb=(0.496193772,0.029527105,0.136332180);
rgb=(0.484659746,0.025836217,0.134486736);
rgb=(0.473125721,0.022145329,0.132641292);
rgb=(0.461591696,0.018454441,0.130795848);
rgb=(0.450057670,0.014763552,0.128950404);
rgb=(0.438523645,0.011072664,0.127104960);
rgb=(0.426989619,0.007381776,0.125259516);
rgb=(0.415455594,0.003690888,0.123414072);
rgb=(0.403921569,0.000000000,0.121568627)
}}

\newcommand{\bfkappa}{\ensuremath{\bm{\kappa}}}

\title{Multilevel-in-time neural networks for parametrized optimal control:\\construction and analysis}
\author{\mdseries Hendrik Kleikamp\thanks{IDea\_Lab, University of Graz, Leechgasse~34, 8010~Graz, Austria (\texttt{hendrik.kleikamp@uni-graz.at})}\ \ \orcidlink{0000-0003-1264-5941}\and Janina Enrica Schütte\thanks{Weierstrass Institute for Applied Analysis and Stochastics, Anton-Wilhelm-Amo-Straße~39, 10117~Berlin, Germany (\texttt{schuette@wias-berlin.de})}\ \ \orcidlink{0009-0000-9924-3229}}
\date{December 26, 2026}
\renewcommand{\shorttitle}{Multilevel-in-time neural networks for parametrized optimal control}

\begin{document}

\maketitle
\begingroup
\renewcommand{\thefootnote}{}
\footnotetext{Both authors contributed equally to this work.}
\endgroup

\begin{abstract}
\noindent We consider parametrized linear-quadratic optimal control problems with a penalization of the control energy and of the deviation from a target state at the final time.
The optimal control is uniquely determined by the adjoint state at the final time, which solves a parameter-dependent linear system involving the controllability Gramian.
Since solving this system for many parameter values is costly, neural networks can be applied to map parametric fields, such as the diffusion coefficient or the initial and target states, directly to the optimal final-time adjoint.
In this work, we provide the construction and expressivity analysis for such a convolutional neural network based on~U-Nets.
For the analysis, we approximate the solution of the linear system by Richardson iterations, each of which requires an application of the Gramian, i.e.~the solution of the adjoint equation backward and the state equation forward in time.
Unrolling explicit Euler steps of these equations yields a~U-Net, whose encoder corresponds to the adjoint and whose decoder corresponds to the state equation.
For parabolic problems, the smoothing of the adjoint backward in time allows for increasingly coarser spatial grids, which leads to the multilevel structure of the~U-Net.
For the heat equation with parametric diffusion coefficient, we realize all operations by convolutional layers and show that an accuracy of~$\varepsilon$ is achieved with~$\mathcal O(\varepsilon^{-1}\log^3(1/\varepsilon))$ network parameters, independently of the dimension of the parameter space.
\end{abstract}


\section{Introduction}
Surrogate models for parametric problems, such as partial differential equations or control problems with parameter-dependent diffusion coefficients or target states, based on neural networks became of increasing interest in the past years~\cite{hesthaven2018nonintrusive,lee2020model,fuhg2023deep,franco2023deep}.
Since in the context of parametric problems one is typically interested in multi-query scenarios, where the problem is solved for many different values of the parameter, training a neural network as a fast and accurate surrogate often leads to significant speedups over traditional methods, see for instance also~\cite{wang2019nonintrusive,kleikamp2026datadriven}.
However, appropriate theoretical approximation results for the chosen architectures are usually missing.
In this paper, we focus on a specific problem class (namely certain parametrized linear-quadratic optimal control problems) as well as a particular family of neural network architectures (U-Net type neural networks, see~\cite{ronneberger2015unet}), and derive an explicit neural network construction that is shown to be expressive enough to reach a prescribed tolerance in the approximation of the solution to the parametric optimal control problem.
\par
Recently, there have been several works dealing with surrogate modeling for parametric optimal control problems based on machine learning, see for instance~\cite{demo2023extended,verma2025neural,botteghi2024parametric,kleikamp2025greedy,kleikamp2024application} and in particular the review articles~\cite{lazar2022chapter,cerf2023combining}.
An approach to approximating parameter-to-adjoint maps with neural networks, was proposed in~\cite{kleikamp2026overcoming} and can be interpreted as an operator neural network (see~\cite{boulle2024chapter}). 
In the problem of interest to this work, we first identify the optimal adjoint at final time as uniquely determining the solution to the optimal control problem, see also~\cite{lazar2016greedy} for the first paper focussing on this perspective.
Obtaining the optimal final-time adjoint in a parametric setting requires solving a linear system of equations involving the parameter-dependent controllability~Gramian.
For high-dimensional control systems, coming for instance from the finite element discretization of a partial differential equation, assembling the~Gramian is prohibitively costly and also solving the linear system in a matrix-free manner comes at significant computational effort.
The neural network therefore aims to approximate the optimal adjoint at final time as a function of the parameter or parametric quantities such as the diffusion field or target state.
\par
The analysis we provide in this contribution relies on the idea of~\emph{algorithm unrolling}, see~\cite{monga2021algorithm} for a review article on this topic.
The main idea is to represent each part of the algorithm, used for computing the optimal final-time adjoint, as a suitable neural network.
Instead of requiring regularity assumptions on the solution mapping, as is necessary in many classical constructive neural network approximation results (see for instance~\cite{yarotsky2017error,guhring2019error,petersen2018optimal}), our analysis is based on classical error estimates from numerical analysis.
Such assumptions enter indirectly when investigating the approximability of the individual algorithmic components.
In the context of parametric partial differential equations, the authors in~\cite{kutyniok2021theoretical} proved an approximation result by constructing a neural network that approximates the reduced basis solution, including approximate matrix inverses based on the~Neumann series.
In~\cite{heiss2023multilevel,eigel2026multilevel} the analysis is based on Richardson iterations in a multigrid scheme in combination with a multilevel decomposition of the data.
We also refer to~\cite{alt2022connections}, where an overview of structural similarities between numerical methods (with particular focus on partial differential equations) and neural network architectures has been given.
\par
In this particular construction, we start by unrolling the~Richardson iteration that is used for solving a linear system of equations with the~Gramian matrix as linear operator.
The~Richardson iteration can be interpreted as a fixed point iteration for a suitable contraction.
Unrolling of fixed point iterations to construct operator networks has recently been discussed and analyzed in~\cite{feischl2025neural}, together with several applications.
Our analysis of this step makes use of Banach's fixed point theorem, see~\Cref{sec:RichardsonProofs}.
Within each~Richardson iteration, we need to approximate the application of the parameter-dependent controllability~Gramian to the iterates.
This application consists of solving two dynamical systems (corresponding to the adjoint and primal equations of the optimality system).
We make use of explicit Euler time stepping to approximate these dynamical systems and unroll the time steps as layers of our neural network.
Moreover, we are particularly interested in dissipative dynamics that exhibit smoothing behavior in time, such as the heat equation (see~\Cref{sec:applicationHeatEquation}).
The smoothing in time allows to employ multilevel finite element methods, which can be represented as~U-Net architectures, see~\cite{heiss2023multilevel,schuette2024multilevel,eigel2026multilevel}.
We here exploit the fact that parabolic evolution generates spatial regularity as time progresses and use this regularity to reduce spatial resolution during the evolution itself.
Combining the~Richardson iteration with the multilevel finite elements results in the concatenation of several~U-Nets, where the number of~U-Nets corresponds to the number of~Richardson iterations and the number of layers in each~U-Net corresponds to the number of time steps in the explicit Euler scheme.
The downsampling and upsampling in the~U-Net encoder and decoder parts correspond to the restriction and prolongation in multigrid finite element methods, respectively.
\par
In contrast to the previously mentioned approaches for stationary problems described in~\cite{alt2022connections,heiss2023multilevel,schuette2024multilevel,eigel2026multilevel} we make use of spatial multigrid finite element methods that transition to coarser or finer grids \emph{over time}.
The aforementioned references use multigrid methods for solving parametrized stationary problems by iteratively correcting on different levels.
In our construction, each time step is explicit and the operator is applied on different levels in different time steps.
We thus combine parabolic regularity with multigrid methods and representations thereof via convolutional neural networks and in particular~U-Net architectures to solve parametric optimal control problems.
\newline\newline
\noindent The paper is structured as follows: In~\Cref{sec:problemSetting} we introduce the parametric optimal control problem we consider throughout this work and summarize the corresponding optimality system.
We further show that the optimal control, state and adjoint can be characterized by the optimal adjoint at final time.
A high-level summary of the neural network approximation together with the motivation for the individual steps is given in~\Cref{sec:HighLevelDescription}.
Afterwards, we start our analysis in~\Cref{sec:Richardson} by focusing on the~Richardson iteration and corresponding error estimates.
The multilevel approximation of dynamical systems is then described on the level of finite elements in~\Cref{sec:MultilevelApproximation}.
Subsequently, neural networks are constructed in order to approximate the respective multilevel explicit Euler discretization.
\Cref{sec:NN} thus provides the neural network approximation theory representing the unrolled algorithms described before as convolutional neural network architectures.
We apply the developed theory to the example of a distributed control for the heat equation in~\Cref{sec:applicationHeatEquation}.
Finally, by means of some numerical experiments in~\Cref{sec:numerics}, we investigate whether an architecture that stacks multiple~U-Nets can yield improved accuracy of the approximation compared to a single~U-Net with the same total number of network parameters.
The paper finishes with a summary and an outlook to future work in~\Cref{sec:conclusion-outlook}.
\par
An overview of the notation used in the paper is provided in~\Cref{sec:notation}.

\section{Problem setting}\label{sec:problemSetting}
We consider the parametrized linear-quadratic optimal control problem
\begin{align}\label{eq:descriptorSystem}
    \min_{u} \; J_\mu(u)
    \quad \text{s.t.} \quad
    E\dot{x}_\mu(t) = \widetilde{A}_\mu x_\mu(t) + \widetilde{B}_\mu u(t),
    \qquad x_\mu(0) = x_\mu^0,
\end{align}
for some parameter~$\mu\in\mathcal{P}$ from a compact parameter set~$\mathcal{P}$, with~$\widetilde{A}_\mu\in\mathbb{R}^{N\times N}$, $\widetilde{B}_\mu\in\mathbb{R}^{N\times N_u}$, a symmetric positive definite matrix~$E\in\mathbb{R}^{N\times N}$ that does not depend on~$\mu$, and cost functional
\begin{align}
    J_\mu(u)
    =
    \frac{1}{2}
    \left[
        \alpha\left\|x_\mu(T)-x_\mu^T\right\|_E^2
        +
        \int_0^T \left\|u(t)\right\|_V^2\,\mathrm{d}t
    \right]
\end{align}
for~$\alpha>0$.
Here, $V\in\mathbb{R}^{N_u\times N_u}$ is symmetric positive definite, and~$\|x\|_E^2\coloneqq x^\top Ex$ for~$x\in\mathbb{R}^N$ and~$\|u\|_V^2\coloneqq u^\top Vu\in\mathbb{R}^{N_u}$.
Typically, \Cref{eq:descriptorSystem} arises from a finite element discretization in space, where~$E$ and~$V$ are mass matrices such that~$\|\cdot\|_E$ and~$\|\cdot\|_V$ are discrete~$L^2$-norms, see~\Cref{sec:applicationHeatEquation}.
The choice~$E=I$ and~$V=I$ leads to the Euclidean setting.
Hence, the space~$\mathbb{R}^N$ should here be interpreted as the space of coefficients of finite element functions.
Details are given in~\Cref{sec:levelwiseProjectedEulerIteration}.
\par
Since~$E$ is invertible, we define
\begin{align*}
    A_\mu\coloneqq E^{-1}\widetilde{A}_\mu
    \qquad\text{and}\qquad
    B_\mu\coloneqq E^{-1}\widetilde{B}_\mu,
\end{align*}
such that the state equation reads~$\dot{x}_\mu(t)=A_\mu x_\mu(t)+B_\mu u(t)$.
Throughout the paper, we equip~$\mathbb{R}^N$ with the inner product~$\langle x,y\rangle_E\coloneqq x^\top Ey$ and~$\mathbb{R}^{N_u}$ with~$\langle u,v\rangle_V\coloneqq u^\top Vv$.
Adjoints are taken with respect to these inner products, i.e.
\begin{align*}
    A_\mu^*\coloneqq E^{-1}A_\mu^\top E=E^{-1}\widetilde{A}_\mu^\top
    \qquad\text{and}\qquad
    B_\mu^*\coloneqq V^{-1}B_\mu^\top E=V^{-1}\widetilde{B}_\mu^\top
\end{align*}
satisfy~$\langle A_\mu x,y\rangle_E=\langle x,A_\mu^*y\rangle_E$ and~$\langle B_\mu u,x\rangle_E=\langle u,B_\mu^*x\rangle_V$ for all~$x,y\in\mathbb{R}^N$ and~$u\in\mathbb{R}^{N_u}$.
We further set~$C_\mu\coloneqq B_\mu B_\mu^*=E^{-1}\widetilde{B}_\mu V^{-1}\widetilde{B}_\mu^\top\in\mathbb{R}^{N\times N}$, which is self-adjoint and positive semidefinite with respect to~$\langle\cdot,\cdot\rangle_E$.
Unless stated otherwise, $\|\cdot\|_E$ also denotes the induced operator norm.
Finally, we denote by~$0<c_E\leq C_E$ the constants of the norm equivalence
\begin{align}\label{eq:normEquivalenceE}
    c_E\|x\|_2\leq\|x\|_E\leq C_E\|x\|_2
    \qquad\text{for all }x\in\mathbb{R}^N,
\end{align}
i.e.~$c_E^2$ and~$C_E^2$ are the smallest and largest eigenvalues of~$E$.
\par
Throughout the paper, we make the following assumption on the dynamics.
\begin{assumption}[Self-adjoint dissipative dynamics]\label{ass:selfAdjointDissipative}
    For every~$\mu\in\mathcal{P}$, the matrix~$\widetilde{A}_\mu$ is symmetric and negative definite.
\end{assumption}
Equivalently, $A_\mu$ is self-adjoint and negative definite with respect to~$\langle\cdot,\cdot\rangle_E$, i.e.~$A_\mu^*=A_\mu$ and~$\langle A_\mu x,x\rangle_E=x^\top\widetilde{A}_\mu x<0$ for all~$x\in\mathbb{R}^N\setminus\{0\}$.
In particular, $\|e^{A_\mu t}\|_E\leq1$ for all~$t\geq0$.
Nevertheless, we keep writing~$A_\mu^*$ for the operator of the adjoint dynamics in order to distinguish the state and adjoint equations, analogously to~$B_\mu$ and~$B_\mu^*$, and since the constructions below remain meaningful without~\Cref{ass:selfAdjointDissipative}.
\Cref{ass:selfAdjointDissipative} is satisfied, for instance, for finite element discretizations of parabolic problems with symmetric elliptic operators and homogeneous Dirichlet boundary conditions such as the heat equation in~\Cref{sec:applicationHeatEquation}.
It ensures that all propagators and time stepping schemes considered below are contractions, so that errors accumulate at most linearly in time, and it is the basis of the smoothing arguments and the energy (Ritz) projections that justify the spatial coarsening in time.
The construction of the neural networks in this paper does not rely on~\Cref{ass:selfAdjointDissipative}.
Without it, analogous error bounds can be derived with the trivial level sequence (no coarsening), but with constants that depend exponentially on~$T$ and the norms of~$A_\mu$.
\par
The associated optimality system is given by
\begin{align}
    \dot{x}_\mu^{\mathrm{opt}}(t)
    &=
    A_\mu x_\mu^{\mathrm{opt}}(t) + B_\mu u_\mu^{\mathrm{opt}}(t),
    \\
    -\dot{\varphi}_\mu^{\mathrm{opt}}(t)
    &=
    A_\mu^* \varphi_\mu^{\mathrm{opt}}(t),
    \\
    u_\mu^{\mathrm{opt}}(t)
    &=
    -B_\mu^* \varphi_\mu^{\mathrm{opt}}(t),
\end{align}
with boundary conditions
\begin{align}
    x_\mu^{\mathrm{opt}}(0) = x_\mu^0,
    \qquad
    \varphi_\mu^{\mathrm{opt}}(T)
    =
    \alpha(x_\mu^{\mathrm{opt}}(T)-x_\mu^T),
\end{align}
see for instance~\cite{kleikamp2025twostage}.
\par
The key observation is that the optimal state, adjoint, and control are already determined by the optimal \emph{final-time adjoint}~$\varphi_\mu^{\mathrm{opt}}(T)\in\mathbb{R}^N$.
We abbreviate~$p_\mu^{\mathrm{opt}}\coloneqq\varphi_\mu^{\mathrm{opt}}(T)$.
Hence, instead of learning the full control trajectory directly, we introduce a neural network
\begin{align}
    \mathcal{N}_{p^{\mathrm{opt}}} \colon \mathcal{P} \to \mathbb{R}^N,
    \qquad
    \mathcal{N}_{p^{\mathrm{opt}}}(\mu) \approx p_\mu^{\mathrm{opt}},
\end{align}
which predicts the optimal adjoint at final time.
\par
For a predicted final-time adjoint~$\mathcal{N}_{p^{\mathrm{opt}}}(\mu)$, we reconstruct the adjoint trajectory by solving
\begin{align}\label{eq:adjoint}
    -\dot{\varphi}_\mu(t)
    =
    A_\mu^* \varphi_\mu(t),
    \qquad
    \varphi(T) = \mathcal{N}_{p^{\mathrm{opt}}}(\mu).
\end{align}
The corresponding control is then defined through the stationarity condition
\begin{align*}
    u_\mu(t)
    =
    -B_\mu^* \varphi_\mu(t).
\end{align*}
Finally, the induced state trajectory is obtained from
\begin{align}\label{eq:primal}
    \dot{x}_\mu(t)
    =
    A_\mu x_\mu(t) + B_\mu u_\mu(t),
    \qquad
    x_\mu(0) = x_\mu^0.
\end{align}

The final-time adjoint satisfies the linear system
\begin{align}\label{eq:linearSys}
    \left(I + \alpha \Lambda_\mu\right)\varphi_\mu^{\mathrm{opt}}(T)
    =
    \alpha\left(e^{A_\mu T}x_\mu^0 - x_\mu^T\right),
\end{align}
where
\begin{align}\label{eq:lambdaDef}
    \Lambda_\mu
    =
    \int_0^T
    e^{A_\mu(T-s)}
    C_\mu
    e^{A_\mu^*(T-s)}
    \,\mathrm{d}s \in \mathbb{R}^{N\times N}
\end{align}
is the (parameter-dependent) controllability Gramian.
This follows from~$x_\mu^{\mathrm{opt}}(T)=e^{A_\mu T}x_\mu^0-\Lambda_\mu\varphi_\mu^{\mathrm{opt}}(T)$, which is obtained by inserting~$u_\mu^{\mathrm{opt}}(s)=-B_\mu^*e^{A_\mu^*(T-s)}\varphi_\mu^{\mathrm{opt}}(T)$ into the variation of constants formula, together with the terminal condition for~$\varphi_\mu^{\mathrm{opt}}$.
Since~$(e^{A_\mu t})^*=e^{A_\mu^*t}$ and~$C_\mu$ is self-adjoint and positive semidefinite, the controllability Gramian~$\Lambda_\mu$ is self-adjoint and positive semidefinite with respect to~$\langle\cdot,\cdot\rangle_E$.
Hence, the linear system possesses a unique solution and
\begin{align*}
    \left\|(I+\alpha\Lambda_\mu)^{-1}\right\|_E \leq 1.
\end{align*}
We further denote by
\begin{align*}
    \mathcal{M} \coloneqq \{\varphi_\mu^{\mathrm{opt}}(T):\mu\in\mathcal{P}\}
\end{align*}
the solution manifold of optimal final-time adjoints.
Moreover, we assume in the following that there exists an upper bound uniformly in~$\mu$ on the norms of the final-time adjoints, i.e.~there exists~$0<C_\mathcal{M}<\infty$ such that~$\left\|\varphi_\mu^{\mathrm{opt}}(T)\right\|_E\leq C_\mathcal{M}$ for all~$\mu\in\mathcal{P}$.
This assumption is fulfilled whenever the initial and target states are uniformly bounded, for instance if the mappings~$\mu\mapsto x_\mu^0$ and~$\mu\mapsto x_\mu^T$ are continuous, since~$\|e^{A_\mu T}\|_E\leq1$ by~\Cref{ass:selfAdjointDissipative} gives
\begin{align*}
    \lVert\varphi_\mu^{\mathrm{opt}}(T)\rVert_E &= \lVert(I+\alpha\Lambda_\mu)^{-1}\alpha(e^{A_\mu T}x_\mu^0-x_\mu^T)\rVert_E \leq \alpha\lVert(I+\alpha\Lambda_\mu)^{-1}\rVert_E\lVert e^{A_\mu T}x_\mu^0-x_\mu^T\rVert_E \\
    &\leq \alpha\bigl(\lVert x_\mu^0\rVert_E+\lVert x_\mu^T\rVert_E\bigr).
\end{align*}
Hence, we can choose
\begin{equation}\label{eq:CM}
    C_\mathcal{M} \coloneqq \alpha\sup_{\mu\in\mathcal{P}}\bigl(\lVert x_\mu^0\rVert_E+\lVert x_\mu^T\rVert_E\bigr) < \infty
\end{equation}
because~$\mathcal{P}$ is compact.
The uniform boundedness of the final-time adjoints then implies that~$\mathcal{M}$ is a bounded set contained in a ball with radius~$C_\mathcal{M}$ around the origin.
\par
In the following section we provide a high-level overview of the construction of our neural network.
The aim of the section is to make the upcoming approximation steps accessible and to put them into perspective of the final neural network architecture.

\section{Description of the neural network construction}\label{sec:HighLevelDescription}
The main goal of this paper is to construct a convolutional neural network that provides an approximation of the optimal final-time adjoint in a parametric setting up to an arbitrary prescribed tolerance.
The neural network takes as input spatially distributed, parametric fields such as diffusion and reaction coefficients or initial conditions and target states.
Below, we focus mainly on optimal control of the heat equation, discretized via first-order finite elements on a uniform triangular mesh of a rectangular domain.
Using the Lagrange finite element basis, any function from the finite element space can be represented by its function values at the grid nodes, which themselves can be arranged as a pixel image.
This motivates the application of convolutional neural network layers, originally developed for imaging applications.
The diffusion field~$\kappa_\mu$, the initial condition~$x_\mu^0$ and the target state~$x_\mu^T$, interpreted as functions in the finite element space and identified with their coefficient ``images'', will serve as neural network input and an approximation of the corresponding optimal final-time adjoint~$\varphi_\mu^{\mathrm{opt}}(T)$ will be the output of the network.
\par
In the theoretical analysis, our neural network will emulate a solver of the linear system in~\Cref{eq:linearSys} by approximating the following steps:
A Richardson iteration is used to solve the linear system.
Given a prescribed tolerance we aim to reach with the neural network approximation, we determine the respective number of Richardson iterations required.
Every iteration is then represented by the same convolutional neural network that approximates the iteration step.
Within a single step, primarily the application of the controllability Gramian~$\Lambda_\mu$ to a given input vector has to be approximated by a neural network.
To this end, we observe that this operator application can be approximated by employing a time stepping scheme for the adjoint and the primal dynamical systems in~\Cref{eq:adjoint,eq:primal}.
\par
In our derivation below we make use of the explicit Euler scheme to approximate~$\Lambda_\mu p$ for any vector~$p$ arising in the Richardson iteration.
The application of the controllability Gramian consists of two parts, the adjoint solve backwards in time and the primal solve forwards in time for the state.
Within the neural network, each step of the time stepping scheme is represented by its own layer.
The adjoint solve uses the current iterate of the Richardson iteration as terminal condition.
The primal solve, in contrast, starts from a zero initial condition and includes an additional forcing term determined by the adjoint state.
In the example of the heat equation, the adjoint equation is itself a heat equation and therefore leads to smoothing of the initial condition over time.
This observation motivates to transition progressively to coarser finite element meshes while solving the adjoint equation.
Since the regularity increases in time (starting from the final time), coarser meshes are sufficient for smaller times without significant losses in accuracy.
On the other hand, the state equation as part of the controllability Gramian starts from zero as initial condition, which leads to smooth solutions at the beginning of the time interval that can be represented on coarser finite element meshes.
Due to the time-dependent forcing term which is less regular for later times, the finite element mesh has to be refined while solving the state equation forward in time.
The backward-forward sweep for the controllability Gramian when considering the heat equation as underlying dynamics therefore exhibits a smoothing behavior that allows for grid coarsening and refinement at different time points.
\par
Convolutional layers with strided convolutions for down-sampling (combined with the mass matrix iterations described below) and transposed convolutions for up-sampling are used to represent this multigrid structure.
The~U-Net architecture as introduced in~\cite{ronneberger2015unet} also contains skip-connections that transfer information from the down-sampling path to the respective level in the up-sampling path.
In our case, the down-sampling part corresponds to solving the adjoint equation using an explicit Euler scheme with grid coarsening, whereas the up-sampling part approximates the process of solving the state equation with grid refinement.
The skip-connections therefore allow us to use the approximate adjoint trajectory from the down-sampling path for the forcing term in the up-sampling part.
In particular, the correspondence of the grid levels is taken into account by only allowing for skip-connections between layers on the same level.
As discussed above, the regularity required in the state equation matches the solution regularity of the adjoint equation at all times due to exponential smoothing in time of the heat equation.
\par
At this point, we briefly mention that all involved operations on the inputs have to be local operations that can be represented by the exact same convolution kernel independent of the spatial location.
This is required in order to be able to construct suitable convolutional layers representing the respective operations.
We will therefore restrict our attention to the inner nodes of our finite element grid.
Moreover, discretization of the heat equation using the vertical method of lines (i.e.~first discretizing in space) with finite elements requires solving with the mass matrix in each step -- even when using explicit Euler as time stepping scheme.
The same holds on the coarser levels, both for the finite element operators and for the restriction to a coarser grid, which is chosen as the~$L^2$-orthogonal projection.
Such a solve with the mass matrix constitutes a global operation that cannot be represented by a local convolution kernel.
In this work, we deal with this issue by also approximating the step of solving with the mass matrix by a Richardson iteration that only requires applications of the mass matrix (which can indeed be represented by a suitable convolution).
For the meshes considered here, the convergence rate of this iteration is independent of the mesh size.
\par
\begin{figure}[htbp]
    \centering
    \resizebox{\linewidth}{!}{
%


\newcommand{\stackednode}[4]{%
  \node[#1] (#2-c) at ($#3+(0.13,0.13)$) {};
  \node[#1] (#2-b) at ($#3+(0.065,0.065)$) {};
  \node[#1] (#2)   at #3 {#4};
}

\newcommand{\levelblock}[4]{%
  \stackednode{#1,text width=1.95cm,align=center,minimum height=1.05cm}{#2}{#3}{#4}}

\newcommand{\richstage}[2]{%
  \coordinate (br#2) at (#1,0);
  \node[sumnode] (sum#2) at ({#1+1.90},0) {$+$};
  \node[unetbox,minimum width=1.70cm,minimum height=1.30cm]
       (unet#2) at ({#1+0.95},-1.45) {};
  \pic at ({#1+0.95},-1.45) {unet={levels=3,width=1.32cm,height=0.96cm}};
  \node[slbl,below=1pt of unet#2,richcol] {$\mathcal{N}_\Lambda$};
  \draw[richarr] (br#2) -- (unet#2.north);
  \draw[richarr] (br#2) -- (sum#2.west);
  \draw[richarr] (br#2) -- node[slbl,above,richcol]
  {$1-\omega$} (sum#2.west);
  \draw[richarr] (unet#2.east) -| (sum#2.south);
  \draw[richarr] ({#1+1.90},1.25) -- (sum#2.north);
  \fill[richcol] (br#2) circle (1.15pt);
}

\begin{tikzpicture}[
    every node/.style={outer sep=0pt},
  ]


\node[panellbl,anchor=west] at (-0.9,2.40)
  {(a)~\normalfont Richardson iteration emulated by a chain of $k$ U-Nets};

\draw[decorate,decoration={brace,amplitude=4pt,raise=1pt},black!55]
  (12.55,1.60) -- (4.60,1.60);
\node[slbl,black!55,anchor=south] at (8.6,1.72)
  {shared weights:\;
   $\widetilde p^{(k+1)}=\widetilde p^{(k)}
     +\omega\bigl(\widetilde b_\mu-\widetilde p^{(k)}
     -\alpha\,\mathcal{N}_\Lambda(\widetilde p^{(k)})\bigr)$};

\foreach \ii/\cc in {0/adjcol,1/statecol,2/black!60}{
  \pic[mesh tile] at ({0.20*\ii},{0.42-0.34*\ii})
    {fegrid={level=3,size=1.05cm,field,field color=\cc,face color=white}};
}
\node[lbl,align=center,anchor=south] at (0.2,0.80)
  {$\bigl(\kappa_\mu,\,x_\mu^0,\,x_\mu^T\bigr)$};

\node[unetbox,minimum width=1.00cm,minimum height=1.30cm] (rhs) at (2.50,0) {};
\pic at (2.87,0) {unet={levels=3,width=1.32cm,height=0.96cm,encoder only}};
\node[slbl,below=1pt of rhs,richcol] {$\mathcal{N}_b$};
\draw[flowarr,black!65] (1.10,0) -- (rhs.west);

\draw[richarr,-] (rhs.north) -- (2.50,1.25) -- (12.55,1.25);
\node[slbl,above,richcol] at (3.60,1.26) {$\omega\widetilde b_\mu$};

\node[lbl,anchor=west] (pzero) at (3.55,0) {$\widetilde p^{(0)}$};

\richstage{4.60}{A}
\richstage{7.20}{B}
\richstage{10.65}{C}

\draw[richarr] (pzero.east) -- (brA);
\draw[richarr] (sumA.east) -- (brB);
\draw[richarr] (sumB.east) -- (9.60,0);
\node[lbl] at (9.90,0) {$\cdots$};
\draw[richarr] (10.20,0) -- (brC);
\draw[richarr] (sumC.east) -- (13.15,0);

\node[slbl,anchor=south west] at (6.74,0.04) {$\widetilde p^{(1)}$};
\node[slbl,anchor=south west] at (9.34,0.04) {$\widetilde p^{(2)}$};
\node[slbl,anchor=east,richcol] at (6.42,-0.45) {$-\alpha\omega$};

\pic[mesh tile] at (13.85,0.10)
  {fegrid={level=3,size=1.05cm,field,field color=richcol}};
\node[lbl,align=center,anchor=south] at (13.85,0.55)
  {$\widetilde p^{(k)}\approx\varphi_\mu^{\mathrm{opt}}(T)$};

\node[zoomframe,draw=richcol,line width=0.8pt,
      minimum width=1.78cm,minimum height=1.95cm] (zoomsrc) at (8.15,-1.55) {};

\begin{scope}[shift={(1.90,-5.40)}]

  \coordinate (bnw) at (-2.95,1.80);
  \coordinate (bne) at (13.20,1.80);
  \draw[zoomframe,draw=richcol] (-2.95,1.80) rectangle (13.20,-5.35);

  \node[panellbl,anchor=west] at (-2.80,1.35)
    {(b)~\normalfont Inside one U-Net: $\mathcal{N}_\Lambda\approx\Lambda_\mu$
     as a levelwise backward--forward sweep};

  \foreach \yy/\lev/\nm in {0/3/{V_L}, -1.9/2/{V_{L-1}}, -3.8/1/{V_{\ell_0}}}{
    \pic at (-1.30,\yy) {fegrid={level=\lev,size=0.95cm}};
    \node[levellbl,anchor=north] at (-1.30,{\yy-0.55}) {$\nm$};
  }
  \draw[transarr,-{Stealth[length=2mm]}] (-2.40,-0.45) -- (-2.40,-3.35);
  \node[slbl,rotate=90,anchor=south,transfercol] at (-2.55,-1.9)
    {coarser grids};

  \levelblock{adjstep}{adjL}{(1.30,0)}%
    {$I+\Delta t\,\mathcal{N}_{A_L^*}$}
  \levelblock{adjstep}{adjM}{(2.75,-1.9)}%
    {$I+\Delta t\,\mathcal{N}_{A_{L-1}^*}$}
  \levelblock{adjstep}{adjZ}{(4.20,-3.8)}%
    {$I+\Delta t\,\mathcal{N}_{A_{\ell_0}^*}$}

  \levelblock{statestep}{staZ}{(8.40,-3.8)}%
    {$I+\Delta t\,\mathcal{N}_{A_{\ell_0}}$\\[1pt]
     $-\,\Delta t\,\mathcal{N}_{C_{\ell_0}}\overline\varphi_j$}
  \levelblock{statestep}{staM}{(9.85,-1.9)}%
    {$I+\Delta t\,\mathcal{N}_{A_{L-1}}$\\[1pt]
     $-\,\Delta t\,\mathcal{N}_{C_{L-1}}\overline\varphi_j$}
  \levelblock{statestep}{staL}{(11.30,0)}%
    {$I+\Delta t\,\mathcal{N}_{A_{L}}$\\[1pt]
     $-\,\Delta t\,\mathcal{N}_{C_{L}}\overline\varphi_j$}

  \node[lbl,align=center,anchor=south] (phiin) at (-0.30,0.60)
    {$\overline\varphi_K=\widetilde p^{(k)}$\\[1pt]{\tiny $t=T$}};
  \draw[adjarr] (phiin.south) -- ++(0,-0.12) |- (adjL.west);

  \draw[statearr] (staL.east) -- (12.70,0) -- (12.70,0.72);
  \node[lbl,align=center,anchor=south east] at (13.05,0.80)
    {$\mathcal{N}_\Lambda(\widetilde p^{(k)})=-\overline x_K$\\[1pt]{\tiny $t=T$}};

  \draw[transarr] (adjL.south) -- ++(0,-0.30) -| (adjM.north);
  \node[slbl,transfercol,anchor=south west] at (2.85,-0.80) {$R^{\,L}_{L-1}$};
  \draw[transarr,-] (adjM.south) -- (2.75,-2.725) -- (3.15,-2.725);
  \draw[transarr,-,dotted] (3.15,-2.725) -- (3.80,-2.725);
  \draw[transarr] (3.80,-2.725) -- (4.20,-2.725) -- (adjZ.north);
  \node[slbl,transfercol,anchor=south west] at (4.30,-2.70) {$R^{\,m}_{\ell}$};

  \draw[transarr,-] (staZ.north) -- (8.40,-2.975) -- (8.80,-2.975);
  \draw[transarr,-,dotted] (8.80,-2.975) -- (9.45,-2.975);
  \draw[transarr] (9.45,-2.975) -- (9.85,-2.975) -- (staM.south);
  \node[slbl,transfercol,anchor=south east] at (8.30,-2.95) {$P^{\,m}_{\ell}$};
  \draw[transarr] (staM.north) -- ++(0,0.30) -| (staL.south);
  \node[slbl,transfercol,anchor=south east] at (9.75,-1.05) {$P^{\,L}_{L-1}$};

  \node[lbl,align=center] (xzero) at (6.30,-3.8) {$\overline x_0=0$};
  \node[slbl,anchor=north] at (6.30,-4.5) {$t=0$};
  \draw[statearr] (xzero.east) -- (staZ.west);

  \draw[skiparr] (adjL.east) -- node[slbl,above,black!55]
    {skip connections $\overline\varphi_j$} (staL.west);
  \draw[skiparr] (adjM.east) -- (staM.west);
  \draw[skiparr] (adjZ.south) -- (4.20,-4.90)
    -- (8.40,-4.90) -- (staZ.south);

  \node[lbl,align=center,adjcol,text width=3.5cm,anchor=north] at (1.05,-2.95)
    {\textbf{adjoint solve}\\[1pt]
     backward in time, $t:T\to0$\\[1pt]
     regularity increases\\
     $\Rightarrow$ grid \emph{coarsening}};

  \node[lbl,align=center,statecol,text width=3.5cm,anchor=north] at (11.35,-2.95)
    {\textbf{state solve}\\[1pt]
     forward in time, $t:0\to T$\\[1pt]
     regularity decreases\\
     $\Rightarrow$ grid \emph{refinement}};

\end{scope}

\draw[zoomframe,draw=richcol] (zoomsrc.south west) -- (bnw);
\draw[zoomframe,draw=richcol] (zoomsrc.south east) -- (bne);

\end{tikzpicture}}
    \caption{Schematic visualization of the network architecture approximating the mapping from the parametric data~$(\kappa_\mu,x_\mu^0,x_\mu^T)$ to the optimal final-time adjoint~$\varphi_\mu^{\mathrm{opt}}(T)$.
    (a)~The encoder-type network~$\mathcal{N}_b$ approximates the right-hand side of~\Cref{eq:linearSys} by levelwise Euler steps forward in time, and its output is passed to all subsequent stages.
    Each of the~$k$ Richardson steps contains a~U-Net~$\mathcal{N}_\Lambda$ approximating the application of the Gramian, and all stages share the same weights.
    (b)~Inside each~U-Net, the adjoint equation is solved backward in time on successively coarser grids, and the state equation forward in time on successively finer grids.
    The adjoint iterates enter the state equation as forcing terms through skip connections between blocks on the same level.
    Dotted transfers indicate possible further intermediate levels.
    For brevity, the dependence of~$\mathcal{N}_\Lambda$ on~$\mu$ is suppressed.}    \label{fig:schematicUNetArchitecture}
\end{figure}
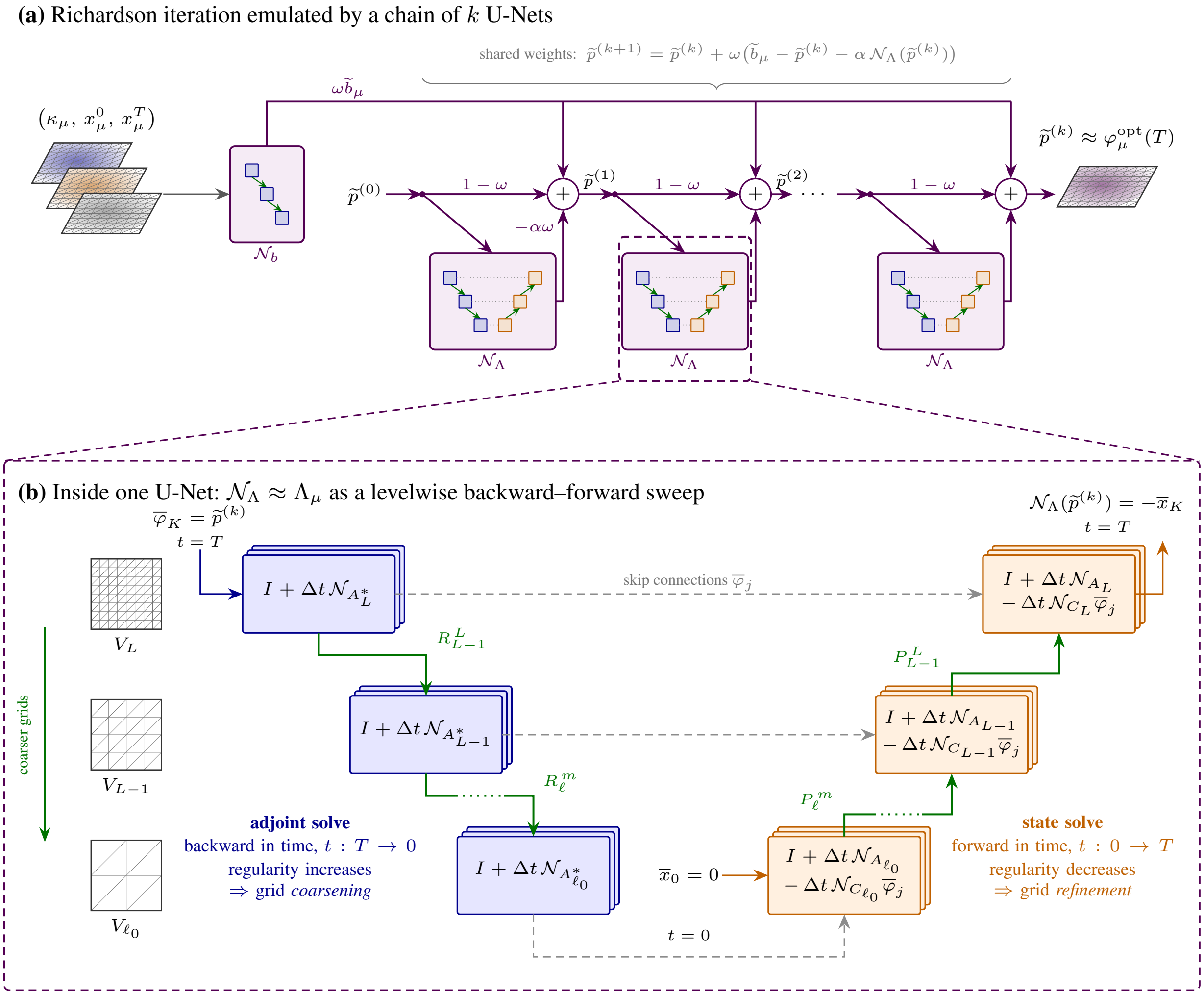

The ideas explained in this section are visualized in~\Cref{fig:schematicUNetArchitecture} together with some of the notation related to multilevel operations that will be introduced in~\Cref{sec:levelwiseProjectedEulerIteration}.

\par
Eventually, we aim to construct for a given tolerance~$\varepsilon>0$ a suitable neural network~$\mathcal{N}_{p^{\mathrm{opt}}}$ that approximates the optimal final-time adjoint with an error bounded by~$\varepsilon$ for any parameter~$\mu\in\mathcal{P}$.
To this end, we approximate the optimal final-time adjoint in multiple steps and track the error made in each step.
We begin with the spatially discretized dynamical systems using finite elements on a fixed spatial grid.
At this point, the Gramian is considered in continuous time, i.e.~the primal and adjoint dynamical systems are treated as time-continuous.
Solving the linear system for the optimal final-time adjoint is approximated using a Richardson iteration, for which a well-known error estimate is available.
This estimate is extended to account for errors made in the application of the Gramian.
Within the Richardson iteration, we approximate the application of the controllability Gramian.
The first approximation step of the Gramian application is to introduce an explicit Euler discretization for the dynamical systems involved in the Gramian.
The error obtained by the explicit Euler method scales with the time step size (up to a logarithmic factor) and can therefore be reduced appropriately by increasing the number of time steps (which is going to correspond to the number of layers in the~U-Net).
Since the dynamics are assumed to be dissipative, this error does not grow exponentially in time and does not depend on the norm of the system matrix, which for finite element discretizations scales like the inverse of the squared mesh size.
Next, we exploit the parabolic smoothing properties of a dissipative system and introduce a multilevel approximation on finite element meshes with different grid sizes (corresponding to different levels).
On the coarser levels, we use the Galerkin projections of the operators, and the transfer between the levels is realized by the~$L^2$-orthogonal projection and the canonical interpolation.
Within this step, we also analyze the effect of approximating the levelwise operators and the transfers between the levels.
The overall error of this multilevel approximation is analyzed by comparing the levelwise iterates with the energy (Ritz) projections of the Euler iterates on the respective levels, which is the classical approach in the error analysis of finite element methods for parabolic problems.
Together with discrete smoothing estimates for the explicit Euler scheme, this shows that the mesh width in the adjoint solve may grow like the square root of the distance to the final time.
Finally, a neural network approximating all (levelwise) finite element operations and explicit Euler steps is constructed.
Combining all approximations and the errors they introduce leads to choices for the involved hyperparameters, such as the number of time steps and grid levels, such that an error of at most~$\varepsilon$ in the approximation can be guaranteed.
\par
\begin{figure}[htbp]
    \centering
    \resizebox{\linewidth}{!}{
\begin{tikzpicture}[
    every node/.style={outer sep=0pt},
    qty/.style={draw=black!65, fill=black!4, rounded corners=2pt, line width=0.6pt,
      minimum height=8mm, minimum width=24mm, inner sep=3pt, align=center, font=\small},
    netqty/.style={qty, draw=richcol, fill=richfill},
    steplbl/.style={font=\footnotesize, align=right, inner sep=1pt, anchor=east},
    reflbl/.style={font=\scriptsize, align=right, inner sep=1pt, anchor=east},
  ]
\def\xA{4.0}   
\def\xB{10.4}  
\def\xS{1.3}   
\def\dy{1.55}  

\node[qty]    (L0) at (\xA,0)        {$\Lambda_\mu p$};
\node[qty]    (L1) at (\xA,-\dy)     {Euler approximation};
\node[qty]    (L2) at (\xA,-2*\dy)   {levelwise approximation};
\node[netqty] (L3) at (\xA,-3*\dy)   {$\mathcal N_\Lambda(\mu,p)$};

\node[qty]    (B0) at (\xB,0)        {$\alpha\bigl(e^{A_\mu T}x_\mu^0-x_\mu^T\bigr)$};
\node[qty]    (B1) at (\xB,-\dy)     {Euler approximation};
\node[qty]    (B2) at (\xB,-2*\dy)   {levelwise approximation};
\node[netqty] (B3) at (\xB,-3*\dy)   {$\mathcal N_b(\mu)$};

\node[font=\footnotesize\bfseries,anchor=south] at (\xA,0.55) {Gramian application};
\node[font=\footnotesize\bfseries,anchor=south] at (\xB,0.55) {right-hand side};

\foreach \i/\j in {0/1,1/2,2/3}{
  \draw[flowarr,adjcol]   (L\i) -- (L\j);
  \draw[flowarr,statecol] (B\i) -- (B\j);
}

\node[steplbl] at (\xS,{-0.5*\dy+0.13}) {explicit Euler time stepping};
\node[reflbl]  at (\xS,{-0.5*\dy-0.20}) {\Cref{thm:EulerLambda,thm:levelwiseEulerErrorRHS}};
\node[steplbl] at (\xS,{-1.5*\dy+0.13}) {multilevel discretization};
\node[reflbl]  at (\xS,{-1.5*\dy-0.20}) {\Cref{thm:levelwiseEulerError,thm:levelwiseEulerErrorRHS}};
\node[steplbl] at (\xS,{-2.5*\dy+0.13}) {networks for levelwise operators};
\node[reflbl]  at (\xS,{-2.5*\dy-0.20}) {\Cref{thm:levelwiseEulerError,thm:levelwiseEulerErrorRHS}};

\node[netqty,minimum width=32mm] (Np) at ({0.5*(\xA+\xB)},-4.1*\dy)
  {$\mathcal N_{p^{\mathrm{opt}}}(\mu)\approx\varphi_\mu^{\mathrm{opt}}(T)$};
\draw[flowarr,richcol] (L3.south) |- (Np.west);
\draw[flowarr,richcol] (B3.south) |- (Np.east);

\node[steplbl] at (\xS,{-4.1*\dy+0.13}) {Richardson iteration};
\node[reflbl]  at (\xS,{-4.1*\dy-0.20}) {\Cref{thm:Richardson,thm:inexactRichardson,lem:nnFinalAdjoint,thm:nnAdjointUNet}};

\end{tikzpicture}}
    \caption{Approximation steps for the optimal final-time adjoint and the results in which the respective errors are bounded.
    The Gramian application (left) and the right-hand side (right) are approximated by explicit Euler time stepping, the multilevel discretization and neural networks for the levelwise operators and transfers.
    The resulting networks~$\mathcal N_\Lambda$ and~$\mathcal N_b$ enter the inexact Richardson iteration, which is realized by the network~$\mathcal N_{p^{\mathrm{opt}}}$.
    For the heat equation, these results are combined in~\Cref{thm:cnnHeatAdjoint}.}
    \label{fig:approximationSteps}
\end{figure}
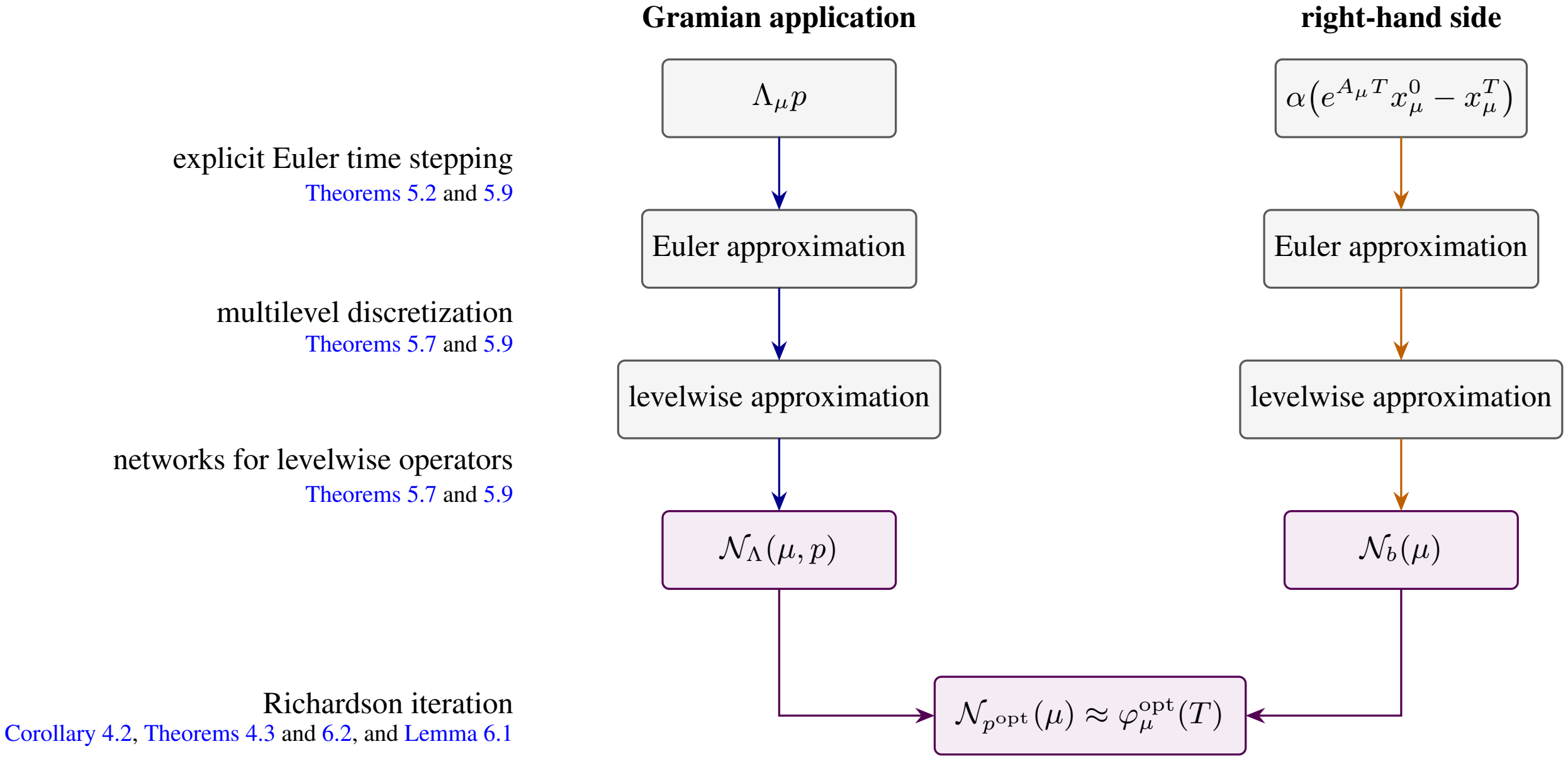

The approximation steps with the respective results bounding the approximation error are summarized in the flowchart in~\Cref{fig:approximationSteps}.

\section{Approximating the adjoint by Richardson iterations}\label{sec:Richardson}
In this section we analyze the Richardson iteration applied to the linear system~\Cref{eq:linearSys} for the final-time adjoint.
As mentioned above, the neural network we construct later on will emulate the Richardson iteration.
The analysis provided here is therefore solely for theoretical purposes in order to provide error estimates for the neural network architecture.
For simplicity of presentation, we omit the parameter~$\mu$ in most of the following derivations.
Since the results below only require an upper bound~$C_\Lambda$ on the norm of the controllability Gramian, they hold uniformly in~$\mu$ if~$C_\Lambda$ bounds the norms of all Gramians~$\Lambda_\mu$ for~$\mu\in\mathcal{P}$.
In particular, we write~$p^{\mathrm{opt}}=\varphi^{\mathrm{opt}}(T)$ for the optimal final-time adjoint, see~\Cref{sec:problemSetting}.
\par
In the following, we first present general convergence results for the Richardson iteration applied to a linear system of equations whose system matrix is self-adjoint and positive definite with respect to some inner product.
Later on, these results will be used to approximate the solution of the linear system
\begin{align}\label{equ:linear-system-final-time-adjoint}
    \left(I+\alpha\Lambda\right)p^{\mathrm{opt}}=\alpha\left(e^{A T}x^0 - x^T\right),
\end{align}
where~$\Lambda\in\mathbb{R}^{N\times N}$ is the controllability Gramian, which is self-adjoint and positive semidefinite with respect to~$\langle\cdot,\cdot\rangle_E$.
The Richardson iteration will further be applied to solve a linear system with the mass matrix of a finite element discretization, which is symmetric and positive definite, i.e.~self-adjoint and positive definite with respect to the Euclidean inner product.
We thus state the general result for an arbitrary inner product.
\par
Consider the linear system
\begin{align*}
    Gp=b
\end{align*}
for some matrix~$G\in\mathbb{R}^{N\times N}$ that is self-adjoint and positive definite with respect to an inner product~$\langle\cdot,\cdot\rangle$ on~$\mathbb{R}^N$ with induced norm~$\|\cdot\|$, and any right-hand side~$b\in\mathbb{R}^N$.
Let~$p^{\mathrm{opt}}\in\mathbb{R}^N$ denote the solution of the linear system.
Given an initial value~$p^{(0)}\in\mathbb{R}^N$, define the Richardson iteration by
\begin{align*}
    p^{(k+1)}
    =
    p^{(k)}
    +
    \omega
    \left(
    b-Gp^{(k)}
    \right)
    \qquad\text{for }k\in\mathbb{N}_0.
\end{align*}
We recall the standard convergence result for the Richardson iteration including an a priori error estimate:

\begin{theorem}[Convergence of the Richardson iteration]\label{thm:Richardson-general}
    Let~$\langle\cdot,\cdot\rangle$ be an inner product on~$\mathbb{R}^N$ with induced norm~$\|\cdot\|$, and let~$G\in\mathbb{R}^{N\times N}$ be self-adjoint and positive definite with respect to~$\langle\cdot,\cdot\rangle$ with eigenvalues~$0<\lambda_1\leq\cdots\leq\lambda_N$.
    If~$0<\omega<\frac{2}{\lambda_N}$, then the Richardson iterates satisfy
    \begin{align*}
        \left\|
        p^{(k)}-p^{\mathrm{opt}}
        \right\|
        \leq
        q_\omega^k
        \left\|
        p^{(0)}-p^{\mathrm{opt}}
        \right\|,
    \end{align*}
    where~$q_\omega\coloneqq\max\left\{\left|1-\omega \lambda_1\right|,\left|1-\omega \lambda_N\right|\right\}<1$.
    In particular, the choice~$\omega_{\mathrm{opt}}\coloneqq\frac{2}{\lambda_1+\lambda_N}$ gives
    \begin{align*}
        \left\|
        p^{(k)}-p^{\mathrm{opt}}
        \right\|
        \leq
        \left(\frac{\lambda_N-\lambda_1}{\lambda_N+\lambda_1}\right)^k
        \left\|
        p^{(0)}-p^{\mathrm{opt}}
        \right\|.
    \end{align*}
\end{theorem}

The proof can be found in~\Cref{sec:proof:thm:Richardson-general}.
\par
We now specify this result for the linear system in~\Cref{equ:linear-system-final-time-adjoint}:

\begin{corollary}[Convergence of the Richardson iteration for the final-time adjoint]\label{thm:Richardson}
    Let~$\Lambda\in\mathbb{R}^{N\times N}$ be self-adjoint and positive semidefinite with respect to~$\langle\cdot,\cdot\rangle_E$ with~$\|\Lambda\|_E\leq C_\Lambda$ for some~$C_\Lambda>0$, and let~$\alpha>0$.
    If~$0<\omega<\frac{2}{1+\alpha C_\Lambda}$, then the Richardson iterates
    \begin{align*}
        p^{(k+1)}
        =
        p^{(k)}
        +
        \omega
        \left(
        b-(I+\alpha\Lambda)p^{(k)}
        \right)
        \qquad\text{for }k\in\mathbb{N}_0,
    \end{align*}
    starting from~$p^{(0)}\in\mathbb{R}^N$, satisfy
    \begin{align*}
        \left\|
        p^{(k)}-p^{\mathrm{opt}}
        \right\|_E
        \leq
        q_\omega^k
        \left\|
        p^{(0)}-p^{\mathrm{opt}}
        \right\|_E,
    \end{align*}
    where~$q_\omega\coloneqq\max\left\{|1-\omega|,\left|1-\omega(1+\alpha C_\Lambda)\right|\right\}<1$.
    In particular, the choice~$\omega_{\mathrm{opt}}\coloneqq\frac{2}{2+\alpha C_\Lambda}$ gives
    \begin{align*}
        \left\|
        p^{(k)}-p^{\mathrm{opt}}
        \right\|_E
        \leq
        \left(\frac{\alpha C_\Lambda}{\alpha C_\Lambda+2}\right)^k
        \left\|
        p^{(0)}-p^{\mathrm{opt}}
        \right\|_E.
    \end{align*}
\end{corollary}

The proof can be found in~\Cref{sec:proof:thm:Richardson}.
\par
Since we later approximate each step of the Richardson iteration for the final-time adjoint by a suitable neural network, we now consider the inexact Richardson iteration, where the exact matrix multiplication with~$\Lambda$ is replaced by an approximate function~$\mathcal{N}_\Lambda$ and the right-hand side~$b$ is approximated by~$\mathcal{N}_b$.
For the mass matrix, this is not required since we will show below that applications of the mass matrix can be represented exactly by suitable convolutional layers such that the convergence results for the (exact) Richardson iteration from above cover this case.
We highlight at this point, that eventually, in our application to parametric optimal control problems, both~$\mathcal{N}_\Lambda$ and~$\mathcal{N}_b$ will take the parameter~$\mu\in\mathcal{P}$ or parametric fields, such as a diffusion field or the target state, as its input.
\par
Given~$\widetilde p^{(0)}\in\mathbb{R}^N$, define the inexact Richardson iteration for the final-time adjoint system by
\begin{align}\label{eq:inexactRichardson}
    \widetilde p^{(k+1)}
    =
    \widetilde p^{(k)}
    +
    \omega
    \left(
    \mathcal{N}_b
    -
    \widetilde p^{(k)}
    -
    \alpha\,
    \mathcal{N}_{\Lambda}
    \left(
    \widetilde p^{(k)}
    \right)
    \right).
\end{align}

We derive the following convergence result that takes the approximation error of~$\mathcal{N}_\Lambda$ into account:
\begin{theorem}[Convergence of the inexact Richardson iteration]\label{thm:inexactRichardson}
    Let~$\Lambda\in\mathbb{R}^{N\times N}$ be self-adjoint and positive semidefinite with respect to~$\langle\cdot,\cdot\rangle_E$ with~$\|\Lambda\|_E\leq C_\Lambda$ for some~$C_\Lambda>0$, and let~$\alpha>0$.
    Let~$0<\omega<\frac{2}{1+\alpha C_\Lambda}$ and set~$q_\omega\coloneqq\max\left\{|1-\omega|,\left|1-\omega(1+\alpha C_\Lambda)\right|\right\}<1$.
    Let~$\mathcal{N}_b\in\mathbb{R}^N$ be an approximation of~$b$, and let~$\mathcal{N}_{\Lambda}$ approximate the action of~$\Lambda$.
    Assume that
    \begin{align*}
        \|\mathcal{N}_b-b\|_E
        \leq
        \delta_b
        \qquad\text{and}\qquad
        \left\|
        \mathcal{N}_{\Lambda}(v)-\Lambda v
        \right\|_E
        \leq
        \delta_{\Lambda}
    \end{align*}
    for all arguments occurring in the iteration.
    Then, for every~$k\in\mathbb{N}$,
    \begin{align*}
        \left\|
        \widetilde p^{(k)}-p^{\mathrm{opt}}
        \right\|_E
        \leq
        q_\omega^k
        \left\|
        \widetilde p^{(0)}-p^{\mathrm{opt}}
        \right\|_E
        +
        \omega
        \frac{1-q_\omega^k}{1-q_\omega}
        \left(
        \delta_b
        +
        \alpha\delta_{\Lambda}
        \right).
    \end{align*}
    For the choice
    \begin{align*}
        \omega_{\mathrm{opt}}
        \coloneqq
        \frac{2}{\alpha C_\Lambda+2}
        \qquad\text{and}\qquad
        q_{\omega_\mathrm{opt}}
        \coloneqq
        \frac{\alpha C_\Lambda}{\alpha C_\Lambda+2}<1
    \end{align*}
    we obtain that for all~$k\in\mathbb{N}_0$ there holds
    \begin{align*}
        \left\|
        \widetilde p^{(k)}-p^{\mathrm{opt}}
        \right\|_E
        \leq
        q_{\omega_\mathrm{opt}}^k
        \left\|
        \widetilde p^{(0)}-p^{\mathrm{opt}}
        \right\|_E
        +
        \left(1-q_{\omega_\mathrm{opt}}^k\right)
        \left(
        \delta_b
        +
        \alpha\delta_{\Lambda}
        \right)
        \leq
        q_{\omega_\mathrm{opt}}^k
        \left\|
        \widetilde p^{(0)}-p^{\mathrm{opt}}
        \right\|_E
        +
        \delta_b
        +
        \alpha\delta_{\Lambda}.
    \end{align*}
\end{theorem}

The proof can be found in~\Cref{sec:proof:thm:inexactRichardson}.
\par
Approximation error statements for neural networks typically require boundedness of the inputs.
For the Richardson iterates of the inexact iteration, we obtain the following result:
\begin{corollary}[Boundedness of the Richardson iterates]\label{cor:boundedRichardson}
    Let~$\alpha>0$ and let~$\Lambda\in\mathbb R^{N\times N}$ be self-adjoint and positive semidefinite with respect to~$\langle\cdot,\cdot\rangle_E$, with~$\|\Lambda\|_E\leq C_\Lambda$ for some~$C_\Lambda>0$.
    Let $\widetilde p^{(0)}=0$ and $\|p^{\mathrm{opt}}\|_E\leq C_{\mathcal M}$.
    Assume that
    \begin{align*}
        \|\mathcal N_b-b\|_E &\leq\delta_b,\\
        \sup_{\|v\|_E\leq2C_{\mathcal M}+1}
        \|\mathcal N_\Lambda(v)-\Lambda v\|_E &\leq\delta_\Lambda,
    \end{align*}
    with $\delta_b+\alpha\delta_\Lambda\leq1$.
    With the step size $\omega=2/(2+\alpha C_\Lambda)$, the inexact Richardson iterates can be bounded by
    \begin{align*}
        \|\widetilde p^{(k)}\|_E\leq2C_{\mathcal M}+1
        \qquad \text{for }k\in\mathbb N_0.
    \end{align*}
\end{corollary}

\begin{proof}
    Let $q\coloneqq q_{\omega_{\mathrm{opt}}}=\alpha C_\Lambda/(2+\alpha C_\Lambda)$.
    We proceed by induction over $j$; the case $j=0$ is trivial since $\widetilde p^{(0)}=0$.
    Assume that $\|\widetilde p^{(i)}\|_E\leq2C_{\mathcal M}+1$ for $i=0,\ldots,j-1$.
    Then $\mathcal N_\Lambda$ is only evaluated within its approximation domain in the first $j$ steps.
    Since the proof of \Cref{thm:inexactRichardson} only uses the accuracy of $\mathcal N_\Lambda$ at the arguments $\widetilde p^{(0)},\ldots,\widetilde p^{(j-1)}$ to bound $\widetilde p^{(j)}$, we obtain
    \begin{align*}
        \|\widetilde p^{(j)}\|_E
        &\leq\|p^{\mathrm{opt}}\|_E+\|\widetilde p^{(j)}-p^{\mathrm{opt}}\|_E\\
        &\leq(1+q^j)C_{\mathcal M}+\delta_b+\alpha\delta_\Lambda
        \leq2C_{\mathcal M}+1,
    \end{align*}
    which completes the induction.
\end{proof}

\section{Multilevel approximation in time of the Gramian and right-hand side}\label{sec:MultilevelApproximation}
In the following, we describe how the Gramian application and the right-hand side can be approximated using a multilevel scheme combined with explicit Euler time stepping.
As before, we omit the parameter~$\mu$ throughout this section.
By~\Cref{ass:selfAdjointDissipative}, $A^*=A$ is self-adjoint and negative definite with respect to~$\langle\cdot,\cdot\rangle_E$, and~$C=BB^*$ is self-adjoint and positive semidefinite.
We set
\begin{align*}
    a\coloneqq\|A\|_E=\|A^*\|_E
    \qquad\text{and}\qquad
    \beta\coloneqq\|C\|_E.
\end{align*}

\subsection{Explicit Euler time discretization}

In this section, we consider convergence theory for the explicit Euler scheme applied to approximate the action of~$\Lambda\in\mathbb{R}^{N\times N}$ defined in~\Cref{eq:lambdaDef} to some proposed final state of the adjoint~$p\in\mathbb{R}^N$.
Let~$K\in\mathbb{N}$, $\Delta t\coloneqq T/K$, and define the iteration
\begin{align}\label{eq:EulerIter}
    \begin{aligned}
        \varphi_K &= p,
        &
        \varphi_{j-1} &= (I+\Delta t A^*)\varphi_j
        &&\text{for }j=K,\dots,1\\
        x_0 &= 0,
        &
        x_{j+1} &= x_j+\Delta t(Ax_j-C\varphi_j)
        &&\text{for }j=0,\dots,K-1.
    \end{aligned}
\end{align}
Recall that~$\Lambda p=-x(T)$ for the solution~$x$ of the state equation with~$x(0)=0$ and forcing~$-C\varphi$, where~$\varphi$ solves the adjoint equation with~$\varphi(T)=p$, and denote the Euler approximation by~$\Lambda_K(p)\coloneqq -x_K$.
Throughout this section, we assume the stability condition
\begin{align}\label{eq:EulerStability}
    \Delta t\,a\leq1,
    \qquad\text{that is}\qquad
    K\geq Ta.
\end{align}
For finite element discretizations of parabolic problems with spatial mesh size~$h_L$, the operator norm~$a$ scales like~$h_L^{-2}$, see~\Cref{sec:applicationHeatEquation}.
The following estimates are therefore formulated such that they do not depend on~$a$.
\begin{lemma}[Explicit Euler approximation and discrete smoothing]\label{lem:EulerApprox}
    Let~$F\coloneqq I+\Delta tA$ and assume~\Cref{eq:EulerStability} is fulfilled.
    Then~$\|F^n\|_E\leq1$ and~$\|e^{sA}\|_E\leq1$ for all~$n\in\mathbb{N}_0$ and~$s\geq0$.
    Moreover, for all~$n\in\mathbb{N}$, we have
    \begin{align}
        \left\|e^{n\Delta tA}-F^n\right\|_E
        &\leq
        \frac{8}{e^2n},
        \label{eq:EulerPowerError}\\
        \left\|AF^n\right\|_E
        \leq
        \frac{1}{e\,n\Delta t}
        \qquad&\text{and}\qquad
        \left\|A^2F^n\right\|_E
        \leq
        \frac{4}{e^2(n\Delta t)^2}.
        \label{eq:discreteSmoothing}
    \end{align}
    Since~$A^*=A$, the same estimates hold for~$A^*$.
\end{lemma}
The proof can be found in~\Cref{sec:proof:lem:EulerApprox}.
\par
With these bounds the convergence of the algorithm in~\Cref{eq:EulerIter} to the action of~$\Lambda$ can be shown.

\begin{theorem}[Explicit Euler error for the numerical action of~$\Lambda$]\label{thm:EulerLambda}
    Assume~\Cref{eq:EulerStability} is fulfilled.
    Then, for all~$p\in\mathbb{R}^N$, we have
    \begin{align*}
        \|\Lambda p-\Lambda_K(p)\|_E
        \leq
        C_\mathrm{Euler}(K)\frac{1}{K}\|p\|_E
    \end{align*}
    with
    \begin{align}\label{eq:definitionConstantEuler}
        C_\mathrm{Euler}(K)\coloneqq T\beta\left(5+3\log K\right).
    \end{align}
\end{theorem}
The proof can be found in~\Cref{sec:proof:thm:EulerLambda}.
In contrast to estimates based on Taylor expansions, the bound does not depend on~$a$, at the price of the factor~$\log K$.
\par
In the following, we introduce the multilevel setup and derive the respective error estimates.
In~\Cref{sec:levelwiseProjectedEulerIterationRHS} we also extend the bounds to the approximation of the right-hand side.

\subsection{Multilevel discretization}\label{sec:levelwiseProjectedEulerIteration}
Let~$d\in\mathbb{N}$ and~$\Omega\coloneqq(0,1)^d$.
For~$\ell=0,\ldots,L$, let~$h_\ell\coloneqq2^{-\ell}h_0$ with~$h_0=1/n_0$ for some~$n_0\in\mathbb{N}$, and let~$\mathcal{T}_\ell$ be the \emph{Freudenthal--Kuhn triangulation}~\cite{freudenthal1942simplizialzerlegungen,kuhn1960combinatorial} of~$\Omega$ with mesh width~$h_\ell$:
The domain~$\Omega$ is divided into the cubes~$h_\ell(k+[0,1]^d)$ for~$k\in\{0,\ldots,h_\ell^{-1}-1\}^d$, and each cube is split into the~$d!$ simplices
\begin{align*}
    h_\ell\bigl(k+\{y\in[0,1]^d:y_{\pi(1)}\geq\cdots\geq y_{\pi(d)}\}\bigr)
    \qquad\text{for }\pi\in S_d,
\end{align*}
where~$S_d$ denotes the set of permutations of~$\{1,\ldots,d\}$.
For~$d=1$, these are the intervals of length~$h_\ell$; for~$d=2$, every grid square is divided along the same diagonal.
The triangulations are nested, i.e.~every simplex of~$\mathcal{T}_\ell$ is the union of~$2^d$ simplices of~$\mathcal{T}_{\ell+1}$.
Moreover, since~$\mathcal{T}_\ell$ is invariant under translations by~$h_\ell e_i$, every interior vertex of~$\mathcal{T}_\ell$ belongs to exactly~$(d+1)!$ simplices, each of volume~$h_\ell^d/d!$, so that all interior vertex patches have the same volume~$(d+1)h_\ell^d$ (for~$d=2$, every interior vertex has six neighbors).
This property leads to explicit spectral bounds for the mass matrices, see~\Cref{lem:transferOperatorProperties}(e) and~\Cref{lem:massMatrixRichardson}; it fails, for instance, for criss-cross triangulations in two dimensions.
Let~$V_0\subset\cdots\subset V_L\subset H_0^1(\Omega)$ denote the corresponding nested~$P_1$~finite element spaces.
Below, we identify elements from~$V_\ell$ for~$\ell=0,\ldots,L$ with their coefficients representation in~$\mathbb{R}^{N_\ell}$ with respect to the Lagrange basis of~$V_\ell$ with~$N_\ell\coloneqq\dim V_\ell$.
For~$0\leq\ell\leq m\leq L$, let~$P_\ell^m\colon\mathbb{R}^{N_\ell}\to\mathbb{R}^{N_m}$ denote the canonical interpolation from the (coarser) mesh on level~$\ell$ to the (finer) mesh on level~$m$, i.e.~the coefficient representation of the embedding~$V_\ell\hookrightarrow V_m$, and abbreviate~$P_\ell\coloneqq P_\ell^L$.

Additionally, let~$\widehat V_L\subset H^1(\Omega)$ denote the full conforming~$P_1$ finite element space on~$\mathcal T_L$, including the degrees of freedom associated with boundary vertices, such that~$V_L=\widehat V_L\cap H_0^1(\Omega)$. We denote its dimension by~$\widehat N_L\coloneqq\dim\widehat V_L=(h_L^{-1}+1)^d$.

We identify the finest level with the state space from~\Cref{sec:problemSetting}, i.e.~$N=N_L$, and equip the coarser levels with the inner products induced by~$\langle\cdot,\cdot\rangle_E$ via the prolongation,
\begin{align*}
    E_\ell\coloneqq P_\ell^\top EP_\ell,
    \qquad
    \langle v,w\rangle_{E_\ell}\coloneqq v^\top E_\ell w=\langle P_\ell v,P_\ell w\rangle_E,
    \qquad
    \|v\|_{E_\ell}\coloneqq\langle v,v\rangle_{E_\ell}^{1/2}
\end{align*}
for~$v,w\in\mathbb{R}^{N_\ell}$.
In particular, $E_L=E$, and~$E_\ell$ is symmetric positive definite since~$P_\ell$ is injective.
Unless stated otherwise, $\|\cdot\|_{E_\ell}$ also denotes the induced operator norm.
As restriction, we use the adjoint of the prolongation with respect to these inner products, i.e.
\begin{align*}
    R_\ell^m \coloneqq E_\ell^{-1}(P_\ell^m)^\top E_m\colon\mathbb{R}^{N_m}\to\mathbb{R}^{N_\ell}
    \qquad\text{and}\qquad
    Q_\ell^m \coloneqq P_\ell^mR_\ell^m\colon\mathbb{R}^{N_m}\to\mathbb{R}^{N_m},
\end{align*}
such that~$\langle R_\ell^mw,v\rangle_{E_\ell}=\langle w,P_\ell^mv\rangle_{E_m}$ for all~$w\in\mathbb{R}^{N_m}$ and all~$v\in\mathbb{R}^{N_\ell}$, and abbreviate~$R_\ell\coloneqq R_\ell^L$ and~$Q_\ell\coloneqq Q_\ell^L$.
For~$0\leq\ell\leq m\leq n\leq L$ and every~$w\in\mathbb{R}^{N_m}$, $v\in\mathbb{R}^{N_\ell}$ and~$O\in\mathbb{R}^{N\times N}$, these operators satisfy
\begin{align}
    P_\ell^n
    &=
    P_m^nP_\ell^m,
    &
    R_\ell^n
    &=
    R_\ell^mR_m^n,
    \label{eq:levelwiseTransferComposition}\\
    \|P_\ell^m v\|_{E_m}
    &=
    \|v\|_{E_\ell},
    &
    \|R_\ell^m w\|_{E_\ell}
    &\leq
    \|w\|_{E_m},
    \label{eq:levelwiseTransferStability}\\
    R_\ell^mP_\ell^m
    &=
    I,
    &
    \|R_\ell OP_\ell\|_{E_\ell}
    &\leq
    \|O\|_E,
    \label{eq:reducedOperatorBound}
\end{align}
and~$Q_\ell^m$ is the~$\langle\cdot,\cdot\rangle_{E_m}$-orthogonal projection onto the range of~$P_\ell^m$.
Moreover, if~$O$ is self-adjoint and negative semidefinite (negative definite) with respect to~$\langle\cdot,\cdot\rangle_E$, then~$R_\ell OP_\ell$ is self-adjoint and negative semidefinite (negative definite) with respect to~$\langle\cdot,\cdot\rangle_{E_\ell}$.
These properties only rely on the nestedness of the spaces and hold for every symmetric positive definite~$E$, see~\Cref{sec:FEMProofs}.
\par
\begin{figure}[htbp]
    \centering
    \resizebox{\linewidth}{!}{\input{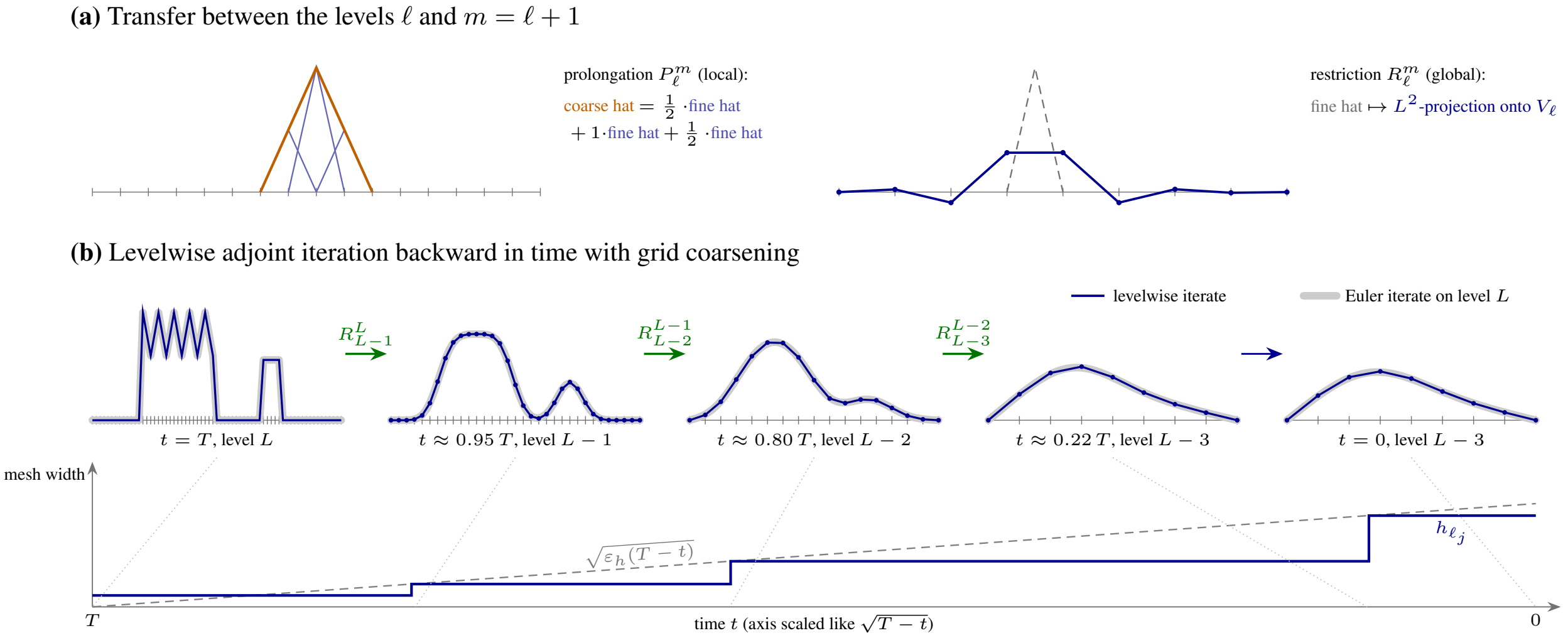}}
    \caption{Illustration of the multilevel discretization for~$d=1$, $h_0=1/4$, $L=4$ and the heat equation with~$\kappa_\mu\equiv1$.
    (a)~A basis function of the coarse level~$\ell$ is a linear combination of three basis functions of the fine level~$m$, so that the prolongation~$P_\ell^m$ is local.
    Later on, this will be realized in the convolutional network by a transposed convolution with stride~$2$.
    The restriction~$R_\ell^m$ maps a basis function of the fine level to its~$L^2$-orthogonal projection onto~$V_\ell$, whose coefficients are nonzero on the whole level~$\ell$ due to~$M_\ell^{-1}$.
    The restriction will be realized by strided convolutions together with a Richardson iteration to approximate the inverse of the mass matrix.
    (b)~Explicit Euler iteration for the adjoint equation backward in time, starting from a non-smooth terminal value on level~$L$, where the level is decreased according to the rule in~\Cref{eq:heatLevelSelection} with~$\varepsilon_h=1$, i.e.~$h_{\ell_j}^2\leq\varepsilon_h(T-t_{j+1})$, and~$T=0.02$.
    The snapshots show the levelwise iterate (blue) directly after each restriction and at~$t=0$, together with the Euler iterate on the finest level (gray); both are visually almost indistinguishable.
    The bottom row shows the mesh width~$h_{\ell_j}$ used in each time step.}
    \label{fig:multilevelTransfer}
\end{figure}

In the finite element setting of~\Cref{sec:applicationHeatEquation}, we have~$E=h_L^{-d}M_L$ with the mass matrix~$M_L$ on level~$L$.
Then~$E_\ell=h_L^{-d}M_\ell$ with the mass matrix~$M_\ell\in\mathbb{R}^{N_\ell\times N_\ell}$ on level~$\ell$, $\|v\|_{E_\ell}=h_L^{-d/2}\|v_\ell\|_{L^2(\Omega)}$ for the finite element function~$v_\ell\in V_\ell$ represented by~$v\in\mathbb{R}^{N_\ell}$, and~$R_\ell^m=M_\ell^{-1}(P_\ell^m)^\top M_m$.
Hence, $Q_\ell$ is the coefficient representation of the~$L^2$-orthogonal projection onto~$V_\ell$.
In contrast to the prolongation~$P_\ell^m$ and the multiplication with the mass matrix~$M_m$, the restriction~$R_\ell^m$ involves the inverse~$M_\ell^{-1}$ and is therefore a non-local operation.
In~\Cref{sec:applicationHeatEquation}, we approximate its application by a Richardson iteration with the mass matrix, which converges at a rate independent of the mesh size, see~\Cref{lem:massMatrixRichardson}.
We also refer to~\Cref{fig:schematicUNetArchitecture} at this point, where the meshes on different levels as well as the restriction and prolongation operators are visualized.
The action of the transfer operators on finite element functions is illustrated in~\Cref{fig:multilevelTransfer}(a) for~$d=1$: the prolongation only combines neighboring coefficients, whereas the restriction of a single basis function of the fine level has nonzero (but exponentially decaying) coefficients on the whole coarse level.
\Cref{fig:multilevelTransfer}(b) anticipates the levelwise iteration introduced below, applied to the adjoint equation of the heat equation.

\par
We note for future reference the special cases~$n=L$ of~\Cref{eq:levelwiseTransferComposition,eq:levelwiseTransferStability}, i.e.
\begin{align}
    P_\ell &= P_mP_\ell^m, & R_\ell &= R_\ell^mR_m, \label{eq:relationProjectionRestrictionToIntermediateLevels} \\
    \|P_\ell v\|_E &= \|v\|_{E_\ell}, & \|R_\ell w\|_{E_\ell} &\leq \|w\|_E, \qquad \|Q_\ell w\|_E\leq\|w\|_E, \label{eq:boundsProjectionRestrictionToFinestLevel}
\end{align}
for all~$v\in\mathbb{R}^{N_\ell}$ and~$w\in\mathbb{R}^{N_L}$.
\par
\paragraph{Galerkin operators and energy projections.}
For~$\ell=0,\ldots,L$, we define the Galerkin operators
\begin{align*}
    A_\ell\coloneqq R_\ell AP_\ell,
    \qquad
    A_\ell^*\coloneqq R_\ell A^*P_\ell
    \qquad\text{and}\qquad
    C_\ell\coloneqq R_\ell CP_\ell.
\end{align*}
By~\Cref{eq:reducedOperatorBound} and the subsequent remark, $A_\ell^*=A_\ell$ is self-adjoint and negative definite with respect to~$\langle\cdot,\cdot\rangle_{E_\ell}$ with~$\|A_\ell\|_{E_\ell}\leq a$, and~$C_\ell$ is self-adjoint and positive semidefinite with~$\|C_\ell\|_{E_\ell}\leq\beta$.
In particular, $A_\ell$ is invertible, and~\Cref{eq:EulerStability} implies~$\|I+\Delta tA_\ell\|_{E_\ell}\leq1$.
We further define
\begin{align*}
    Z_\ell\coloneqq A_\ell^{-1}R_\ell A\colon\mathbb{R}^N\to\mathbb{R}^{N_\ell}
    \qquad\text{and}\qquad
    Q_\ell^A\coloneqq P_\ell Z_\ell\colon\mathbb{R}^N\to\mathbb{R}^N.
\end{align*}
Since~$Z_\ell=(P_\ell^\top\widetilde AP_\ell)^{-1}P_\ell^\top\widetilde A$, the matrix~$Q_\ell^A$ is the orthogonal projection onto the range of~$P_\ell$ with respect to the energy inner product~$(v,w)\mapsto-\langle Av,w\rangle_E=-v^\top\widetilde Aw$.
In the finite element setting of~\Cref{sec:applicationHeatEquation}, $Q_\ell^A$ represents the Ritz projection onto~$V_\ell$, and~$A_\ell=-M_\ell^{-1}\mathcal{K}_{\mu,\ell}$ with the Galerkin stiffness matrix~$\mathcal{K}_{\mu,\ell}=P_\ell^\top\mathcal{K}_{\mu,L}P_\ell$.
\begin{lemma}[Properties of the energy projections]\label{lem:ritzProperties}
    For~$0\leq\ell\leq m\leq L$, the following statements hold:
    \begin{enumerate}
        \item[(a)] $A_\ell Z_\ell=R_\ell A$, $Z_\ell P_\ell=I$, $Z_L=I$ and~$Q_L^A=Q_L=I$.
        \item[(b)] $Q_\ell^AQ_m^A=Q_\ell^A$, $P_\ell R_\ell^m Z_m=Q_\ell Q_m^A$ and~$P_mP_\ell^m Z_\ell=Q_\ell^A$.
        \item[(c)] $\|(I-Q_\ell)w\|_E\leq\|(I-Q_\ell^A)w\|_E$ and~$\|(Q_\ell-Q_\ell^A)w\|_E\leq2\|(I-Q_\ell^A)w\|_E$ for all~$w\in\mathbb{R}^N$.
    \end{enumerate}
\end{lemma}
The proof can be found in~\Cref{sec:proof:lem:ritzProperties}.
\par
The identity~$A_\ell Z_\ell=R_\ell A$ in~(a) is the key to the analysis below: comparing the levelwise iterates with the energy projections of the Euler iterates instead of their~$E$-orthogonal projections avoids error terms of the form~$\Delta t\,R_\ell A(I-Q_\ell)v$, which could only be bounded by~$\Delta t\,a\|(I-Q_\ell)v\|_E$.
This is the classical approach in the error analysis of finite element methods for parabolic problems, see for instance~\cite{thomee2006galerkin}.
We remark that the energy projections are only introduced for the error analysis and do not enter the neural network constructions.
\par
In the following we are going to employ a multilevel decomposition within the explicit Euler time stepping scheme.
To briefly recall the motivation from above, we highlight that the dynamical system we consider is assumed to possess a smoothing property over time, for instance parabolic smoothing as in the heat equation, see~\Cref{sec:applicationHeatEquation}.
Over time, solutions of the heat equation are smoothed, such that at later times, the solutions can be represented on coarser spatial grids without significant loss of information.
We therefore consider different levels over time and allow decreasing the level (i.e.~coarsening the grid) when time evolves.
Since the transition to a coarser level requires the restriction, which in general is not a local operation, we formulate the levelwise iterations in terms of approximate one-step maps that include the transfer between the levels.

\subsection{Levelwise Euler iteration without forcing}\label{sec:levelwiseUnforced}
We first consider the levelwise approximation of an unforced Euler iteration on successively coarser levels.
This covers both the backward-in-time adjoint equation in the Gramian application and the forward-in-time state equation for the right-hand side.

\begin{definition}[Levelwise Euler iteration without forcing]\label{def:levelwiseUnforced}
    Let~$K\in\mathbb{N}$ such that~$\Delta t\coloneqq T/K$ satisfies~\Cref{eq:EulerStability}, and let~$L=k_0\geq k_1\geq\cdots\geq k_K\geq0$ be a decreasing level sequence (i.e.~from a fine grid to coarser grids).
    For~$n=0,\ldots,K-1$, let~$\mathcal{N}_n\colon\mathbb{R}^{N_{k_n}}\to\mathbb{R}^{N_{k_{n+1}}}$ be approximations of the one-step maps
    \begin{align*}
        \Phi_n\coloneqq R_{k_{n+1}}^{k_n}\left(I+\Delta tA_{k_n}\right).
    \end{align*}
    Given~$\widetilde y_0\in\mathbb{R}^N$, define
    \begin{align*}
        \overline y_0=\widetilde y_0,
        \qquad
        \overline y_{n+1}=\mathcal{N}_n(\overline y_n)
        \qquad
        \text{for }n=0,\ldots,K-1.
    \end{align*}
\end{definition}
We assume that the one-step maps (representing the \emph{action} of a level operator) are approximated up to a tolerance~$\delta_{\mathrm{act}}\geq0$ per unit time and an additional tolerance~$\delta_{\mathrm{tr}}\geq0$ at level changes, that is
\begin{align}
    \left\|\mathcal{N}_n(\overline y_n)-\Phi_n\overline y_n\right\|_{E_{k_{n+1}}}
    \leq
    \begin{cases}
        \Delta t\,\delta_{\mathrm{act}}, & \text{if }k_{n+1}=k_n,\\
        \Delta t\,\delta_{\mathrm{act}}+\delta_{\mathrm{tr}}, & \text{if }k_{n+1}\neq k_n,
    \end{cases}
    \qquad
    \text{for }n=0,\ldots,K-1.
    \label{eq:levelwiseStepErrorUnforced}
\end{align}
The tolerance~$\delta_{\mathrm{tr}}$ accounts for an inexact realization of the restriction~$R_{k_{n+1}}^{k_n}$, i.e.~an error in the \emph{transfer} between two levels, which is non-local in the finite element setting.
Since the levels are nonincreasing, there are at most~$k_0-k_K\leq L$ level changes.
In the error bounds we derive below, the level action tolerance~$\delta_{\mathrm{act}}$ is typically going to be multiplied by the final time~$T$ (since there will be~$K$ inexact steps of size~$\Delta t$, contributing in total~$K\Delta t\delta_{\mathrm{act}}=T\delta_{\mathrm{act}}$ to the overall error) whereas the transfer tolerance~$\delta_{\mathrm{tr}}$ will be multiplied by the maximum number of level transfers~$L$.
\par
For~$y_0\in\mathbb{R}^N$ and the Euler iterates~$y_n\coloneqq(I+\Delta tA)^ny_0$, $n=0,\ldots,K$, we define the projection error quantity
\begin{align}\label{eq:levelwiseProjectionQuantity}
    \begin{aligned}
        \eta\bigl((y_n)_{n=0}^K,(k_n)_{n=0}^K\bigr)
        &\coloneqq
        \max_{0\leq n\leq K}\left\|(I-Q_{k_n}^A)y_n\right\|_E
        +\sum_{n=0}^{K-1}\left\|(Q_{k_{n+1}}-Q_{k_{n+1}}^A)(y_{n+1}-y_n)\right\|_E
        \\&\qquad+2\sum_{\substack{n=0\\k_{n+1}\neq k_n}}^{K-1}\left\|(Q_{k_n}^A-Q_{k_{n+1}}^A)y_n\right\|_E.
    \end{aligned}
\end{align}
The three contributions are the energy projection errors of the Euler iterates, the differences between the~$E$-orthogonal and the energy projections of the increments~$y_{n+1}-y_n=\Delta tAy_n$, and the differences of the energy projections at the (at most~$L$) level changes.
All of them vanish on the finest level, since~$Q_L=Q_L^A=I$.
\par
Based on these definitions, we obtain the following error estimate:

\begin{theorem}[Error of the levelwise Euler iteration without forcing]\label{thm:levelwiseUnforced}
    Let~$y_0\in\mathbb{R}^N$ and~$y_n=(I+\Delta tA)^ny_0$, and assume~\Cref{eq:levelwiseStepErrorUnforced} is fulfilled.
    Then there holds
    \begin{align}
        \max_{0\leq n\leq K}
        \left\|P_{k_n}\overline y_n-y_n\right\|_E
        \leq
        \|\widetilde y_0-y_0\|_E
        +T\delta_{\mathrm{act}}
        +L\delta_{\mathrm{tr}}
        +\eta\bigl((y_n)_{n=0}^K,(k_n)_{n=0}^K\bigr).
        \label{eq:levelwiseUnforcedError}
    \end{align}
\end{theorem}
The proof can be found in~\Cref{sec:proof:thm:levelwiseUnforced}.
\par
In~\Cref{sec:applicationHeatEquation} we will bound all contributions in~$\eta$ explicitly for the example of the heat equation.

\subsection{Levelwise Euler iteration for the Gramian application}
We now formulate the levelwise Euler iteration to approximate the Gramian application, in which the backward-in-time solution of the (unforced) adjoint equation followed by the forward-in-time solution of the (forced) state equation are both replaced by levelwise iterative schemes.
During the backward solve the grid is coarsened whereas in the forward solve the grid is refined in order to account for the forcing coming from higher levels during the backward solve.

\begin{definition}[Levelwise Euler iteration for the Gramian application]\label{def:levelwiseProjectedEuler}
    Let~$K\in\mathbb{N}$ such that~$\Delta t\coloneqq T/K$ satisfies~\Cref{eq:EulerStability}, and let~$0\leq\ell_0\leq\ell_1\leq\cdots\leq\ell_K=L$ be an increasing level sequence (i.e.~from a coarse grid to finer grids).
    Let~$\mathcal{N}_{\varphi,j}\colon\mathbb{R}^{N_{\ell_j}}\to\mathbb{R}^{N_{\ell_{j-1}}}$, $j=1,\ldots,K$, and~$\mathcal{N}_{x,j}\colon\mathbb{R}^{N_{\ell_j}}\times\mathbb{R}^{N_{\ell_j}}\to\mathbb{R}^{N_{\ell_{j+1}}}$, $j=0,\ldots,K-1$, be approximations of the one-step maps
    \begin{align*}
        \Phi_j^\varphi(v)\coloneqq R_{\ell_{j-1}}^{\ell_j}\left(I+\Delta tA_{\ell_j}^*\right)v
        \qquad\text{and}\qquad
        \Phi_j^x(v,w)\coloneqq P_{\ell_j}^{\ell_{j+1}}\left((I+\Delta tA_{\ell_j})v-\Delta tC_{\ell_j}w\right),
    \end{align*}
    respectively.
    Given~$p\in\mathbb{R}^{N}$, define
    \begin{alignat}{3}
        \overline\varphi_K
        &=
        p,\qquad
        &\overline\varphi_{j-1}
        &=
        \mathcal{N}_{\varphi,j}(\overline\varphi_j)\qquad
        &\text{for }j&=K,\ldots,1,
        \label{eq:levelwiseAdjoint}\\
        \overline x_0
        &=
        0,
        &\overline x_{j+1}
        &=
        \mathcal{N}_{x,j}(\overline x_j,\overline\varphi_j)\qquad
        &\text{for }j&=0,\ldots,K-1.
        \label{eq:levelwiseState}
    \end{alignat}
    Thus, $\overline x_j,\overline\varphi_j\in\mathbb{R}^{N_{\ell_j}}$ for~$j=0,\ldots,K$.
    Since~$\ell_K=L$, we define~$\overline\Lambda_K^{\mathrm{lev}}(p) \coloneqq -\overline x_K$.
\end{definition}
The one-step maps may be realized by standard finite element operations, by neural networks, or by combinations thereof.
We assume that
\begin{align}
    \begin{split}
    \left\|
    \mathcal{N}_{\varphi,j}(\overline\varphi_j)-\Phi_j^\varphi(\overline\varphi_j)
    \right\|_{E_{\ell_{j-1}}}
    &\leq
    \begin{cases}
        \Delta t\,\delta_{\mathrm{act}}, & \text{if }\ell_{j-1}=\ell_j,\\
        \Delta t\,\delta_{\mathrm{act}}+\delta_{\mathrm{tr}}, & \text{if }\ell_{j-1}\neq\ell_j,
    \end{cases}
    \qquad
    \text{for }j=1,\ldots,K,\\
    \left\|
    \mathcal{N}_{x,j}(\overline x_j,\overline\varphi_j)-\Phi_j^x(\overline x_j,\overline\varphi_j)
    \right\|_{E_{\ell_{j+1}}}
    &\leq
    \Delta t\,\delta_{\mathrm{act}}
    \qquad
    \text{for }j=0,\ldots,K-1.
    \end{split}
    \label{eq:levelwiseActionError}
\end{align}
As in~\Cref{eq:levelwiseStepErrorUnforced}, $\delta_{\mathrm{tr}}$ accounts for an inexact restriction, which is only required in the adjoint iteration; the state iteration only involves the prolongation.
Since~$A^*=A$, the adjoint iteration in~\Cref{eq:levelwiseAdjoint} is an instance of~\Cref{def:levelwiseUnforced} with~$y_0=p$, $k_n=\ell_{K-n}$ and~$\mathcal{N}_n=\mathcal{N}_{\varphi,K-n}$, and~$\overline\varphi_{K-n}=\overline y_n$ approximates~$\varphi_{K-n}=y_n$.
We therefore define
\begin{align}
    \eta_\varphi
    &\coloneqq
    \eta\bigl((\varphi_{K-n})_{n=0}^K,(\ell_{K-n})_{n=0}^K\bigr),
    \label{eq:levelwiseAdjointProjection}\\
    \eta_x
    &\coloneqq
    \sum_{j=0}^{K-1}\left\|(Q_{\ell_j}-Q_{\ell_j}^A)(x_{j+1}-x_j)\right\|_E
    +\sum_{\substack{j=0\\\ell_{j+1}\neq\ell_j}}^{K-1}\left\|(Q_{\ell_j}^A-Q_{\ell_{j+1}}^A)x_{j+1}\right\|_E,
    \label{eq:levelwiseStateProjection}
\end{align}
where~$\varphi_j$ and~$x_j$ denote the Euler iterates from~\Cref{eq:EulerIter}.

\begin{theorem}[Error of the levelwise Euler iteration for the Gramian application]\label{thm:levelwiseEulerError}
    Assume~\Cref{eq:levelwiseActionError} is satisfied.
    Then, for all~$p\in\mathbb{R}^N$, we have
    \begin{align}
        \left\|
        \overline\Lambda_K^{\mathrm{lev}}(p)-\Lambda p
        \right\|_E
        \leq
        C_\mathrm{Euler}(K)\frac{1}{K}\|p\|_E
        +
        T(1+\beta T)\delta_{\mathrm{act}}
        +
        \beta TL\delta_{\mathrm{tr}}
        +
        \beta T\eta_\varphi
        +
        \eta_x
        \label{eq:levelwiseEulerError}
    \end{align}
    with the constant~$C_\mathrm{Euler}(K)$ from~\Cref{eq:definitionConstantEuler}.
\end{theorem}

\begin{proof}
    By~\Cref{thm:levelwiseUnforced} applied to the adjoint iteration, we have
    \begin{align}
        \max_{0\leq j\leq K}
        \|P_{\ell_j}\overline\varphi_j-\varphi_j\|_E
        \leq
        T\delta_{\mathrm{act}}+L\delta_{\mathrm{tr}}+\eta_\varphi.
        \label{eq:levelwiseAdjointError}
    \end{align}
    For the state iteration, we show in~\Cref{sec:proof:eq:boundGramianApplicationEulerVsLevelwise} that
    \begin{align}
        \|\overline\Lambda_K^{\mathrm{lev}}(p)-\Lambda_K(p)\|_E
        =
        \|\overline x_K-x_K\|_E
        \leq
        T\delta_{\mathrm{act}}
        +\beta T\max_{0\leq j\leq K-1}\|P_{\ell_j}\overline\varphi_j-\varphi_j\|_E
        +\eta_x.
        \label{eq:boundGramianApplicationEulerVsLevelwise}
    \end{align}
    Combining both estimates with~\Cref{thm:EulerLambda} and the triangle inequality proves~\Cref{eq:levelwiseEulerError}.
\end{proof}

The quantities~$\eta_\varphi$ and~$\eta_x$ depend linearly on~$p$ and vanish for the trivial level sequence~$\ell_0=\cdots=\ell_K=L$.
Whether a level sequence with truly coarser levels (i.e.~$\ell_j<L$ for some~$j$) keeps them small depends on the behavior of~$A$ and~$C$.
As is typical for multigrid methods, we envision such a sequence to exist for problems where the solutions are smoothed over time.
In~\Cref{sec:applicationHeatEquation} we show for the heat equation that the level sequence determined by~$h_{\ell_j}^2\leq\varepsilon_h(T-t_{j+1})$ leads to~$\eta_\varphi,\eta_x\lesssim\varepsilon_h\|p\|_E$, up to logarithmic factors.
For general dynamical systems, it might happen that~$\ell_0=\cdots=\ell_K=L$ is the only feasible choice.

\subsection{Levelwise Euler iteration for the right-hand side}\label{sec:levelwiseProjectedEulerIterationRHS}
The right-hand side of~\Cref{eq:linearSys} requires solving the state equation forward in time without forcing, which can be approximated by the levelwise iteration from~\Cref{sec:levelwiseUnforced}.

\begin{definition}[Levelwise Euler iteration for the right-hand side]\label{def:levelwiseProjectedEulerRHS}
    Let~$K\in\mathbb{N}$ such that~$\Delta t\coloneqq T/K$ satisfies~\Cref{eq:EulerStability}, and let~$L=m_0\geq m_1\geq\cdots\geq m_K\geq0$.
    Given an approximation~$\widetilde x^0\in\mathbb{R}^N$ of the initial value~$x^0$, let~$\overline x_0,\ldots,\overline x_K$ be the levelwise iteration from~\Cref{def:levelwiseUnforced} with~$k_n=m_n$ and~$\widetilde y_0=\widetilde x^0$, i.e.
    \begin{align}
        \overline{x}_0
        =
        \widetilde x^0,
        \qquad
        \overline{x}_{j+1}
        =
        \mathcal{N}_j(\overline{x}_j),
        \qquad
        \text{for }j=0,\ldots,K-1.
        \label{eq:levelwiseStateRHS}
    \end{align}
    Thus, $\overline{x}_j\in\mathbb{R}^{N_{m_j}}$ for all~$j=0,\ldots,K$ and~$P_{m_K}\overline{x}_K\in\mathbb{R}^{N}$.
\end{definition}
For the reversed level sequence~$m_j=\ell_{K-j}$ of the Gramian application, the one-step maps~$\Phi_j=R_{\ell_{K-j-1}}^{\ell_{K-j}}(I+\Delta tA_{\ell_{K-j}})$ coincide with the one-step maps~$\Phi_{K-j}^\varphi$ of the adjoint iteration, since~$A^*=A$.
With the Euler iterates~$x_j\coloneqq(I+\Delta tA)^jx^0$, we define
\begin{align}
    \eta_{x^0}
    \coloneqq
    \eta\bigl((x_j)_{j=0}^K,(m_j)_{j=0}^K\bigr).
    \label{eq:levelwiseStateProjectionRHS}
\end{align}
The following result bounds the error in the right-hand side approximation by the levelwise scheme:
\begin{theorem}[Error of the levelwise Euler iteration for the right-hand side]\label{thm:levelwiseEulerErrorRHS}
    Assume~\Cref{eq:levelwiseStepErrorUnforced} is satisfied for the iteration in~\Cref{eq:levelwiseStateRHS}.
    Then there holds
    \begin{align}
        \left\|P_{m_K}\overline{x}_K - e^{AT}x^0\right\|_E
        \leq
        \frac{8}{e^2K}\|x^0\|_E
        +
        \|\widetilde x^0-x^0\|_E
        +
        T\delta_{\mathrm{act}}
        +
        L\delta_{\mathrm{tr}}
        +
        \eta_{x^0}.
        \label{eq:levelwiseEulerErrorRHS}
    \end{align}
\end{theorem}

\begin{proof}
    By the triangle inequality, $\|P_{m_K}\overline{x}_K - e^{AT}x^0\|_E\leq\|P_{m_K}\overline{x}_K - x_K\|_E+\|(I+\Delta tA)^Kx^0-e^{AT}x^0\|_E$.
    The first term is bounded by~\Cref{thm:levelwiseUnforced}, the second one by~\Cref{eq:EulerPowerError} with~$n=K$.
\end{proof}

\begin{remark}[Perturbed initial value]\label{rem:levelwiseEulerErrorRHSPerturbed}
    Due to the contractivity of the one-step maps, an error~$\|\widetilde x^0-x^0\|_E$ in the initial value, for instance from approximating~$x^0$ by a neural network, enters~\Cref{eq:levelwiseEulerErrorRHS} without amplification.
\end{remark}

\section{Neural network approximation theory}\label{sec:NN}
After having established approximation results for approximate versions of the unrolled Richardson iteration and multilevel explicit Euler scheme in the previous sections, we now aim to derive neural network representations of these algorithms.
As an intermediate step before showing the full construction in~\Cref{sec:NNForFTA}, we begin by describing the neural network architecture for the Richardson iteration in~\Cref{sec:NNForRichardson}.
In the following, let~$W(\mathcal{N})$ denote the number of scalar parameters of a neural network~$\mathcal{N}$.

\subsection{Representation of the Richardson iteration by neural networks}\label{sec:NNForRichardson}
The following lemma shows how to construct a neural network that represents an inexact Richardson iteration based on the analysis developed in~\Cref{sec:Richardson}.
\begin{lemma}[Neural network approximation of the Richardson steps]\label{lem:nnFinalAdjoint}
    Let $\alpha>0$, let~$C_{\mathcal M}$ be the bound on the final-time adjoints from~\Cref{sec:problemSetting}, and assume that~$\sup_{\mu\in\mathcal P}\|\Lambda_\mu\|_E\leq C_\Lambda$ for some~$C_\Lambda>0$.
    Let~$\varepsilon>0$ and suppose that neural networks $\mathcal N_b\colon\mathcal{P}\to\mathbb{R}^N$ and $\mathcal N_\Lambda\colon\mathcal{P}\times\{p\in\mathbb{R}^N:\|p\|_E\leq2C_{\mathcal M}+1\}\to\mathbb{R}^N$ satisfy
    \begin{align*}
        \sup_{\mu\in\mathcal P}
        \|\mathcal N_b(\mu)-b_\mu\|_E
        &\leq\delta_b,\\
        \sup_{\substack{\mu\in\mathcal P\\
        \|p\|_E\leq2C_{\mathcal M}+1}}
        \|\mathcal N_\Lambda(\mu,p)-\Lambda_\mu p\|_E
        &\leq\delta_\Lambda,
    \end{align*}
    where~$b_\mu=\alpha\left(e^{A_\mu T}x_\mu^0 - x_\mu^T\right)$ is the right-hand side of~\Cref{eq:linearSys} and~$\delta_b+\alpha\delta_\Lambda\leq\min\{1,\varepsilon/2\}$.
    Then there exists a neural network~$\mathcal{N}_{p^{\mathrm{opt}}}\colon\mathcal{P}\to\mathbb{R}^N$ such that
    \begin{align*}
        \sup_{\mu\in\mathcal P}
        \|\mathcal{N}_{p^{\mathrm{opt}}}(\mu)-\varphi_\mu^{\mathrm{opt}}(T)\|_E
        &\leq\varepsilon,\\
        W(\mathcal{N}_{p^{\mathrm{opt}}})
        &\leq W(\mathcal N_b)+k\bigl(W(\mathcal N_\Lambda)+3\bigr),
    \end{align*}
    where
    \begin{align*}
        q\coloneqq q_{\omega_{\mathrm{opt}}}=\frac{\alpha C_\Lambda}{2+\alpha C_\Lambda}\in(0,1)
        \qquad\text{and}\qquad
        k=\max\left\{1,
        \left\lceil\frac{\log(2C_{\mathcal M}/\varepsilon)}{|\log q|}\right\rceil
        \right\}.
    \end{align*}
\end{lemma}

\begin{proof}
    Choose the fixed step size~$\omega=2/(2+\alpha C_\Lambda)$, which is independent of~$\mu$.
    We compute~$\mathcal N_b(\mu)$ once and apply~$k$ steps of the inexact Richardson iteration~\Cref{eq:inexactRichardson} with initial guess~$\widetilde p^{(0)}=0$, where we evaluate~$\mathcal N_\Lambda(\mu,\widetilde p^{(j)})$ in step~$j$.
    \par
    Since each~$\Lambda_\mu$ is self-adjoint and positive semidefinite with respect to~$\langle\cdot,\cdot\rangle_E$, \Cref{cor:boundedRichardson} shows that all iterates satisfy~$\|\widetilde p^{(j)}\|_E\leq2C_{\mathcal M}+1$, uniformly in~$\mu$.
    Thus, every network evaluation occurs within its approximation domain.
    By~\Cref{thm:inexactRichardson} and the choices of~$k$ and the tolerances, we obtain
    \begin{align*}
        \|\widetilde p^{(k)}-\varphi_\mu^{\mathrm{opt}}(T)\|_E
        \leq q^k C_{\mathcal M}+\delta_b+\alpha\delta_\Lambda
        \leq\varepsilon.
    \end{align*}
    The network~$\mathcal{N}_{p^{\mathrm{opt}}}$ is obtained by stacking these~$k$ steps.
    The parametric data and the output of~$\mathcal{N}_b$ are passed to each step through skip connections, as illustrated in~\Cref{fig:schematicUNetArchitecture}(a).
    Counting the network copies separately gives one copy of~$\mathcal N_b$ and~$k$ copies of~$\mathcal N_\Lambda$.
    Each affine update in~\Cref{eq:inexactRichardson} uses at most three scalar coefficients, $1-\omega$, $\omega$, and~$-\omega\alpha$, shared across all coordinates and counted once per update.
    Including these fixed coefficients gives the asserted parameter bound.
\end{proof}
\subsection{Neural network for approximating the final-time adjoint}\label{sec:NNForFTA}
Finally, we show how to construct a neural network that approximates the final-time adjoint.
The main assumption is that suitable level-action networks exist that represent the Galerkin operators~$A_{\mu,\ell}=R_\ell A_\mu P_\ell$, $A_{\mu,\ell}^*=R_\ell A_\mu^*P_\ell$ and~$C_{\mu,\ell}=R_\ell C_\mu P_\ell$ on every level~$\ell$ up to a prescribed tolerance~$\delta$ and uniformly in the parameter~$\mu\in\mathcal{P}$, together with networks that approximate the restrictions between the levels.
For the example of the heat equation, we describe in~\Cref{sec:applicationHeatEquation} how to derive such networks explicitly.
The following theorem summarizes the main construction of the paper:
\begin{theorem}[Neural network approximation of the final-time adjoint]\label{thm:nnAdjointUNet}
    Let~$\alpha>0$ and~$0<\varepsilon\leq1$, and use the fixed hierarchy~$V_0\subset\cdots\subset V_L$ from~\Cref{sec:levelwiseProjectedEulerIteration}.
    Assume that
    \begin{align*}
        C_{x^0}\coloneqq\sup_{\mu\in\mathcal P}\|x_\mu^0\|_E,
        \qquad
        a\coloneqq\sup_{\mu\in\mathcal P}\|A_\mu\|_E
        \qquad\text{and}\qquad
        \beta\coloneqq\sup_{\mu\in\mathcal P}\|C_\mu\|_E
    \end{align*}
    are finite, and set~$\rho\coloneqq2C_{\mathcal M}+1$,
    \begin{align*}
        R_{\mathrm{in}}
        &\coloneqq
        \max\bigl\{\max\{\rho,C_{x^0}+1\}+T+L,\;T\bigl(\beta(\rho+T+L)+2\bigr)\bigr\},
        \\
        C_\delta
        &\coloneqq
        2+L(1+\beta T)+T(3+2\beta T),
        \qquad
        c_\varepsilon
        \coloneqq
        \max\Bigl\{1,\frac{6\alpha(T\beta\rho+C_{x^0})}{\varepsilon}\Bigr\},
        \\
        K_\varepsilon
        &\coloneqq
        \max\bigl\{\lceil Ta\rceil,\bigl\lceil c_\varepsilon\bigl(4+6\log(6c_\varepsilon)\bigr)\bigr\rceil\bigr\}.
    \end{align*}
    Let~$0<\delta\leq\min\{1,\varepsilon/(6\alpha C_\delta)\}$ and suppose that, for all~$0\leq\ell\leq L$ and~$\ell<m\leq L$, there are level-action networks and restriction networks satisfying
    \begin{align*}
        \sup_{\substack{\mu\in\mathcal P\\\|v\|_{E_\ell}\leq R_{\mathrm{in}}}}
        \|\mathcal N_{A_\ell}(\mu,v)-A_{\mu,\ell}v\|_{E_\ell}
        &\leq\delta,
        &
        \sup_{\substack{\mu\in\mathcal P\\\|v\|_{E_\ell}\leq R_{\mathrm{in}}}}
        \|\mathcal N_{A_\ell^*}(\mu,v)-A_{\mu,\ell}^*v\|_{E_\ell}
        &\leq\delta,
        \\
        \sup_{\substack{\mu\in\mathcal P\\\|v\|_{E_\ell}\leq R_{\mathrm{in}}}}
        \|\mathcal N_{C_\ell}(\mu,v)-C_{\mu,\ell}v\|_{E_\ell}
        &\leq\delta,
        &
        \sup_{\|v\|_{E_m}\leq R_{\mathrm{in}}}
        \|\mathcal N_{R_\ell^m}(v)-R_\ell^m v\|_{E_\ell}
        &\leq\delta.
    \end{align*}
    Assume that the prolongations~$P_\ell^{\ell+1}$, $\ell=0,\ldots,L-1$, admit exact realizations by linear layers with at most~$W_P$ parameters each.
    Assume further that the initial condition and terminal state can be approximated by neural networks~$\mathcal{N}_{x^0}\colon\mathcal{P}\to\mathbb{R}^N$ and~$\mathcal{N}_{x^T}\colon\mathcal{P}\to\mathbb{R}^N$ satisfying
    \begin{align*}
        \sup_{\mu\in\mathcal P}\|\mathcal{N}_{x^0}(\mu)-x_\mu^0\|_E \leq \delta
        \qquad\text{and}\qquad
        \sup_{\mu\in\mathcal P}\|\mathcal{N}_{x^T}(\mu)-x_\mu^T\|_E \leq \delta.
    \end{align*}
    Finally, let~$K\geq K_\varepsilon$ be an integer, $\Delta t\coloneqq T/K$, and let~$0\leq\ell_0\leq\cdots\leq\ell_K=L$ be a level sequence such that
    \begin{align}\label{eq:etaAss}
        \eta_K
        \coloneqq
        \sup_{\substack{\mu\in\mathcal P\\\|p\|_E\leq1}}
        \max\{\eta_\varphi,\eta_x\}
        \leq
        \frac{\varepsilon}{6\alpha\bigl((1+\beta T)\rho+C_{x^0}\bigr)},
    \end{align}
    where~$\eta_\varphi$ and~$\eta_x$ are defined in~\Cref{eq:levelwiseAdjointProjection,eq:levelwiseStateProjection} for~$A_\mu$, $C_\mu$ and~$p$.
    Then there exists a neural network~$\mathcal{N}_{p^{\mathrm{opt}}}\colon\mathcal{P}\to\mathbb{R}^N$, which uses~$K$ explicit Euler steps on the levels~$\ell_0,\ldots,\ell_K$ in each application of the Gramian and in the approximation of the right-hand side, such that
    \begin{align*}
        \sup_{\mu\in\mathcal P}
        \|\mathcal{N}_{p^{\mathrm{opt}}}(\mu)-\varphi_\mu^{\mathrm{opt}}(T)\|_E
        &\leq\varepsilon,\\
        W(\mathcal{N}_{p^{\mathrm{opt}}})
        &\leq C_W\,K
        \log\!\left(\frac{2}{\varepsilon}\right)
        W_{\max},
    \end{align*}
    where~$W_{\max}$ denotes the maximum of~$W(\mathcal N_{x^0})$, $W(\mathcal N_{x^T})$, and~$W(\mathcal N_{A_\ell})$, $W(\mathcal N_{A_\ell^*})$, $W(\mathcal N_{C_\ell})$, $W(\mathcal N_{R_\ell^m})$ over all levels.
    The constant~$C_W$ depends only on~$\alpha$, $T$, $\beta$, $C_{\mathcal M}$, $L$ and~$W_P$.
    It is independent of~$\varepsilon$, $K$ and the parameter counts of the assumed networks.
    Spatially shared coefficients are counted once.
    In particular, for~$K=K_\varepsilon$, there holds
    \begin{align*}
        W(\mathcal{N}_{p^{\mathrm{opt}}})
        \leq
        C_W'\,\varepsilon^{-1}
        \log^2\!\left(\frac{2}{\varepsilon}\right)
        W_{\max},
    \end{align*}
    where~$C_W'$ depends additionally on~$Ta$ and~$C_{x^0}$.
\end{theorem}
The level sequence is always admissible if it is trivial, i.e.~$\ell_0=\cdots=\ell_K=L$, since then~$\eta_K=0$, and no restriction networks are needed.
For the heat equation, we show in~\Cref{sec:applicationHeatEquation} that the level sequence~$h_{\ell_j}^2\leq\varepsilon_h(T-t_{j+1})$ is admissible for~$\varepsilon_h$ proportional to~$\varepsilon$.
The condition~$K\geq Ta$ is the stability condition~\Cref{eq:EulerStability} of the explicit Euler scheme.
For finite element discretizations, $a$ scales like~$h_L^{-2}$, such that~$K_\varepsilon$ and~$C_W'$ depend on the finest mesh width through this condition only.

\begin{proof}
    Throughout the proof, all estimates hold uniformly in~$\mu\in\mathcal P$, and we omit~$\mu$ in the notation.
    By~\Cref{eq:reducedOperatorBound}, $\|A_\ell\|_{E_\ell}=\|A_\ell^*\|_{E_\ell}\leq a$ and~$\|C_\ell\|_{E_\ell}\leq\beta$, and~$K\geq Ta$ is~\Cref{eq:EulerStability}, such that~$\|I+\Delta tA_\ell\|_{E_\ell}=\|I+\Delta tA_\ell^*\|_{E_\ell}\leq1$ for all~$\ell$.
    \par
    \emph{Choice of~$K$.}
    The function~$f(s)\coloneqq(5+3\log s)/s$ is decreasing on~$[1,\infty)$ since~$f'(s)=-(2+3\log s)/s^2<0$.
    Let~$t\coloneqq4+6\log(6c_\varepsilon)$ and~$s^*\coloneqq c_\varepsilon t\geq1$.
    Using~$\log t\leq\log6+(t-6)/6$ (by concavity of~$\log$ it is always below its tangent line), we obtain
    \begin{align*}
        5+3\log s^*
        =
        5+3\log c_\varepsilon+3\log t
        \leq
        2+3\log(6c_\varepsilon)+\frac t2
        =
        t,
    \end{align*}
    i.e.~$f(s^*)\leq1/c_\varepsilon$.
    By~\Cref{eq:definitionConstantEuler}, $C_\mathrm{Euler}(K)/K=T\beta f(K)$, and~$8/(e^2K)\leq5/K\leq f(K)$.
    Moreover, $K\geq K_\varepsilon\geq s^*$ and the monotonicity of~$f$ give~$f(K)\leq f(s^*)\leq1/c_\varepsilon$.
    With the definition of~$c_\varepsilon$, we conclude
    \begin{align}\label{eq:proofNNChoiceK}
        \frac{C_\mathrm{Euler}(K)\rho}{K}+\frac{8C_{x^0}}{e^2K}
        \leq
        (T\beta\rho+C_{x^0})f(K)
        \leq
        \frac{T\beta\rho+C_{x^0}}{c_\varepsilon}
        \leq
        \frac{\varepsilon}{6\alpha}.
    \end{align}
    \par
    \emph{Construction of~$\mathcal N_\Lambda$.}
    For~$\|p\|_E\leq\rho$, we unroll the levelwise iteration from~\Cref{def:levelwiseProjectedEuler} with the one-step networks
    \begin{align*}
        \mathcal N_{\varphi,j}(v)
        &\coloneqq
        \begin{cases}
            v+\Delta t\,\mathcal N_{A_{\ell_j}^*}(\mu,v), & \text{if }\ell_{j-1}=\ell_j,\\
            \mathcal N_{R_{\ell_{j-1}}^{\ell_j}}\bigl(v+\Delta t\,\mathcal N_{A_{\ell_j}^*}(\mu,v)\bigr), & \text{if }\ell_{j-1}\neq\ell_j,
        \end{cases}
        \\
        \mathcal N_{x,j}(v,w)
        &\coloneqq
        P_{\ell_j}^{\ell_{j+1}}\bigl(v+\Delta t\,\mathcal N_{A_{\ell_j}}(\mu,v)-\Delta t\,\mathcal N_{C_{\ell_j}}(\mu,w)\bigr),
    \end{align*}
    and set~$\mathcal N_\Lambda(\mu,p)\coloneqq-\overline x_K$.
    The stored adjoint iterates supply the forcing terms through skip connections, as illustrated in~\Cref{fig:schematicUNetArchitecture}(b).
    The prolongations~$P_{\ell_j}^{\ell_{j+1}}$ are compositions of~$\ell_{j+1}-\ell_j$ prolongations between adjacent levels, and the affine updates are realized exactly by linear layers.
    \par
    We show by backward induction that every input of the networks in the adjoint iteration has norm at most~$R_{\mathrm{in}}$, and that
    \begin{align*}
        \|\overline\varphi_j\|_{E_{\ell_j}}
        \leq
        \rho+\bigl((K-j)\Delta t+n_j\bigr)\delta,
    \end{align*}
    where~$n_j\leq L$ denotes the number of level changes among~$\ell_j,\ldots,\ell_K$.
    The case~$j=K$ follows from~$\overline\varphi_K=p$.
    If the estimate holds for~$j$, then~$\|\overline\varphi_j\|_{E_{\ell_j}}\leq\rho+T+L\leq R_{\mathrm{in}}$ since~$\delta\leq1$, and the assumed accuracy of~$\mathcal N_{A_{\ell_j}^*}$ applies.
    Hence, $w\coloneqq\overline\varphi_j+\Delta t\,\mathcal N_{A_{\ell_j}^*}(\mu,\overline\varphi_j)$ satisfies
    \begin{align*}
        \bigl\|w-(I+\Delta tA_{\ell_j}^*)\overline\varphi_j\bigr\|_{E_{\ell_j}}
        \leq
        \Delta t\,\delta
        \qquad\text{and}\qquad
        \|w\|_{E_{\ell_j}}
        \leq
        \|\overline\varphi_j\|_{E_{\ell_j}}+\Delta t\,\delta
        \leq
        R_{\mathrm{in}}.
    \end{align*}
    If~$\ell_{j-1}\neq\ell_j$, the assumed accuracy of~$\mathcal N_{R_{\ell_{j-1}}^{\ell_j}}$ and~\Cref{eq:levelwiseTransferStability} give
    \begin{align*}
        \bigl\|\mathcal N_{\varphi,j}(\overline\varphi_j)-\Phi_j^\varphi(\overline\varphi_j)\bigr\|_{E_{\ell_{j-1}}}
        \leq
        \bigl\|\mathcal N_{R_{\ell_{j-1}}^{\ell_j}}(w)-R_{\ell_{j-1}}^{\ell_j}w\bigr\|_{E_{\ell_{j-1}}}
        +\bigl\|R_{\ell_{j-1}}^{\ell_j}\bigl(w-(I+\Delta tA_{\ell_j}^*)\overline\varphi_j\bigr)\bigr\|_{E_{\ell_{j-1}}}
        \leq
        \delta+\Delta t\,\delta.
    \end{align*}
    Otherwise, the left-hand side is bounded by~$\Delta t\,\delta$.
    Together with~$\|\Phi_j^\varphi(\overline\varphi_j)\|_{E_{\ell_{j-1}}}\leq\|\overline\varphi_j\|_{E_{\ell_j}}$, this proves the estimate for~$j-1$.
    \par
    Similarly, we show by forward induction that every input of the networks in the state iteration has norm at most~$R_{\mathrm{in}}$, and that
    \begin{align*}
        \|\overline x_j\|_{E_{\ell_j}}
        \leq
        j\Delta t\bigl(\beta(\rho+T+L)+2\bigr).
    \end{align*}
    The case~$j=0$ is immediate.
    If the estimate holds for~$j$, then~$\|\overline x_j\|_{E_{\ell_j}}\leq R_{\mathrm{in}}$ and~$\|\overline\varphi_j\|_{E_{\ell_j}}\leq R_{\mathrm{in}}$, and since~$P_{\ell_j}^{\ell_{j+1}}$ is an isometry by~\Cref{eq:levelwiseTransferStability}, we have
    \begin{align*}
        \bigl\|\mathcal N_{x,j}(\overline x_j,\overline\varphi_j)-\Phi_j^x(\overline x_j,\overline\varphi_j)\bigr\|_{E_{\ell_{j+1}}}
        \leq
        2\Delta t\,\delta.
    \end{align*}
    Together with~$\|\Phi_j^x(\overline x_j,\overline\varphi_j)\|_{E_{\ell_{j+1}}}\leq\|\overline x_j\|_{E_{\ell_j}}+\Delta t\beta\|\overline\varphi_j\|_{E_{\ell_j}}$ and~$\|\overline\varphi_j\|_{E_{\ell_j}}\leq\rho+T+L$, this proves the estimate for~$j+1$.
    \par
    Consequently, \Cref{eq:levelwiseActionError} holds with~$\delta_{\mathrm{act}}=2\delta$ and~$\delta_{\mathrm{tr}}=\delta$.
    The quantities~$\eta_\varphi$ and~$\eta_x$ are sums of norms of linear functions of~$p$, such that~$\beta T\eta_\varphi+\eta_x\leq(1+\beta T)\rho\,\eta_K$ for~$\|p\|_E\leq\rho$.
    Hence, \Cref{thm:levelwiseEulerError} yields
    \begin{align*}
        \sup_{\substack{\mu\in\mathcal P\\
                        \|p\|_E\leq\rho}}
        \|\mathcal N_\Lambda(\mu,p)-\Lambda_\mu p\|_E
        \leq
        \frac{C_\mathrm{Euler}(K)\rho}{K}
        +\bigl(2T(1+\beta T)+\beta TL\bigr)\delta
        +(1+\beta T)\rho\,\eta_K
        \eqqcolon\delta_\Lambda.
    \end{align*}
    \par
    \emph{Construction of~$\mathcal N_b$.}
    We unroll the levelwise iteration from~\Cref{def:levelwiseProjectedEulerRHS} with the reversed level sequence~$m_j\coloneqq\ell_{K-j}$, the initial value~$\overline x_0\coloneqq\mathcal N_{x^0}(\mu)$ and the one-step networks
    \begin{align*}
        \mathcal N_j(v)
        \coloneqq
        \begin{cases}
            v+\Delta t\,\mathcal N_{A_{m_j}}(\mu,v), & \text{if }m_{j+1}=m_j,\\
            \mathcal N_{R_{m_{j+1}}^{m_j}}\bigl(v+\Delta t\,\mathcal N_{A_{m_j}}(\mu,v)\bigr), & \text{if }m_{j+1}\neq m_j,
        \end{cases}
    \end{align*}
    and set
    \begin{align*}
        \mathcal{N}_b(\mu) \coloneqq \alpha P_{m_K}\overline{x}_K-\alpha\mathcal{N}_{x^T}(\mu),
    \end{align*}
    where~$P_{m_K}$ is the composition of~$L-m_K$ prolongations between adjacent levels.
    Since~$\|\overline x_0\|_E\leq C_{x^0}+\delta$, the same arguments as for the adjoint iteration show that all inputs have norm at most~$C_{x^0}+1+T+L\leq R_{\mathrm{in}}$, and that~\Cref{eq:levelwiseStepErrorUnforced} holds with~$\delta_{\mathrm{act}}=\delta_{\mathrm{tr}}=\delta$.
    Since~$A_\mu^*=A_\mu$, the quantity~$\eta_{x^0}$ from~\Cref{eq:levelwiseStateProjectionRHS} coincides with~$\eta_\varphi$ for~$p=x_\mu^0$, see~\Cref{sec:levelwiseProjectedEulerIterationRHS}, and hence~$\eta_{x^0}\leq C_{x^0}\eta_K$.
    Thus, \Cref{thm:levelwiseEulerErrorRHS} and the accuracy of~$\mathcal N_{x^T}$ yield
    \begin{align*}
        \sup_{\mu\in\mathcal{P}} \lVert\mathcal{N}_b(\mu)-b_\mu\rVert_E
        \leq
        \alpha\Bigl(\frac{8C_{x^0}}{e^2K}+(2+T+L)\delta+C_{x^0}\eta_K\Bigr)
        \eqqcolon\delta_b.
    \end{align*}
    \par
    \emph{Richardson iteration.}
    By~\Cref{eq:proofNNChoiceK}, the definition of~$C_\delta$ and the assumptions on~$\delta$ and~$\eta_K$, there holds
    \begin{align*}
        \delta_b+\alpha\delta_\Lambda
        =
        \alpha\Bigl(\frac{C_\mathrm{Euler}(K)\rho}{K}+\frac{8C_{x^0}}{e^2K}\Bigr)
        +\alpha C_\delta\delta
        +\alpha\bigl((1+\beta T)\rho+C_{x^0}\bigr)\eta_K
        \leq
        \frac{\varepsilon}{6}+\frac{\varepsilon}{6}+\frac{\varepsilon}{6}
        =\min\Bigl\{1,\frac{\varepsilon}{2}\Bigr\}.
    \end{align*}
    By~\Cref{ass:selfAdjointDissipative}, we have~$\|e^{A_\mu t}\|_E\leq1$ for~$t\geq0$, and therefore~\Cref{eq:lambdaDef} gives~$\|\Lambda_\mu\|_E\leq T\beta$.
    We apply~\Cref{lem:nnFinalAdjoint} with~$C_\Lambda\coloneqq\max\{1,T\beta\}$.
    By computing~$\mathcal N_b(\mu)$ once and stacking the Richardson steps with the fixed step size and iteration count~$k$ specified there, this constructs a neural network~$\mathcal{N}_{p^{\mathrm{opt}}}$ satisfying
    \begin{align*}
        \sup_{\mu\in\mathcal P} \|\mathcal{N}_{p^{\mathrm{opt}}}(\mu)-\varphi_\mu^{\mathrm{opt}}(T)\|_E \leq \varepsilon.
    \end{align*}
    \par
    \emph{Parameter count.}
    Each of the~$K$ steps of~$\mathcal N_\Lambda$ uses one copy of each of the three level-action networks and two affine updates with at most three scalar coefficients each.
    In addition, the adjoint iteration uses at most~$L$ restriction networks, and the state iteration at most~$L$ prolongations between adjacent levels.
    The same holds for~$\mathcal N_b$ with one level-action network per step, plus the networks~$\mathcal N_{x^0}$ and~$\mathcal N_{x^T}$, the prolongation~$P_{m_K}$ and the final affine combination.
    Using~$W_{\max}\geq1$, we obtain
    \begin{align*}
        W(\mathcal N_\Lambda)
        &\leq (K+L)(3W_{\max}+W_P+6),\\
        W(\mathcal{N}_b)
        &\leq (K+L+2)(W_{\max}+W_P+3),\\
        W(\mathcal{N}_{p^{\mathrm{opt}}})
        &\leq W(\mathcal N_b)
        +k\bigl(W(\mathcal N_\Lambda)+3\bigr)\\
        &\leq
        (k+1)(K+L+2)(W_P+12)W_{\max}
        \leq
        2(L+3)(W_P+12)\,kKW_{\max}.
    \end{align*}
    Since~$\varepsilon\leq1$, the choice of~$k$ in~\Cref{lem:nnFinalAdjoint} gives
    \begin{align*}
        k
        \leq
        1+\frac{\max\{0,\log(2C_{\mathcal M}/\varepsilon)\}}{|\log q|}
        \leq
        \Bigl(\frac{1}{\log2}+\frac{1+\max\{0,\log C_{\mathcal M}\}/\log2}{|\log q|}\Bigr)\log\Bigl(\frac2\varepsilon\Bigr),
    \end{align*}
    where we used that~$1 \leq \log(2/\varepsilon)/\log 2$ and where~$q$ depends only on~$\alpha$ and~$C_\Lambda=\max\{1,T\beta\}$.
    This proves the first parameter bound.
    Finally, with~$c_1\coloneqq\max\{1,6\alpha(T\beta\rho+C_{x^0})\}$, we have~$c_\varepsilon\leq c_1/\varepsilon$, and hence
    \begin{align*}
        K_\varepsilon
        \leq
        Ta+2+\frac{c_1}{\varepsilon}\Bigl(4+6\log(6c_1)+6\log\frac1\varepsilon\Bigr)
        \leq
        \Bigl(\frac{Ta+2+c_1(4+6\log(6c_1))}{\log2}+6c_1\Bigr)\varepsilon^{-1}\log\Bigl(\frac2\varepsilon\Bigr),
    \end{align*}
    which proves the parameter bound for~$K=K_\varepsilon$.
\end{proof}

Altogether, \Cref{thm:nnAdjointUNet} shows that we can construct a neural network that approximates the optimal final-time adjoint as a function of the parameter~$\mu\in\mathcal{P}$ up to a given tolerance~$\varepsilon>0$ when suitable level-action networks for~$A_{\mu,\ell}$, $A^*_{\mu,\ell}$ and~$C_{\mu,\ell}$, restriction networks, and networks for the initial condition and the target state are available that approximate the respective maps up to a prescribed tolerance~$\delta>0$.
Furthermore, the result provides an upper bound for the number of weights of the network in terms of the tolerance~$\varepsilon$ as well as the number of weights of the assumed networks.
The construction follows the idea discussed in~\Cref{sec:HighLevelDescription} and visualized in~\Cref{fig:schematicUNetArchitecture}.

\section{Application to the control of a parametrized heat equation}\label{sec:applicationHeatEquation}
In the following, we apply the previous results to the example of a parametrized heat equation with parametric diffusion coefficient and distributed control that acts as forcing term on the entire domain.
The problem we consider thus reads
\begin{gather*}
    \min_{u}\;J_\mu(u)=\frac{1}{2}\left[
        \alpha\left\|x_\mu(T)-x_\mu^T\right\|_{L^2(\Omega)}^2
        + \gamma^{-1}
        \int_0^T \left\|u(t)\right\|_{L^2(\Omega)}^2\,\mathrm{d}t
    \right]\\
    \text{s.t.}\qquad
    \begin{aligned}[t]
        \partial_t x_\mu(t) - \nabla\cdot\big(\kappa_\mu\nabla x_\mu(t)\big) &= u(t) &\qquad& \text{in }(0,T)\times\Omega,\\
        x_\mu(t) &= 0 && \text{on }(0,T)\times\partial\Omega,\\
        x_\mu(0) &= x_\mu^0 && \text{in }\Omega
    \end{aligned}
\end{gather*}
for some $\gamma >0$.
Let~$M_L$ and~$\mathcal{K}_{\mu,L}$ be the standard consistent~$P_1$ finite element mass and stiffness matrices,
\begin{align*}
    (M_L)_{ik}
    =
    \int_\Omega\eta_i^L\eta_k^L\,dx
    \qquad\text{and}\qquad
    (\mathcal{K}_{\mu,L})_{ik}
    =
    \int_\Omega
    \kappa_\mu
    \nabla\eta_i^L\cdot\nabla\eta_k^L\,dx,
\end{align*}
on the finest level of the Freudenthal--Kuhn triangulations from~\Cref{sec:levelwiseProjectedEulerIteration}.
The semi-discretized heat equation~$M_L\dot{x}_\mu=-\mathcal{K}_{\mu,L}x_\mu+M_Lu$ with distributed control is of the form~\Cref{eq:descriptorSystem} with
\begin{align*}
    E\coloneqq h_L^{-d}M_L,
    \qquad
    \widetilde{A}_\mu\coloneqq-h_L^{-d}\mathcal{K}_{\mu,L},
    \qquad
    \widetilde{B}_\mu\coloneqq E
    \qquad\text{and}\qquad
    V\coloneqq\gamma^{-1}E.
\end{align*}
Hence, $A_\mu=E^{-1}\widetilde{A}_\mu=-M_L^{-1}\mathcal{K}_{\mu,L}$, and since~$\mathcal{K}_{\mu,L}$ is symmetric and positive definite, \Cref{ass:selfAdjointDissipative} holds and~$A_\mu^*=A_\mu$.
Moreover, $B_\mu=I$, $B_\mu^*=V^{-1}\widetilde{B}_\mu^\top=\gamma I$, and therefore~$C_\mu=B_\mu B_\mu^*=\gamma I$ and~$\beta=\|C_\mu\|_E=\gamma$.
The scaling by~$h_L^{-d}$ does not change~$A_\mu$, but ensures that~$\|\cdot\|_E=h_L^{-d/2}\|\cdot\|_{L^2(\Omega)}$ is uniformly equivalent to the Euclidean norm: by~\Cref{lem:transferOperatorProperties}(e), \Cref{eq:normEquivalenceE} holds with~$c_E=(d+2)^{-1/2}$ and~$C_E=1$, independently of~$h_L$.
By~\Cref{lem:transferOperatorProperties}(d), the Galerkin operators from~\Cref{sec:levelwiseProjectedEulerIteration} are given by
\begin{align*}
    A_{\mu,\ell}
    =
    R_\ell A_\mu P_\ell
    =
    -M_\ell^{-1}\mathcal{K}_{\mu,\ell},
    \qquad
    \mathcal{K}_{\mu,\ell}
    \coloneqq
    P_\ell^\top\mathcal{K}_{\mu,L}P_\ell
    \qquad\text{and}\qquad
    C_{\mu,\ell}=\gamma I,
\end{align*}
where~$\mathcal{K}_{\mu,\ell}$ is the stiffness matrix of~$\kappa_\mu$ with respect to the Lagrange basis of~$V_\ell$.
\par
We assume that the diffusion coefficients are uniformly elliptic and uniformly Lipschitz continuous, i.e.~$\kappa_\mu\in W^{1,\infty}(\Omega)$ with
\begin{align}
    0
    <
    \kappa_{\min}
    \leq
    \kappa_\mu(x)
    \leq
    \kappa_{\max}
    \qquad\text{and}\qquad
    \|\nabla\kappa_\mu\|_{L^\infty(\Omega)}
    \leq
    \kappa_{\mathrm{Lip}}
    \label{eq:uniformEllipticity}
\end{align}
for almost every~$x\in\Omega$ and all~$\mu\in\mathcal P$.
The Lipschitz continuity ensures~$H^2$-regularity of the corresponding elliptic problem on the convex domain~$\Omega$, which yields the following approximation property of the energy projections from~\Cref{sec:levelwiseProjectedEulerIteration}.
In the finite element setting, these are the Ritz projections with respect to the bilinear form~$(v,w)\mapsto\int_\Omega\kappa_\mu\nabla v\cdot\nabla w\,dx$.
\begin{lemma}[Approximation property of the Ritz projection]\label{lem:ritzApproximation}
    Assume~\Cref{eq:uniformEllipticity} is fulfilled.
    Then there exists a constant~$C_R>0$ depending only on~$d$, $\kappa_{\min}$, $\kappa_{\max}$ and~$\kappa_{\mathrm{Lip}}$ such that
    \begin{align*}
        \|(I-Q_\ell^A)w\|_E
        \leq
        C_Rh_\ell^2\|A_\mu w\|_E
        \qquad\text{for all }w\in\mathbb R^{N_L},\ \ell=0,\ldots,L\text{ and }\mu\in\mathcal P.
    \end{align*}
\end{lemma}
The proof can be found in~\Cref{sec:proof:lem:ritzApproximation}.
\par
Let~$K\in\mathbb{N}$ be such that~$\Delta t=T/K$ satisfies~\Cref{eq:EulerStability} uniformly in~$\mu$, i.e.~$\Delta t\sup_{\mu\in\mathcal P}\|A_\mu\|_E\leq1$, and set~$t_j\coloneqq j\Delta t$.
For~$0<\varepsilon_h\leq1$, we choose~$\ell_{K-1}=\ell_K\coloneqq L$ and, for~$j=0,\ldots,K-2$, the coarsest level~$\ell_j$ with
\begin{align}
    h_{\ell_j}^2\leq\varepsilon_h(T-t_{j+1}),
    \qquad\text{that is}\qquad
    \ell_j
    \coloneqq
    \min\left\{L,\max\left\{0,\left\lceil\log_2\left(\frac{h_0}{\sqrt{\varepsilon_h(T-t_{j+1})}}\right)\right\rceil\right\}\right\},
    \label{eq:heatLevelSelection}
\end{align}
where~$\ell_j=L$ if no level satisfies the inequality.
Since~$T-t_{j+1}$ decreases in~$j$, the sequence~$\ell_0\leq\cdots\leq\ell_K=L$ is nondecreasing, and~$h_{\ell_j}^2\leq\varepsilon_h(T-t_{j+1})$ holds whenever~$\ell_j<L$.
In contrast to the classical choice~$h\sim\varepsilon_h$, the mesh width scales like~$\sqrt{\varepsilon_h}$, which is due to the second-order accuracy~$h_\ell^2$ of the Ritz projection in~$L^2$.
The shift from~$t_j$ to~$t_{j+1}$ ensures that the final step, in which the adjoint has not yet been smoothed, is computed on the finest level.
For~$L\geq1$, let further
\begin{align}\label{eq:defCh}
    C_h
    \coloneqq
    1+\log\max\Bigl\{1,\frac{T\varepsilon_h}{h_{L-1}^2}\Bigr\}.
\end{align}
We start by showing approximation errors for the levelwise scheme applied to the heat equation.
The following result does not involve neural network approximation errors yet, but mainly provides bounds on the multilevel error contributions from~\Cref{eq:levelwiseAdjointProjection,eq:levelwiseStateProjection,eq:levelwiseStateProjectionRHS}.
The neural network construction is shown below in~\Cref{thm:cnnHeatAdjoint}.

\begin{corollary}[Levelwise approximation for a parametrized heat equation]\label{cor:levelwiseHeatEquation}
    Assume~\Cref{eq:uniformEllipticity} is satisfied, $L\geq1$, $\Delta t\sup_{\mu\in\mathcal P}\|A_\mu\|_E\leq1$, and let~$\ell_0,\ldots,\ell_K$ be given by~\Cref{eq:heatLevelSelection} for some $0<\varepsilon_h\leq 1$.
    Then, for all~$\mu\in\mathcal P$, $p\in\mathbb{R}^{N}$ and~$x^0\in\mathbb{R}^N$, the projection quantities from~\Cref{eq:levelwiseAdjointProjection,eq:levelwiseStateProjection,eq:levelwiseStateProjectionRHS} with the reversed level sequence~$m_j=\ell_{K-j}$ satisfy
    \begin{align}
        \eta_\varphi
        \leq
        C_R\Bigl(\frac1e+\frac{8}{e^2}C_h+\frac4eL\Bigr)\varepsilon_h\|p\|_E,
        \qquad
        \eta_x
        \leq
        C_R\gamma T\Bigl(\frac4e+2L\Bigr)\varepsilon_h\|p\|_E,
        \label{eq:heatProjectionBounds}
    \end{align}
    and~$\eta_{x^0}\leq C_R\Bigl(\frac1e+\frac{8}{e^2}C_h+\frac4eL\Bigr)\varepsilon_h\|x^0\|_E$.
\end{corollary}
The bounds depend on the finest mesh width~$h_L$ only logarithmically, through the number of levels~$L$ and through~$C_h$.
In particular, choosing~$\varepsilon_h$ proportional to the target accuracy, the level sequence from~\Cref{eq:heatLevelSelection} is admissible in~\Cref{thm:nnAdjointUNet}.

\begin{proof}
    We omit~$\mu$, and write~$A=A_\mu=A^*$, $F\coloneqq I+\Delta tA$ and~$Q_\ell^A$ for the energy projections.
    All terms involving the level~$L$ vanish since~$Q_L=Q_L^A=I$.
    Throughout, we use~\Cref{lem:ritzApproximation} and the discrete smoothing estimates~\Cref{eq:discreteSmoothing}.
    Moreover, for~$0\leq\ell\leq m\leq L$, applying~\Cref{lem:ritzApproximation} on both levels and using~$h_m\leq h_\ell$ gives
    \begin{align}
        \|(Q_m^A-Q_\ell^A)w\|_E
        =
        \|(I-Q_\ell^A)w-(I-Q_m^A)w\|_E
        \leq
        2C_Rh_\ell^2\|Aw\|_E.
        \label{eq:heatRitzDifference}
    \end{align}
    \par
    \emph{Adjoint.}
    The adjoint iterates are~$y_n\coloneqq\varphi_{K-n}=F^np$ on the levels~$k_n\coloneqq\ell_{K-n}$, with~$k_0=k_1=L$.
    By~\Cref{eq:heatLevelSelection}, there holds~$h_{k_n}^2\leq\varepsilon_h(n-1)\Delta t$ whenever~$k_n<L$.
    We bound the three contributions to~$\eta_\varphi$ in~\Cref{eq:levelwiseProjectionQuantity}.
    First, if~$k_n<L$, then~$n\geq2$ and
    \begin{align*}
        \|(I-Q_{k_n}^A)y_n\|_E
        \leq
        C_Rh_{k_n}^2\|AF^np\|_E
        \leq
        C_R\varepsilon_h\frac{(n-1)\Delta t}{en\Delta t}\|p\|_E
        \leq
        \frac{C_R}{e}\varepsilon_h\|p\|_E.
    \end{align*}
    Second, by~\Cref{lem:ritzProperties}(c) and~$y_{n+1}-y_n=\Delta tAF^np$, if~$k_{n+1}<L$, then
    \begin{align*}
        \|(Q_{k_{n+1}}-Q_{k_{n+1}}^A)(y_{n+1}-y_n)\|_E
        \leq
        2C_Rh_{k_{n+1}}^2\Delta t\|A^2F^np\|_E
        \leq
        2C_R\varepsilon_hn\Delta t\,\Delta t\frac{4}{e^2(n\Delta t)^2}\|p\|_E
        =
        \frac{8C_R}{e^2}\frac{\varepsilon_h}{n}\|p\|_E.
    \end{align*}
    Since~$k_{n+1}<L$ requires~$h_{L-1}^2\leq\varepsilon_hn\Delta t$, i.e.~$n\geq n_0\coloneqq h_{L-1}^2/(\varepsilon_h\Delta t)$, the sum over these~$n$ is bounded by
    \begin{align*}
        \frac{8C_R}{e^2}\varepsilon_h\|p\|_E\sum_{n=\max\{1,\lceil n_0\rceil\}}^{K-1}\frac1n
        \leq
        \frac{8C_R}{e^2}\varepsilon_h\|p\|_E\Bigl(1+\log\max\Bigl\{1,\frac{K}{n_0}\Bigr\}\Bigr)
        =
        \frac{8C_R}{e^2}C_h\varepsilon_h\|p\|_E.
    \end{align*}
    Third, if~$k_{n+1}<k_n$, then \Cref{eq:heatRitzDifference} gives
    \begin{align*}
        2\|(Q_{k_n}^A-Q_{k_{n+1}}^A)y_n\|_E
        \leq
        4C_Rh_{k_{n+1}}^2\|AF^np\|_E
        \leq
        4C_R\varepsilon_h\frac{n\Delta t}{en\Delta t}\|p\|_E
        =
        \frac{4C_R}{e}\varepsilon_h\|p\|_E,
    \end{align*}
    and there are at most~$L$ level changes.
    This proves the bound for~$\eta_\varphi$.
    \par
    \emph{Right-hand side.}
    Since~$A^*=A$, the iterates~$x_j=F^jx^0$ on the levels~$m_j=\ell_{K-j}$ coincide with the adjoint iterates for~$p=x^0$, such that~$\eta_{x^0}$ satisfies the same bound as~$\eta_\varphi$ with~$\|x^0\|_E$ instead of~$\|p\|_E$.
    \par
    \emph{State.}
    Since~$C=\gamma I$ commutes with~$A$, we show in~\Cref{sec:proof:eq:heatStateRepresentation} that the Euler iterates from~\Cref{eq:EulerIter} satisfy
    \begin{align}
        Ax_j
        =
        \gamma F^{K-j+1}(I-F^{2j})(I+F)^{-1}p
        \qquad\text{and}\qquad
        Ax_j-C\varphi_j
        =
        -\gamma F^{K-j}(I+F^{2j+1})(I+F)^{-1}p.
        \label{eq:heatStateRepresentation}
    \end{align}
    All operators in~\Cref{eq:heatStateRepresentation} are functions of~$A$, and~\Cref{eq:EulerStability} implies that the spectrum of~$F$ is contained in~$[0,1)$.
    Hence, $\|F\|_E\leq1$, $\|I-F^{2j}\|_E\leq1$ and~$\|(I+F)^{-1}\|_E\leq1$, and therefore~$\|Ax_j\|_E\leq\gamma\|p\|_E$.
    Moreover, \Cref{eq:discreteSmoothing} gives
    \begin{align*}
        \|A(Ax_j-C\varphi_j)\|_E
        \leq
        \gamma\bigl(\|AF^{K-j}\|_E+\|AF^{K+j+1}\|_E\bigr)\|p\|_E
        \leq
        \frac{2\gamma}{e(T-t_j)}\|p\|_E
    \end{align*}
    for~$j<K$.
    If~$\ell_j<L$, then~$h_{\ell_j}^2\leq\varepsilon_h(T-t_{j+1})\leq\varepsilon_h(T-t_j)$, and~\Cref{lem:ritzProperties}(c) yields
    \begin{align*}
        \|(Q_{\ell_j}-Q_{\ell_j}^A)(x_{j+1}-x_j)\|_E
        \leq
        2C_Rh_{\ell_j}^2\Delta t\|A(Ax_j-C\varphi_j)\|_E
        \leq
        \frac{4C_R\gamma}{e}\Delta t\,\varepsilon_h\|p\|_E,
    \end{align*}
    where we used that~$x_{j+1}-x_j=\Delta t(Ax_j-C\varphi_j)$.
    Summation over~$j$ gives at most~$4C_R\gamma T\varepsilon_h\|p\|_E/e$.
    Finally, if~$\ell_j<\ell_{j+1}$, then~\Cref{eq:heatRitzDifference}, $h_{\ell_j}^2\leq\varepsilon_h(T-t_{j+1})\leq\varepsilon_hT$ and~$\|Ax_{j+1}\|_E\leq\gamma\|p\|_E$ lead to
    \begin{align*}
        \|(Q_{\ell_j}^A-Q_{\ell_{j+1}}^A)x_{j+1}\|_E
        \leq
        2C_Rh_{\ell_j}^2\|Ax_{j+1}\|_E
        \leq
        2C_R\gamma T\varepsilon_h\|p\|_E,
    \end{align*}
    and there are at most~$L$ level changes.
    This proves the bound for~$\eta_x$.
\end{proof}

\begin{remark}[Temporal coarsening]
    The condition in~\Cref{eq:EulerStability} corresponds to the classical explicit Euler stability condition~$\Delta t\lesssim h_L^2/\kappa_\mathrm{max}$.
    In particular, this implies~$\Delta t\lesssim h_\ell^2$ for all~$0\leq\ell\leq L$ since~$h_0\geq\cdots\geq h_L$.
    Due to the spatial coarsening over time, the condition thus loosens for larger~$h_\ell>h_L$ as well.
    Therefore, it would be possible to choose larger time steps at later times.
    We do not pursue this direction here further since it would introduce additional complications into the analysis.
\end{remark}

When approximating the levelwise iteration by a neural network as in~\Cref{thm:nnAdjointUNet}, the level-action networks have to approximate the Galerkin operators~$A_{\mu,\ell}=-M_\ell^{-1}\mathcal{K}_{\mu,\ell}$, and the restriction networks the restrictions~$R_\ell^m=M_\ell^{-1}(P_\ell^m)^\top M_m$.
Both require applying the inverse~$M_\ell^{-1}$ of the mass matrix on the respective level, which cannot be represented as a convolutional layer since it is not a local operation.
We therefore replace multiplication by~$M_\ell^{-1}$ with approximately solving a linear system involving~$M_\ell$, using Richardson iteration.
Applying the mass matrix~$M_\ell$, the stiffness matrix~$\mathcal{K}_{\mu,\ell}$ and the transposed prolongation~$(P_\ell^m)^\top$ constitutes a local operation and can be expressed by a suitable convolutional layer, see the proof of~\Cref{thm:cnnHeatAdjoint}.
To analyze the corresponding error of the Richardson iteration, we transfer~\Cref{thm:Richardson-general} to the case~$G=M_L$ with the Euclidean inner product, using spectral properties of the mass matrix on the Freudenthal--Kuhn triangulations from~\Cref{sec:levelwiseProjectedEulerIteration}.
\begin{lemma}[Convergence of the Richardson iteration for the mass matrix]\label{lem:massMatrixRichardson}
    Let~$M\in\mathbb{R}^{N\times N}$ be the mass matrix for~$P^1$ finite elements on a Freudenthal--Kuhn triangulation of~$\Omega$ with mesh size~$h>0$ (see~\Cref{sec:levelwiseProjectedEulerIteration}) and let~$b\in\mathbb{R}^N$.
    Let further~$x^*\in\mathbb{R}^N$ fulfill~$Mx^*=b$.
    Consider the Richardson iteration
    \begin{align*}
        x^{(k+1)} = x^{(k)}+\omega\left(b-Mx^{(k)}\right) \qquad\text{for }k\in\mathbb{N}_0
    \end{align*}
    for some starting point~$x^{(0)}\in\mathbb{R}^N$ and with step size~$\omega=\frac{2d+4}{h^d(d+3)}$.
    Then the iterates satisfy
    \begin{align*}
        \left\|x^{(k)}-x^*\right\|_2 \leq \left(\frac{d+1}{d+3}\right)^k\left\|x^{(0)}-x^*\right\|_2.
    \end{align*}
    For~$M=M_\ell$, the same estimate holds with~$\|\cdot\|_2$ replaced by~$\|\cdot\|_{E_\ell}$.
\end{lemma}
The proof of this lemma can be found in~\Cref{sec:proof:lem:massMatrixRichardson}.
\par
We now state the final result for constructing a neural network that approximates the optimal final-time adjoint in the case of the distributed control of the heat equation with parametric diffusion coefficient.

\begin{theorem}[Neural network approximation of the optimal final-time adjoint]\label{thm:cnnHeatAdjoint}
    Let~$\alpha,T,\gamma>0$.
    Consider the optimal control problem from~\Cref{sec:problemSetting} for the finite element heat system with~$E$, $\widetilde{A}_\mu$, $\widetilde{B}_\mu$ and~$V$ as at the beginning of this section, i.e.~$A_\mu=-M_L^{-1}\mathcal{K}_{\mu,L}$ and~$C_\mu=\gamma I$, on a fixed hierarchy~$V_0\subset\cdots\subset V_L\subset H_0^1(\Omega)$ with~$L\geq1$ on the Freudenthal--Kuhn triangulations of~$\Omega=(0,1)^2$ from~\Cref{sec:levelwiseProjectedEulerIteration}, i.e.~every grid square is divided along the same diagonal.
    Assume~\Cref{eq:uniformEllipticity} is fulfilled and that each~$\kappa_\mu$ is continuous and piecewise affine on~$\mathcal T_L$.
    Suppose that, for some~$C_{\mathrm{data}}>0$, we have
    \begin{align*}
        \sup_{\mu\in\mathcal P}
        \bigl(\|x_\mu^0\|_E+\|x_\mu^T\|_E\bigr)
        \leq C_{\mathrm{data}}.
    \end{align*}
    Let~$\bfkappa_\mu$ denote the full nodal image of~$\kappa_\mu$, including its boundary values.
    Identify~$x_\mu^0$, $x_\mu^T$, and~$\varphi_\mu^{\mathrm{opt}}(T)$ with their zero extensions to the same grid and denote by~$\widehat{V}_L$ the finite element space corresponding to the grid including boundary nodes.
    For zero-extended images, the norm~$\|\cdot\|_E$ is evaluated on the interior nodal values.
    \par
    Let~$\sigma\in L^\infty_{\mathrm{loc}}(\mathbb R)$ be three times continuously differentiable near some~$s_0\in\mathbb R$, with~$\sigma''(s_0)\neq0$.
    \par
    Then, for every~$0<\varepsilon\leq1$, there exists a neural network~
    \begin{align*}
        \mathcal{N}_{p^{\mathrm{opt}}}\colon\mathbb{R}^{3\times\dim\widehat{V}_L} \to \mathbb{R}^{\dim\widehat{V}_L}
    \end{align*}
    with activation~$\sigma$, three input channels and one output channel on the full nodal grid, whose output vanishes at the boundary nodes, such that
    \begin{align*}
        \sup_{\mu\in\mathcal P}
        \bigl\|
        \mathcal{N}_{p^{\mathrm{opt}}}(\bfkappa_\mu,x_\mu^0,x_\mu^T)
        -\varphi_\mu^{\mathrm{opt}}(T)
        \bigr\|_E
        &\leq\varepsilon,\\
        W(\mathcal{N}_{p^{\mathrm{opt}}})
        &\leq C_W\varepsilon^{-1}
        \log^3\!\left(\frac{2}{\varepsilon}\right).
    \end{align*}
    The network uses the levelwise iteration with the level sequence from~\Cref{eq:heatLevelSelection} for some~$\varepsilon_h$ proportional to~$\varepsilon$.
    The constant~$C_W$ depends only on~$\alpha$, $T$, $\gamma$, $C_{\mathrm{data}}$, $\kappa_{\min}$, $\kappa_{\max}$, $\kappa_{\mathrm{Lip}}$, $\sigma$, and the fixed spatial hierarchy, in particular~$h_L$.
    It is independent of~$\varepsilon$ and the dimension of the original parameter space.
    Spatially shared coefficients are counted once.
\end{theorem}

\begin{proof}
    We apply~\Cref{thm:nnAdjointUNet} with the parameter~$\mu$ replaced by the network input~$(\bfkappa_\mu,x_\mu^0,x_\mu^T)$.
    That is, all networks constructed below act on these images instead of~$\mu$: the networks~$\mathcal N_{x^0}$ and~$\mathcal N_{x^T}$ select the respective input channel, and the level-action networks use the channel~$\bfkappa_\mu$ in addition to the state or adjoint input.
    Since all estimates in~\Cref{thm:nnAdjointUNet} hold uniformly in~$\mu$, the resulting bounds do not depend on how~$\mu$ is parametrized, which explains the independence of the dimension of the original parameter space.
    Let us fix~$K\coloneqq K_\varepsilon\geq\lceil Ta\rceil$, so that~$\Delta t\,a\leq1$ as required in~\Cref{cor:levelwiseHeatEquation}.
    We now verify the assumptions of~\Cref{thm:nnAdjointUNet}.
    \par
    By~\Cref{eq:CM}, we may choose~$C_{\mathcal M}=\alpha C_{\mathrm{data}}$ and observe that~$C_{x^0}\leq C_{\mathrm{data}}$.
    Moreover, $a\lesssim\kappa_\mathrm{max}h_L^{-2}<\infty$ due to the fixed finest mesh and the upper bound~$\kappa_{\max}$ in~\Cref{eq:uniformEllipticity}, and~$\beta=\gamma$.
    \Cref{cor:levelwiseHeatEquation} ensures that the level sequence from~\Cref{eq:heatLevelSelection} fulfills~$\eta_K\leq C_{\mathrm{proj}}\varepsilon_h\leq \frac{\varepsilon}{6\alpha\bigl((1+\beta T)\rho+C_{x^0}\bigr)}$ as in \Cref{eq:etaAss} when choosing~$\varepsilon_h=c\varepsilon$ with 
    \begin{align*}
        c\coloneqq\min\left\{1,\frac{1}{6\alpha C_{\mathrm{proj}}\bigl((1+\gamma T)\rho+C_{\mathrm{data}}\bigr)}\right\},
    \end{align*}
    where~$\rho\coloneqq2C_{\mathcal M}+1$ and~$C_{\mathrm{proj}}$ is a uniform upper bound on both prefactors of~$\varepsilon_h\|p\|_E$ in~\Cref{eq:heatProjectionBounds} defined as
    \begin{align*}
        C_{\mathrm{proj}}\coloneqq C_R\max\Bigl\{\frac1e+\frac{8}{e^2}\overline C_h+\frac4eL,\ \gamma T\Bigl(\frac4e+2L\Bigr)\Bigr\},
        \qquad
        \text{with }\overline C_h\coloneqq1+\log\max\Bigl\{1,\frac{T}{h_{L-1}^2}\Bigr\}\geq C_h.
    \end{align*}
    \par
    \emph{Convolutional realization.}
    We remark that the construction uses~$d=2$ only in the convolutional realization.
    The channel selections~$\mathcal N_{x^0}$ and~$\mathcal N_{x^T}$ for~$x_\mu^0$ and~$x_\mu^T$ as well as~$C_{\mu,\ell}=\gamma I$ are realized exactly by linear layers. By~\cite[Remark~19]{heiss2023multilevel}, adjacent prolongations and their transposes are realized by transposed and strided convolutions, respectively. Moreover, the mass matrix is represented by a~$3\times3$ convolution with seven nonzero entries since, for every interior node~$j$,
    \begin{align*}
        (M_\ell v)_j=\frac{h_\ell^2}{12}\Bigl(6v_j+\sum_{i\in\operatorname{Neigh2D}(j)\setminus\{j\}}v_i\Bigr),
    \end{align*}
    where~$\operatorname{Neigh2D}(j)$ comprises vertex~$j$ and its six adjacent vertices on level~$\ell$. We use zero padding for the state and adjoint coefficients and extend the final output by zero.
    
    The stiffness matrices depend on~$\kappa_\mu$, but only bilinearly together with~$v$.
    Indeed, the gradients of the basis functions of~$V_\ell$ are constant on each triangle~$\tau\in\mathcal T_\ell$, such that
    \begin{align*}
        (\mathcal K_{\mu,\ell}v)_j =
        \sum_{\tau\in\mathcal T_\ell,\,j\in\tau}
        \Bigl(\int_\tau\kappa_\mu\,dx\Bigr)\,
        \nabla\eta_j^\ell|_\tau\cdot\nabla v_\ell|_\tau
    \end{align*}
    for every interior node~$j$ on level~$\ell$, where the sum runs over the six triangles adjacent to~$j$, and~$\eta_j^\ell$ and~$v_\ell$ are the basis function and the finite element function from~\Cref{sec:FEMProofs}.
    Both factors are obtained by convolutions.
    Since~$\kappa_\mu$ is piecewise affine on~$\mathcal T_L$, its integral over each~$\tau\in\mathcal T_L$ equals~$|\tau|/3$ times the sum of its three nodal values, including boundary values.
    Hence, a convolution maps~$\bfkappa_\mu$ to six channels containing, at each node, the integrals over the six adjacent triangles.
    On coarser levels, the integral over a triangle is the sum of the integrals over its four subtriangles, which is realized by strided convolutions.
    Similarly, $\nabla\eta_j^\ell|_\tau\cdot\nabla v_\ell|_\tau$ is a fixed linear combination of the values of~$v$ at the vertices of~$\tau$, such that another convolution maps~$v$ to six corresponding channels.
    It remains to multiply corresponding channels nodewise and to sum the six products by a linear layer.
    The products are the only nonlinear operations.
    By the assumption on~$\sigma$, they can be approximated uniformly on bounded sets to arbitrary accuracy with a fixed number of neurons per node, for instance by writing~$xy=\frac14\bigl((x+y)^2-(x-y)^2\bigr)$ and approximating the squares by second-order difference quotients of~$\sigma$ at~$s_0$, see~\cite[Theorems~16 and~18]{heiss2023multilevel} for details.
    Since all layers share their weights across the nodes, the maps~$(\bfkappa_\mu,v)\mapsto\mathcal K_{\mu,\ell}v$ can thus be approximated by convolutional neural networks uniformly on bounded sets to arbitrary accuracy with a number of parameters independent of the accuracy. Note that, similar to the construction in~\cite[Proof of Theorem~6]{heiss2023multilevel}, the channels carrying the integrals of the diffusion coefficient are mapped to the next step unchanged without the application of the activation function.
    \par
    \emph{Level-action and restriction networks.}
    Set~$b=-\mathcal K_{\mu,\ell}v$ or~$b=(P_\ell^m)^\top M_mv$.
    For~$b=-\mathcal K_{\mu,\ell}v$, since the product approximation is uniform per node, we measure its error in the maximum norm and choose~$\widetilde b$ such that~$\|\widetilde b-b\|_\infty\leq h_L\tau$, which implies~$\|\widetilde b-b\|_{E_\ell}\leq\tau$ by~\Cref{lem:transferOperatorProperties}(d)--(e) and~$h_\ell\sqrt{N_\ell}\leq1$.
    For~$b=(P_\ell^m)^\top M_mv$, we have~$\widetilde b=b$ by the exact convolutional realization of both operators.
    Applying~$r$ Richardson steps from~\Cref{lem:massMatrixRichardson} to~$M_\ell z=\widetilde b$ with zero initial value yields uniformly on the input balls from~\Cref{thm:nnAdjointUNet}
    \begin{align*}
        \|z^{(r)}-M_\ell^{-1}b\|_{E_\ell}
        &\leq (3/5)^r\|M_\ell^{-1}\widetilde b\|_{E_\ell}+\|M_\ell^{-1}(\widetilde b-b)\|_{E_\ell}\\
        &\leq (3/5)^r\bigl(\max\{1,a\}R_{\mathrm{in}}+4h_L^{-2}\tau\bigr)+4h_L^{-2}\tau,
    \end{align*}
    where we used~\Cref{eq:reducedOperatorBound,eq:levelwiseTransferStability}, the bound~$\|M_\ell^{-1}\|_{E_\ell}\leq4h_L^{-2}$, which follows from~$\operatorname{spec}(M_\ell)\subseteq[h_\ell^2/4,h_\ell^2]$, see the proof of~\Cref{lem:massMatrixRichardson}, and the fact that~$R_{\mathrm{in}}$, as defined in~\Cref{thm:nnAdjointUNet}, is independent of~$\varepsilon$. Each Richardson step can be represented exactly by a fixed number of convolutional parameters. Choosing~$\tau$ sufficiently small proportional to~$\delta$, choosing~$r=\mathcal O(\log(2/\delta))$, and concatenating the constant-size networks approximating/representing $\widetilde b$ with convolutional layers representing $r$ such Richardson iterations, thus yields the required accuracy~$\delta$ for convolutional neural networks~$\mathcal{N}_{A_\ell},\mathcal{N}_{A_\ell^*},\mathcal{N}_{R_\ell^m}$ for~$A_{\mu,\ell}=A_{\mu,\ell}^*$ and~$R_\ell^m$, with~$W_{\max}\lesssim\log(2/\delta)$.
    \par
    \emph{Conclusion.}
    Choosing~$\delta=\varepsilon\min\{1,(6\alpha C_\delta)^{-1}\}$, \Cref{thm:nnAdjointUNet} yields the asserted approximation error and
    \begin{align*}
        W(\mathcal N_{p^{\mathrm{opt}}})\lesssim\varepsilon^{-1}\log^2(2/\varepsilon)W_{\max}\lesssim\varepsilon^{-1}\log^3(2/\varepsilon).
    \end{align*}
\end{proof}

\begin{remark}[Origin of the logarithmic factors]\label{rem:heatLogFactors}
    The parameter bound in~\Cref{thm:cnnHeatAdjoint} combines~\Cref{thm:nnAdjointUNet} for~$K=K_\varepsilon$, which gives~$\varepsilon^{-1}\log^2(2/\varepsilon)W_{\max}$, with a bound~$W_{\max}\lesssim\log(2/\varepsilon)$ on the sizes of the assumed networks.
    The three logarithmic factors have the following origins:
    \begin{itemize}
        \item The factor~$\log K$ in~$C_\mathrm{Euler}(K)$ from~\Cref{thm:EulerLambda} leads to~$K_\varepsilon\sim\varepsilon^{-1}\log(2/\varepsilon)$.
        \item The number~$k$ of Richardson iterations for~\Cref{eq:linearSys} in~\Cref{lem:nnFinalAdjoint} grows like~$\log(2/\varepsilon)$, with a contraction factor that depends only on~$\alpha$ and~$C_\Lambda=\max\{1,T\gamma\}$.
        \item For the heat equation, $C_{\mu,\ell}=\gamma I$ and the networks~$\mathcal N_{x^0}$ and~$\mathcal N_{x^T}$, which only pass on the respective input channels, are realized exactly with a number of parameters independent of~$\varepsilon$.
        The level-action networks for~$A_{\mu,\ell}=-M_\ell^{-1}\mathcal K_{\mu,\ell}$ first approximate~$v\mapsto\mathcal K_{\mu,\ell}v=P_\ell^\top\mathcal K_{\mu,L}P_\ell v$.
        For~$\kappa_\mu$ piecewise affine on~$\mathcal T_L$, the entries of~$\mathcal K_{\mu,L}v$ are bilinear in the nodal values of~$\kappa_\mu$ and~$v$, and products can be approximated to arbitrary accuracy on bounded sets with a fixed number of neurons by the assumption on~$\sigma$.
        The subsequent multiplication by~$M_\ell^{-1}$ is approximated by~\Cref{lem:massMatrixRichardson} with a contraction factor~$(d+1)/(d+3)$ independent of the level, and therefore requires~$O(\log(1/\delta))$ linear layers.
        The same holds for the restriction networks for~$R_\ell^m=M_\ell^{-1}(P_\ell^m)^\top M_m$.
        Since~$\delta$ in~\Cref{thm:nnAdjointUNet} is proportional to~$\varepsilon$ and independent of~$K$, this gives~$W_{\max}\lesssim\log(2/\varepsilon)$, where the implicit constant depends on the fixed hierarchy.
    \end{itemize}
    The last factor is due to the non-locality of~$M_\ell^{-1}$: its entries decay exponentially away from the diagonal, such that an approximation up to~$\delta$ by convolutional layers with kernels of fixed size requires a receptive field, and hence a depth, of order~$\log(1/\delta)$, see also the following remark.
\end{remark}

\begin{remark}[Mass lumping instead of Richardson iteration]
    We remark that an alternative to using the Richardson iteration for solving linear systems with the mass matrix would be to make use of mass lumping, see for instance~\cite{chen1985lumped}.
    For the Freudenthal--Kuhn triangulation we consider, mass lumping leads to a multiple of the identity as approximate mass matrix and therefore allows for implementation of the linear system solve via a single scalar parameter (not even a convolutional layer would be required in this special case).
    The additional error introduced by mass lumping, however, scales with the finite element mesh size of the finest mesh, which is considered to be fixed here.
    Therefore, it would in general not be possible to reach a prescribed tolerance using the fixed discretization when employing mass lumping, but the finest discretization level~$L$ would have to be chosen depending on~$\varepsilon$.
\end{remark}

\section{Numerical experiments}\label{sec:numerics}
The neural network construction presented in the previous sections theoretically allows the explicit implementation of a neural network that approximates the final-time adjoint up to a prescribed tolerance. Since this construction mimics an algorithm for solving the corresponding parametric linear system of equations, using such a network in practice would not yield an immediate benefit compared to a direct implementation of the respective algorithms.
However, stacking multiple~U-Nets for the~Richardson iteration motivates to compare the architecture from~\cite{kleikamp2026overcoming} that used a single~U-Net with a varying number of channels on each level to a network consisting of multiple~U-Nets with a constant number of channels over the levels.
In contrast to the theoretical construction that reuses the same weights in each~U-Net, we allow for individually trainable weights in each~U-Net of the chain. 
At the same time, we scale the number of parameters of the~U-Nets such that each network has roughly the same number of weights in total, independent of the number of~U-Nets.
\par
For our numerical experiment, we consider three parametrized heat-equation control problems on~$\Omega=(0,1)^2$, with~$T=1$, zero initial state and homogeneous Dirichlet boundary conditions. The state equation is
\begin{align*}
    \partial_t x_\mu-\nabla\cdot(\kappa_\mu\nabla x_\mu)=\mathbf{1}_{\Omega_{\mathrm c}}u,
\end{align*}
where~$\Omega_{\mathrm c}$ denotes the control region.
The following parametrizations are considered:
\begin{itemize}
    \item \textbf{Moving rectangle ($2$ parameters).} The target~$x_\mu^T$ is the indicator of a rectangle of side lengths~$0.3$ and~$0.2$, centered at~$\mu\in[0.25,0.75]^2$. We set~$\kappa_\mu\equiv1$, $\Omega_{\mathrm c}=\Omega$ and~$\alpha=10^3$. Thus, only the target depends on the parameter as visualized in~\Cref{fig:problem-rectangle}.
    \par
    \begin{minipage}{\linewidth}
        \centering
        \begingroup%
\pgfplotsset{
  rectangle panel/.style={
    width=.13\linewidth,
    height=.13\linewidth,
    scale only axis,
    anchor=south west,
    axis on top,
    xmin=0.015384615384615385,
    xmax=0.98461538461538467,
    ymin=0.015384615384615385,
    ymax=0.98461538461538467,
    xtick={.2,.5,.8},
    ytick={.2,.5,.8},
    xlabel={$x$},
    label style={font=\scriptsize},
    tick label style={font=\scriptsize},
    title style={font=\small,align=center},
    colorbar,
    colorbar style={
      width=1.5mm,
      tick label style={font=\scriptsize},
      scaled ticks=false
    }
  },
  plot graphics/rectangle image/.style={
    xmin=0.015384615384615385,
    xmax=0.98461538461538467,
    ymin=0.015384615384615385,
    ymax=0.98461538461538467
  }
}%
\newcommand{\RectanglePanel}[6]{%
  \begin{tikzpicture}
  \begin{axis}[
    rectangle panel,
    title={#1},
    ylabel={#6},
    colormap name=#2,
    point meta min=#3,
    point meta max=#4
  ]
  \addplot graphics[rectangle image]
    {figures/images/problem_rectangle_#5.png};
  \end{axis}
  \end{tikzpicture}%
}%
\hbox to\linewidth{%
  \hfil
  \RectanglePanel{Target $x_\mu^T$}
    {paperViridis}{0}{1}{target}{$y$}%
  \hspace{1.5mm minus 1.5mm}%
  \raisebox{.12\linewidth}{$\mapsto$}%
  \hspace{1.5mm minus 1.5mm}%
  \RectanglePanel{Reference $\varphi_\mu^{\mathrm{opt}}(T)$}
    {paperRdBu}{-658.58870742691477}{658.58870742691477}{adjoint}{}%
  \hfil
}%
\endgroup%
        
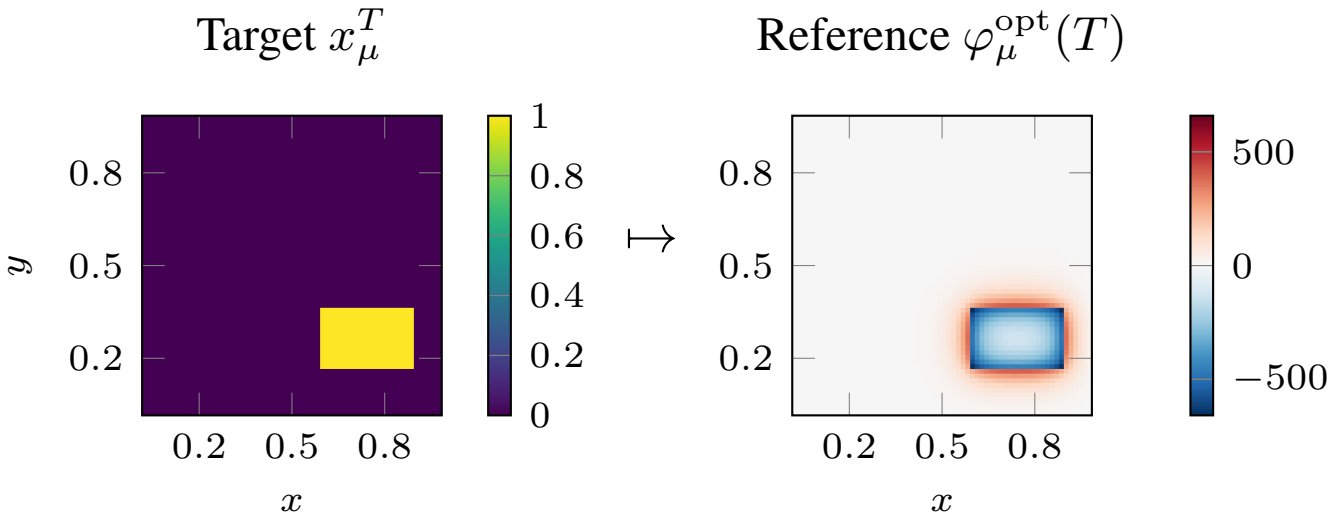
\captionof{figure}{Moving rectangle: sample target state and corresponding
        reference final-time adjoint.}
        \label{fig:problem-rectangle}
    \end{minipage}    
    \item \textbf{Moving ball and diffusion interface ($3$ parameters).} For~$\mu=(\mu_1,\mu_2,\mu_3)\in[0.3,0.7]\times[0.25,0.75]^2$, the target is the indicator of the ball of radius~$0.15$ centered at~$(\mu_2,\mu_3)$. The diffusivity is~$\kappa_\mu(z)=1+9\cdot\mathbf{1}_{\{z_1\geq \mu_1\}}$, the control region is~$\Omega_{\mathrm c}=[0.2,0.8]^2$ and~$\alpha=10^4$. Both the target and the differential operator vary as visualized in~\Cref{fig:problem-interface}.
    \par
    \begin{minipage}{\linewidth}
        \centering
        \begingroup%
\pgfplotsset{
  interface panel/.style={
    width=.13\linewidth,
    height=.13\linewidth,
    scale only axis,
    anchor=south west,
    axis on top,
    xmin=0.015384615384615385,
    xmax=0.98461538461538467,
    ymin=0.015384615384615385,
    ymax=0.98461538461538467,
    xtick={.2,.5,.8},
    ytick={.2,.5,.8},
    xlabel={$x$},
    label style={font=\scriptsize},
    tick label style={font=\scriptsize},
    title style={font=\small,align=center},
    colorbar,
    colorbar style={
      width=1.5mm,
      tick label style={font=\scriptsize},
      scaled ticks=false
    }
  },
  plot graphics/interface image/.style={
    xmin=0.015384615384615385,
    xmax=0.98461538461538467,
    ymin=0.015384615384615385,
    ymax=0.98461538461538467
  }
}%
\newcommand{\InterfacePanel}[6]{%
  \begin{tikzpicture}
  \begin{axis}[
    interface panel,
    title={#1},
    ylabel={#6},
    colormap name=#2,
    point meta min=#3,
    point meta max=#4
  ]
  \addplot graphics[interface image]
    {figures/images/problem_interface_#5.png};
  \end{axis}
  \end{tikzpicture}%
}%
\hbox to\linewidth{%
  \hfil
  \InterfacePanel{Target $x_\mu^T$}
    {paperViridis}{0}{1}{target}{$y$}%
  \hspace{1.5mm minus 1.5mm}%
  \InterfacePanel{Diffusivity $\kappa_\mu$}
    {paperViridis}{1}{10}{diffusivity}{}%
  \hspace{1.5mm minus 1.5mm}%
  \raisebox{.12\linewidth}{$\mapsto$}%
  \hspace{1.5mm minus 1.5mm}%
  \InterfacePanel{Reference $\varphi_\mu^{\mathrm{opt}}(T)$}
    {paperRdBu}{-6540.5286973781967}{6540.5286973781967}{adjoint}{}%
  \hfil
}%
\endgroup%
        
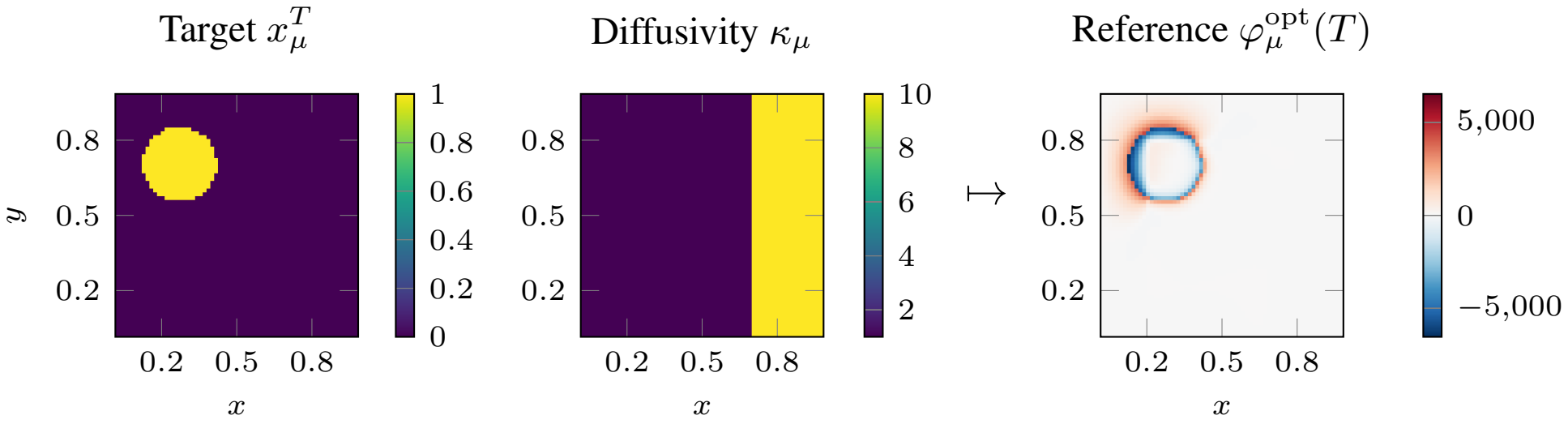
\captionof{figure}{Moving ball and diffusion interface: sample target state,
        diffusivity, and corresponding reference final-time adjoint.}
        \label{fig:problem-interface}
    \end{minipage}
    \item \textbf{Smooth affine diffusion ($52$ parameters).} The target is the indicator of a ball of radius~$0.15$ centered at~$c\in[0.25,0.75]^2$. For~$\mu=(c,\theta)$ with~$\theta\in[-1,1]^{50}$, we set
    \begin{align*}
        \kappa_\mu(z)=1+\frac{1}{10}\sum_{m=1}^{50}\frac{\theta_m}{m^2}\sin(a_m\pi z_1)\sin(b_m\pi z_2),
    \end{align*}
    where~$a_m=\lfloor(m+2)/2\rfloor$ and~$b_m=\lceil(m+2)/2\rceil$. The target depends on~$c$, while the diffusivity depends on the~$50$ coefficients~$\theta$. We retain~$\Omega_{\mathrm c}=[0.2,0.8]^2$ and~$\alpha=10^4$. The problem is visualized in~\Cref{fig:problem-affine50}.
    \par
    \begin{minipage}{\linewidth}
        \centering
        \begingroup%
\pgfplotsset{
  affine panel/.style={
    width=.13\linewidth,
    height=.13\linewidth,
    scale only axis,
    anchor=south west,
    axis on top,
    xmin=0.015384615384615385,
    xmax=0.98461538461538467,
    ymin=0.015384615384615385,
    ymax=0.98461538461538467,
    xtick={.2,.5,.8},
    ytick={.2,.5,.8},
    xlabel={$x$},
    label style={font=\scriptsize},
    tick label style={font=\scriptsize},
    title style={font=\small,align=center},
    colorbar,
    colorbar style={
      width=1.5mm,
      tick label style={font=\scriptsize},
      scaled ticks=false
    }
  },
  plot graphics/affine image/.style={
    xmin=0.015384615384615385,
    xmax=0.98461538461538467,
    ymin=0.015384615384615385,
    ymax=0.98461538461538467
  }
}%
\newcommand{\AffinePanel}[6]{%
  \begin{tikzpicture}
  \begin{axis}[
    affine panel,
    title={#1},
    ylabel={#6},
    colormap name=#2,
    point meta min=#3,
    point meta max=#4
  ]
  \addplot graphics[affine image]
    {figures/images/problem_affine_#5.png};
  \end{axis}
  \end{tikzpicture}%
}%
\hbox to\linewidth{%
    \hfil
  \AffinePanel{Target $x_\mu^T$}
    {paperViridis}{0}{1}{target}{$y$}%
  \hspace{1.5mm minus 1.5mm}
  \AffinePanel{Diffusivity $\kappa_\mu$}
    {paperViridis}{0.91479921340942383}{1.0846091508865356}{diffusivity}{}%
  \hspace{1.5mm minus 1.5mm}
  \raisebox{.12\linewidth}{$\mapsto$}%
  \hspace{1.5mm minus 1.5mm}
  \AffinePanel{Reference $\varphi_\mu^{\mathrm{opt}}(T)$}
    {paperRdBu}{-6415.759635207457}{6415.759635207457}{adjoint}{}%
    \hfil
}%
\endgroup%
        
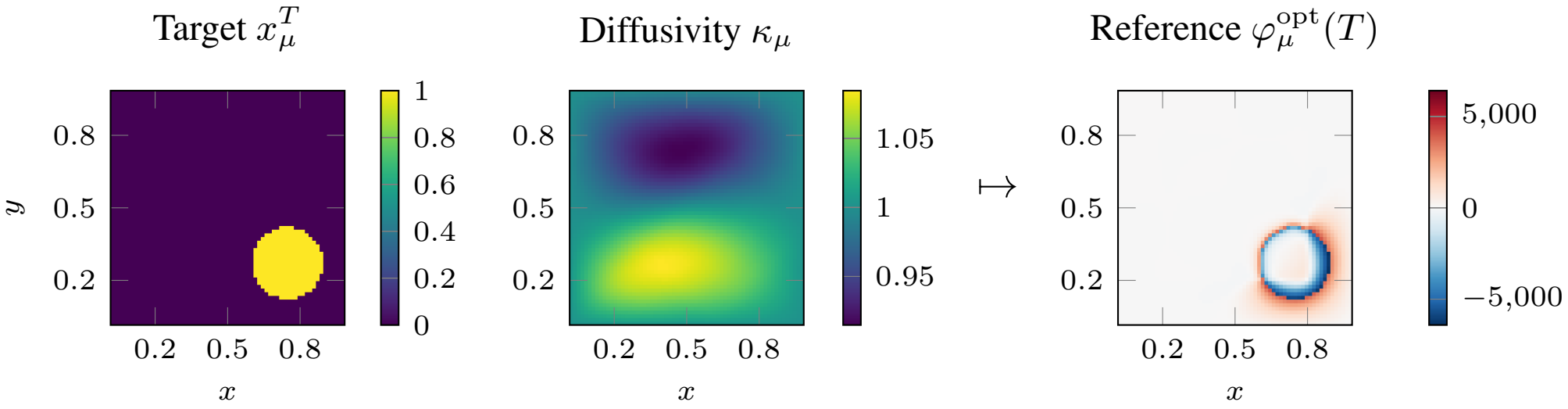
\captionof{figure}{Smooth affine diffusion: sample target state,
        diffusivity, and corresponding reference final-time adjoint.}
        \label{fig:problem-affine50}
    \end{minipage}
\end{itemize}
The illustrations show sample realizations of the parameter-dependent input fields and the corresponding reference final-time adjoint~$p_\mu^{\mathrm{opt}}=\varphi_\mu^{\mathrm{opt}}(T)$.
The maps approximated by the neural networks are~$x_\mu^T\mapsto p_\mu^{\mathrm{opt}}$ for the rectangle and~$(x_\mu^T,\kappa_\mu)\mapsto p_\mu^{\mathrm{opt}}$ for the other two problems.
Details on the first two problems can be found in~\cite{kleikamp2026overcoming}.
The affine parametrization of the diffusion coefficient in the third example is a classical test case for parametric~PDEs, see e.g.~\cite{kutyniok2021theoretical,heiss2023multilevel,schuette2024multilevel}.
\par
Reference adjoints are computed on a~$64\times64$ interior finite-difference grid with harmonic averaging of diffusivities and~$400$ Crank--Nicolson midpoint steps.
The networks predict the final-time adjoint from the target state and, in the last two problems, the diffusion coefficient.
We compare a single conventional~U-Net as employed in~\cite{kleikamp2026overcoming} with residual stacks of~$2$, $3$, $5$ and~$7$ independently parametrized~U-Net blocks.
Channel widths are adjusted to keep a similar number of approximately~$2$ million trainable coefficients for all models.
All models start from fresh weights and use scalar normalization fitted to the training data, mean squared error for standardized adjoints as a training loss, up to~$30{,}000$ Adam epochs with batch size $16$ and learning rate $10^{-4}$ followed by up to~$100$ L-BFGS updates.
\par
For each problem, we use five repetitions with~$51$ training and~$13$ validation samples per repetition, obtained from~$64$ uniform-randomly sampled parameters.
Duplicate input fields are rejected, and training, validation and test inputs are disjoint within each repetition.
All architectures share the same data within a repetition, and a fixed set of~$100$ test samples is shared across repetitions.
We measure~$e_\mu=\|\widehat{\varphi}_\mu-\varphi_\mu^{\mathrm{opt}}(T)\|_2/\|\varphi_\mu^{\mathrm{opt}}(T)\|_2$, which equals the relative discrete spatial~$L^2$ error on the considered uniform grid, where~$\widehat{\varphi}_\mu$ denotes the approximate final time adjoint obtained from the respective neural network.
One stage count per problem is selected by minimizing the mean relative validation error averaged over the five repetitions. Test errors are evaluated subsequently. 

\begin{table}[t]
    \centering\small\setlength{\tabcolsep}{4pt}
    \begin{tabular}{llccc}
    \toprule
    Problem & Architecture & Stages & $\mathcal E_{\mathrm{mean}}$ & $\mathcal E_{\mathrm{max}}$\\\midrule
    Rectangle & Single U-Net & 1 & $(8.39\pm0.31)\times10^{-4}$ & $(2.00\pm0.86)\times10^{-3}$\\
    & Selected & 2 & $(4.15\pm0.39)\times10^{-4}$ & $(2.01\pm0.90)\times10^{-3}$\\\midrule
    Interface & Single U-Net & 1 & $(6.68\pm0.80)\times10^{-2}$ & $(2.23\pm1.10)\times10^{-1}$\\
    & Selected & 2 & $(2.97\pm0.49)\times10^{-2}$ & $(1.15\pm0.26)\times10^{-1}$\\\midrule
    Smooth affine & Single U-Net & 1 & $(4.70\pm0.65)\times10^{-2}$ & $(2.01\pm0.59)\times10^{-1}$\\
    & Selected & 3 & $(3.51\pm0.65)\times10^{-2}$ & $(1.31\pm0.33)\times10^{-1}$\\
    \bottomrule
    \end{tabular}
    \caption{Relative final-time adjoint~$L^2$ test errors, reported as mean~$\pm$ standard deviation over five repetitions of training sample draws and training of the networks. Here, $\mathcal E_{\mathrm{mean}}$ and~$\mathcal E_{\mathrm{max}}$ are the per-repetition mean and maximum over the~$100$ test samples errors~$e_\mu$. The latter column therefore reports average maxima. The selected architecture minimizes the mean relative validation error averaged over repetitions.}
    \label{tab:validation-selected-architectures}
\end{table}
\par
\Cref{tab:validation-selected-architectures} selects two, two and three stages for the rectangle, interface and smooth affine problems, respectively.
The architectures selected by the mean relative validation error averaged over five repetitions achieve lower mean test errors than the single~U-Net in all three problems at approximately matched parameter counts.
For the rectangle, there is an increase in the average maximum, which is small relative to the variation between repetitions.
\begin{figure}[!htbp]
    \centering
\begin{tikzpicture}
\begin{groupplot}[
  group style={group size=2 by 1,horizontal sep=1.8cm},
  width=7cm,height=5.4cm,
  ymode=log,xmin=.7,xmax=7.3,xtick={1,2,3,5,7},
  xlabel={Number of stacked U-Nets},
  ylabel={Relative test adjoint $L^2$ error},
  grid=both,grid style={gray!20},
  tick label style={font=\small},label style={font=\small},
  legend style={font=\scriptsize,draw=none,at={(.98,.98)},anchor=north east},
]
\nextgroupplot[title={Mean test error},ytick={.03,.04,.05,.06,.07,.08},
  yticklabels={$3\cdot10^{-2}$,$4\cdot10^{-2}$,$5\cdot10^{-2}$,
              $6\cdot10^{-2}$,$7\cdot10^{-2}$,$8\cdot10^{-2}$}]
\foreach \r in {1,...,5}{
  \addplot+[paperblue,opacity=.22,mark=*,mark options={fill=paperblue,draw=paperblue},mark size=1.5pt,thin,forget plot]
    table[x=stage,y=repeat\r]{figures/data/errors_vs_stages_interface_mean.dat};
}
\addplot+[paperblue,mark=*,mark options={fill=paperblue,draw=paperblue},mark size=2pt,thick,
  error bars/.cd,y dir=both,y explicit,
  error bar style={line width=.7pt},error mark options={rotate=90,mark size=3pt}]
  table[x=stage,y=mean,y error=std]{figures/data/errors_vs_stages_interface_mean.dat};
\addlegendentry{Mean $\pm1$ sample std.}
\nextgroupplot[title={Maximum test error},ytick={.1,.2},
  yticklabels={$10^{-1}$,$2\cdot10^{-1}$},xshift=1cm]
\foreach \r in {1,...,5}{
  \addplot+[paperblue,opacity=.22,mark=*,mark options={fill=paperblue,draw=paperblue},mark size=1.5pt,thin,forget plot]
    table[x=stage,y=repeat\r]{figures/data/errors_vs_stages_interface_max.dat};
}
\addplot+[paperblue,mark=*,mark options={fill=paperblue,draw=paperblue},mark size=2pt,thick,
  error bars/.cd,y dir=both,y explicit,
  error bar style={line width=.7pt},error mark options={rotate=90,mark size=3pt}]
  table[x=stage,y=mean,y error=std]{figures/data/errors_vs_stages_interface_max.dat};
\addlegendentry{Mean $\pm1$ sample std.}
\end{groupplot}
\end{tikzpicture}
    \caption{Moving ball and diffusion interface: mean (left) and maximum (right) relative final-time adjoint test errors for all tested stage counts. Faint curves show the five individual repetitions; solid curves and error bars show their mean and one sample standard deviation. The right panel averages the per-repetition test maxima.}\label{fig:numerics-interface}
\end{figure}
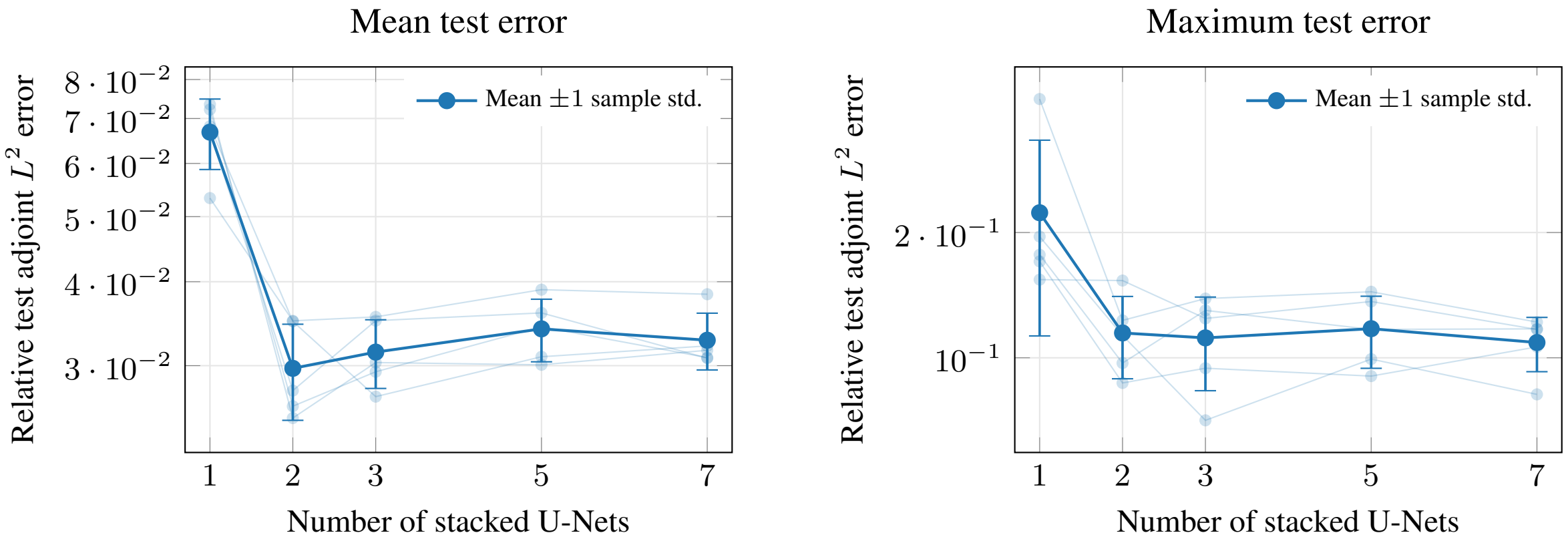
\par
\Cref{fig:numerics-interface} illustrates the dependence of the error with respect to the number of stacked~U-Nets for the moving-interface problem.
Most of the mean-error reduction is already obtained with two stages, while further stages produce non-monotone changes in both error measures.
These results describe the tested architectures under a fixed small training-data budget.
\par
The source code used for the numerical experiments is available in~\cite{kleikamp_2026_25584047}.

\section{Conclusion and outlook}\label{sec:conclusion-outlook}
In this paper we analyzed the construction of a neural network, consisting of a chain of~U-Nets, to approximate the optimal final-time adjoint of parametric optimal control problems.
We restrict our attention to a class of linear-quadratic problems with penalization of the deviation from a target state at final time that allows to characterize the solution uniquely via the optimal final-time adjoint.
The optimality system of the optimal control problem leads to a linear system of equations for the final-time adjoint that involves the parameter-dependent controllability Gramian.
The solution of the linear system is approximated via Richardson iterations and each application of the controllability Gramian is approximately realized by a~U-Net that represents explicit Euler discretizations of two dynamical systems with a multilevel finite element method in time.
Eventually, we prove that for a given tolerance it is possible to construct such a neural network that approximates the optimal final-time adjoint up to the prescribed tolerance as a function of parametric fields, such as the diffusion coefficient or the target state.
The analysis is based on unrolling of Richardson iterations and explicit Euler time stepping as well as the implementation of multilevel finite element methods via convolutional neural networks.
\par
Several of the techniques for constructing neural networks employed here are applicable beyond the particular application of parametric optimal control problems.
For theoretical investigations of neural network approximation properties, unrolling algorithms as presented here can provide an alternative starting point compared to other approximation results mainly based on regularity assumptions.
\par
In general, our strategy of grid coarsening or refinement over time might lead to adaptively and dynamically changing spatial grids during time integration, which might be useful for parabolic problems in a finite element context independent of neural networks.
Approaches in that direction have been proposed in~\cite{alam2006simultaneous,roussel2003conservative}.
It would be of interest to implement spatial coarsening over time for discretization of parabolic problems in practice.
Instead of a fixed grid hierarchy, a posteriori error estimators could be used for selecting the grid sizes via an adaptive strategy.
Furthermore, considering implicit time stepping schemes or more general explicit Runge--Kutta methods in the neural network construction could lead to improved parameter bounds by exploiting better approximation accuracy in terms of the time step size.
\par
Future work could further focus on extensions to other problem classes in the context of optimal control or parametric problems.
Moreover, the idea of algorithm unrolling for neural network construction could be used in different contexts; i.e.~whenever the object of interest can be computed by applying suitable iterative algorithms.
We would also like to expand the practical investigation of the architecture with chained~U-Nets and provide a more extensive evaluation of its performance.

\section*{Statements and declarations}
\paragraph{Acknowledgements}
The authors would like to thank Cosmas Heiß for fruitful discussions. We further acknowledge support by the Weierstrass Institute for Applied Analysis and Stochastics in Berlin that funded research visits to Graz and Berlin.
This article is based upon work from COST Action InterCoML, CA24136, supported by COST (European Cooperation in Science and Technology).

\bibliographystyle{plainnat}
\bibliography{references}

@article{kleikamp2024application,
	author = {Hendrik Kleikamp},
	title = {Application of an adaptive model hierarchy to parametrized optimal control problems},
	journal = {Proceedings of the Conference Algoritmy},
	year = {2024},
	pages = {66--75},
    url = {https://www.iam.fmph.uniba.sk/amuc/ojs/index.php/algoritmy/article/view/2145}
}

@article{heiss2023multilevel,
	author = {Cosmas Heiß and Ingo Gühring and Martin Eigel},
	title = {Multilevel {CNNs} for Parametric {PDEs}},
	journal = {Journal of Machine Learning Research},
	year = {2023},
	volume = {24},
	number = {373},
	pages = {1--42},
	url = {http://jmlr.org/papers/v24/23-0421.html}
}

@inbook{ronneberger2015unet,
	title = {{U-Net}: {Convolutional} Networks for Biomedical Image Segmentation},
	DOI = {10.1007/978-3-319-24574-4_28},
	booktitle = {Medical Image Computing and Computer-Assisted Intervention – MICCAI 2015},
	publisher = {Springer International Publishing},
	author = {Ronneberger, Olaf and Fischer, Philipp and Brox, Thomas},
	year = {2015},
	pages = {234--241},
	address = {Cham}
}

@software{kleikamp_2026_25584047,
  author       = {Kleikamp, Hendrik and
                  Schütte, Janina Enrica},
  title        = {Operator neural networks for parametrized optimal
                   control},
  month        = dec,
  year         = 2026,
  publisher    = {Zenodo},
  version      = {v1.0},
  doi          = {10.5281/zenodo.25584047},
  url          = {https://doi.org/10.5281/zenodo.25584047},
}

@misc{schuette2024multilevel,
	doi = {10.48550/ARXIV.2408.10838},
	author = {Sch\"{u}tte, Janina Enrica and Eigel, Martin},
	title = {Multilevel {CNNs} for Parametric {PDEs} based on Adaptive Finite Elements},
	publisher = {arXiv},
	year = {2024},
    note = {arXiv preprint, doi: 10.48550/ARXIV.2408.10838},
}

@inbook{boulle2024chapter,
	DOI = {10.1016/bs.hna.2024.05.003},
	title = {Chapter 3 -- {A} mathematical guide to operator learning},
	booktitle = {Numerical Analysis Meets Machine Learning},
	publisher = {Elsevier},
	year = {2024},
	pages = {83--125},
	author = {Nicolas Boullé and Alex Townsend},
}

@incollection{lazar2022chapter,
	title = {Chapter 8 -- {Control} of parameter dependent systems},
	editor = {Emmanuel Trélat and Enrique Zuazua},
	series = {Handbook of Numerical Analysis},
	publisher = {Elsevier},
	volume = {23},
	pages = {265--306},
	year = {2022},
	booktitle = {Numerical Control: {Part} {A}},
	doi = {10.1016/bs.hna.2021.12.008},
	author = {Martin Lazar and J{\'e}r{\^o}me Loh{\'e}ac},
	address = {Amsterdam}
}

@article{cerf2023combining,
	title = {Combining neural networks and control: potentialities, patterns and perspectives},
	volume = {56},
	DOI = {10.1016/j.ifacol.2023.10.134},
	number = {2},
	journal = {IFAC-PapersOnLine},
	publisher = {Elsevier BV},
	author = {Cerf, Sophie and Rutten, \'{E}ric},
	year = {2023},
	pages = {9036--9049}
}

@article{demo2023extended,
	title = {An extended physics informed neural network for preliminary analysis of parametric optimal control problems},
	volume = {143},
	DOI = {10.1016/j.camwa.2023.05.004},
	journal = {Computers \& Mathematics with Applications},
	publisher = {Elsevier BV},
	author = {Demo, Nicola and Strazzullo, Maria and Rozza, Gianluigi},
	year = {2023},
	pages = {383--396}
}

@article{verma2025neural,
	title = {Neural network approaches for parameterized optimal control},
	volume = {7},
	DOI = {10.3934/fods.2024042},
	number = {1},
	journal = {Foundations of Data Science},
	publisher = {American Institute of Mathematical Sciences (AIMS)},
	author = {Verma, Deepanshu and Winovich, Nick and Ruthotto, Lars and van Bloemen Waanders, Bart},
	year = {2025},
	pages = {363--385}
}

@inproceedings{botteghi2024parametric,
	title = {Parametric {PDE} Control with Deep Reinforcement Learning and~$L_0$ Sparse Polynomial Policies},
	DOI = {10.1109/cdc56724.2024.10886215},
	booktitle = {2024 IEEE 63rd Conference on Decision and Control (CDC)},
	publisher = {IEEE},
	author = {Botteghi, Nicolò and Fasel, Urban},
	year = {2024},
	pages = {6108--6115},
	address = {Milan}
}

@article{kleikamp2025twostage,
	title = {Two-Stage Model Reduction Approaches for the Efficient and Certified Solution of Parametrized Optimal Control Problems},
	volume = {104},
	DOI = {10.1007/s10915-025-02988-w},
	number = {3},
	journal = {Journal of Scientific Computing},
	publisher = {Springer Science and Business Media LLC},
	author = {Kleikamp, Hendrik and Renelt, Lukas},
	year = {2025},
}

@misc{kleikamp2026overcoming,
    doi = {10.48550/ARXIV.2607.13226},
    author = {Kleikamp, Hendrik and Lazar, Martin and Muñoz, Juan Ricardo},
    title = {Overcoming slow Kolmogorov width decay in parametric optimal control via neural network surrogates},
    publisher = {arXiv},
    year = {2026},
    note = {arXiv preprint, doi: 10.48550/ARXIV.2607.13226},
}

@article{kleikamp2025greedy,
	title = {Be greedy and learn: efficient and certified algorithms for parametrized optimal control problems},
	volume = {59},
	DOI = {10.1051/m2an/2024074},
	number = {1},
	journal = {ESAIM: Mathematical Modelling and Numerical Analysis},
	publisher = {EDP Sciences},
	author = {Kleikamp, Hendrik and Lazar, Martin and Molinari, Cesare},
	year = {2025},
	pages = {291--330}
}

@article{wathen1987realistic,
  author    = {Wathen, Andrew John},
  title     = {{Realistic Eigenvalue Bounds for the Galerkin Mass Matrix}},
  journal   = {IMA Journal of Numerical Analysis},
  volume    = {7},
  number    = {4},
  pages     = {449--457},
  publisher = {Oxford University Press (OUP)},
  year      = {1987},
  doi       = {10.1093/imanum/7.4.449}
}

@article{miller1992mass,
  author    = {Miller, Keith},
  title     = {{On the Mass Matrix Spectrum Bounds of Wathen and the Local Moving Finite Elements of Baines}},
  journal   = {SIAM Journal on Numerical Analysis},
  volume    = {29},
  number    = {1},
  pages     = {89--106},
  publisher = {Society for Industrial \& Applied Mathematics (SIAM)},
  year      = {1992},
  doi       = {10.1137/0729006}
}

@article{banach1922operations,
  author    = {Banach, Stefan},
  title     = {{Sur les opérations dans les ensembles abstraits et leur application aux équations intégrales}},
  journal   = {Fundamenta Mathematicae},
  volume    = {3},
  pages     = {133--181},
  publisher = {Institute of Mathematics, Polish Academy of Sciences},
  year      = {1922},
  doi       = {10.4064/fm-3-1-133-181}
}

@article{eigel2026multilevel,
  author    = {Eigel, Martin and Heiß, Cosmas and Schütte, Janina E.},
  title     = {{Multi-level neural networks for high-dimensional parametric obstacle problems}},
  journal   = {Journal of Numerical Mathematics},
  volume    = {34},
  number    = {4},
  pages     = {765--791},
  publisher = {Walter de Gruyter GmbH},
  year      = {2026},
  doi       = {10.1515/jnma-2025-0079}
}

@article{monga2021algorithm,
  author    = {Monga, Vishal and Li, Yuelong and Eldar, Yonina C.},
  title     = {{Algorithm Unrolling: Interpretable, Efficient Deep Learning for Signal and Image Processing}},
  journal   = {IEEE Signal Processing Magazine},
  volume    = {38},
  number    = {2},
  pages     = {18--44},
  publisher = {Institute of Electrical and Electronics Engineers (IEEE)},
  year      = {2021},
  doi       = {10.1109/MSP.2020.3016905}
}

@techreport{feischl2025neural,
  author      = {Feischl, Michael and Schwab, Christoph and Zehetgruber, Fabian},
  title       = {{Neural General Operator Networks via Banach Fixed Point Iterations}},
  institution = {Seminar for Applied Mathematics, ETH Zurich},
  number      = {2025-13},
  year        = {2025},
  url         = {https://www.research-collection.ethz.ch/entities/publication/3635f364-3160-4533-b9e8-70b9efcbe54f}
}

@article{alt2022connections,
  author    = {Alt, Tobias and Schrader, Karl and Augustin, Matthias and Peter, Pascal and Weickert, Joachim},
  title     = {{Connections Between Numerical Algorithms for PDEs and Neural Networks}},
  journal   = {Journal of Mathematical Imaging and Vision},
  volume    = {65},
  number    = {1},
  pages     = {185--208},
  publisher = {Springer Science and Business Media LLC},
  year      = {2022},
  doi       = {10.1007/s10851-022-01106-x}
}

@article{alam2006simultaneous,
  author    = {Alam, Jahrul M. and Kevlahan, Nicholas K.-R. and Vasilyev, Oleg V.},
  title     = {{Simultaneous space--time adaptive wavelet solution of nonlinear parabolic differential equations}},
  journal   = {Journal of Computational Physics},
  volume    = {214},
  number    = {2},
  pages     = {829--857},
  publisher = {Elsevier BV},
  year      = {2006},
  doi       = {10.1016/j.jcp.2005.10.009}
}

@article{roussel2003conservative,
  title = {{A conservative fully adaptive multiresolution algorithm for parabolic PDEs}},
  volume = {188},
  DOI = {10.1016/s0021-9991(03)00189-x},
  number = {2},
  journal = {Journal of Computational Physics},
  publisher = {Elsevier BV},
  author = {Roussel, Olivier and Schneider, Kai and Tsigulin, Alexei and Bockhorn, Henning},
  year = {2003},
  pages = {493--523}
}

@article{chen1985lumped,
  author    = {Chen, Chuan-Miao and Thomée, Vidar},
  title     = {{The lumped mass finite element method for a parabolic problem}},
  journal   = {The Journal of the Australian Mathematical Society. Series B. Applied Mathematics},
  volume    = {26},
  number    = {3},
  pages     = {329--354},
  publisher = {Cambridge University Press (CUP)},
  year      = {1985},
  doi       = {10.1017/S0334270000004549}
}

@book{braess2007finite,
  author    = {Braess, Dietrich},
  title     = {{Finite Elements: Theory, Fast Solvers, and Applications in Solid Mechanics}},
  publisher = {Cambridge University Press},
  year      = {2007},
  doi       = {10.1017/CBO9780511618635}
}

@book{thomee2006galerkin,
	author = {Vidar Thom{\'e}e},
	title = {Galerkin Finite Element Methods for Parabolic Problems},
	edition = {2},
	series = {Springer Series in Computational Mathematics},
	volume = {25},
	publisher = {Springer},
	address = {Berlin},
	year = {2006},
	doi = {10.1007/3-540-33122-0}
}

@article{schmitz2025dynamical,
  author    = {Schmitz, Lina Sophie},
  title     = {{Dynamical behaviour of a soap film bridge driven by an electrostatic force}},
  journal   = {Annali di Matematica Pura ed Applicata (1923 -)},
  volume    = {205},
  number    = {1},
  pages     = {365--407},
  publisher = {Springer Science and Business Media LLC},
  year      = {2025},
  doi       = {10.1007/s10231-025-01608-6}
}

@article{freudenthal1942simplizialzerlegungen,
  author    = {Freudenthal, Hans},
  title     = {{Simplizialzerlegungen von Beschränkter Flachheit}},
  journal   = {The Annals of Mathematics},
  volume    = {43},
  number    = {3},
  pages     = {580},
  publisher = {JSTOR},
  year      = {1942},
  doi       = {10.2307/1968813}
}

@article{kuhn1960combinatorial,
  author    = {Kuhn, Harold William},
  title     = {{Some Combinatorial Lemmas in Topology}},
  journal   = {IBM Journal of Research and Development},
  volume    = {4},
  number    = {5},
  pages     = {518--524},
  publisher = {IBM},
  year      = {1960},
  doi       = {10.1147/rd.45.0518}
}

@article{hesthaven2018nonintrusive,
  author    = {Hesthaven, Jan S. and Ubbiali, Stefano},
  title     = {{Non-intrusive reduced order modeling of nonlinear problems using neural networks}},
  journal   = {Journal of Computational Physics},
  volume    = {363},
  pages     = {55--78},
  publisher = {Elsevier BV},
  year      = {2018},
  doi       = {10.1016/j.jcp.2018.02.037}
}

@article{lee2020model,
  author    = {Lee, Kookjin and Carlberg, Kevin T.},
  title     = {{Model reduction of dynamical systems on nonlinear manifolds using deep convolutional autoencoders}},
  journal   = {Journal of Computational Physics},
  volume    = {404},
  pages     = {108973},
  publisher = {Elsevier BV},
  year      = {2020},
  doi       = {10.1016/j.jcp.2019.108973}
}

@article{fuhg2023deep,
  author    = {Jan Niklas Fuhg and Arnav Karmarkar and Teeratorn Kadeethum and Hongkyu Yoon and Nikolaos Bouklas},
  title     = {{Deep convolutional Ritz method: parametric PDE surrogates without labeled data}},
  journal   = {Applied Mathematics and Mechanics},
  volume    = {44},
  number    = {7},
  pages     = {1151--1174},
  publisher = {Springer Science and Business Media LLC},
  year      = {2023},
  doi       = {10.1007/s10483-023-2992-6}
}

@article{franco2023deep,
  author    = {Franco, Nicola Rares and Fresca, Stefania and Tombari, Filippo and Manzoni, Andrea},
  title     = {{Deep learning-based surrogate models for parametrized PDEs: Handling geometric variability through graph neural networks}},
  journal   = {Chaos: An Interdisciplinary Journal of Nonlinear Science},
  volume    = {33},
  number    = {12},
  publisher = {AIP Publishing},
  year      = {2023},
  doi       = {10.1063/5.0170101}
}

@misc{kleikamp2026datadriven,
  author    = {Kleikamp, Hendrik and Mlinarić, Petar and Rave, Stephan and Schindler, Felix},
  title     = {{Data-Driven Model Order Reduction with pyMOR}},
  publisher = {arXiv},
  year      = {2026},
  note      = {arXiv preprint arXiv:2608.00082},
  doi       = {10.48550/arXiv.2608.00082}
}

@article{wang2019nonintrusive,
  author    = {Wang, Qian and Hesthaven, Jan S. and Ray, Deep},
  title     = {{Non-intrusive reduced order modeling of unsteady flows using artificial neural networks with application to a combustion problem}},
  journal   = {Journal of Computational Physics},
  volume    = {384},
  pages     = {289--307},
  publisher = {Elsevier BV},
  year      = {2019},
  doi       = {10.1016/j.jcp.2019.01.031}
}

@article{yarotsky2017error,
  author    = {Yarotsky, Dmitry},
  title     = {{Error bounds for approximations with deep ReLU networks}},
  journal   = {Neural Networks},
  volume    = {94},
  pages     = {103--114},
  publisher = {Elsevier BV},
  year      = {2017},
  doi       = {10.1016/j.neunet.2017.07.002}
}

@article{guhring2019error,
  author    = {Gühring, Ingo and Kutyniok, Gitta and Petersen, Philipp},
  title     = {{Error bounds for approximations with deep ReLU neural networks in~$W^{s,p}$ norms}},
  journal   = {Analysis and Applications},
  volume    = {18},
  number    = {05},
  pages     = {803--859},
  publisher = {World Scientific Pub Co Pte Ltd},
  year      = {2019},
  doi       = {10.1142/S0219530519410021}
}

@article{kutyniok2021theoretical,
  author    = {Kutyniok, Gitta and Petersen, Philipp and Raslan, Mones and Schneider, Reinhold},
  title     = {{A Theoretical Analysis of Deep Neural Networks and Parametric PDEs}},
  journal   = {Constructive Approximation},
  volume    = {55},
  number    = {1},
  pages     = {73--125},
  publisher = {Springer Science and Business Media LLC},
  year      = {2021},
  doi       = {10.1007/s00365-021-09551-4}
}

@article{petersen2018optimal,
  author    = {Petersen, Philipp and Voigtlaender, Felix},
  title     = {{Optimal approximation of piecewise smooth functions using deep ReLU neural networks}},
  journal   = {Neural Networks},
  volume    = {108},
  pages     = {296--330},
  publisher = {Elsevier BV},
  year      = {2018},
  doi       = {10.1016/j.neunet.2018.08.019}
}

@article{lazar2016greedy,
  author    = {Lazar, Martin and Zuazua, Enrique},
  title     = {{Greedy controllability of finite dimensional linear systems}},
  journal   = {Automatica},
  volume    = {74},
  pages     = {327--340},
  publisher = {Elsevier BV},
  year      = {2016},
  doi       = {10.1016/j.automatica.2016.08.010}
}

\appendix
\section{Notation}\label{sec:notation}
{\small
\begin{longtable}{@{}p{0.24\linewidth}p{0.52\linewidth}p{0.18\linewidth}@{}}
\toprule
Symbol & Meaning & First use \\
\midrule
\endfirsthead
\toprule
Symbol & Meaning & First use \\
\midrule
\endhead
\bottomrule
\endfoot
\multicolumn{3}{@{}l}{\textbf{Optimal control problem}}\\[2pt]
$\mu\in\mathcal P$ & parameter, compact parameter set & \Cref{eq:descriptorSystem} \\
$N$ & dimension of the state space $\mathbb R^N$ (number of inner FE nodes on the finest level, $N=N_L$) & \Cref{sec:problemSetting} \\
$N_u$ & control dimension, $\widetilde B_\mu\in\mathbb R^{N\times N_u}$ & \Cref{eq:descriptorSystem} \\
$T$ & final time & \Cref{sec:problemSetting} \\
$t$, $t_j=j\Delta t$ & time, time grid points & \Cref{sec:MultilevelApproximation} \\
$E$, $V$ & SPD matrices defining the state and control inner products (mass matrices for FE discretizations) & \Cref{eq:descriptorSystem} \\
$\widetilde A_\mu$, $\widetilde B_\mu$ & system and control matrices of the descriptor system & \Cref{eq:descriptorSystem} \\
$A_\mu=E^{-1}\widetilde A_\mu$ & system matrix ($A$ when $\mu$ is suppressed) & \Cref{sec:problemSetting} \\
$B_\mu=E^{-1}\widetilde B_\mu$ & control matrix & \Cref{sec:problemSetting} \\
$\langle\cdot,\cdot\rangle_E$, $\|\cdot\|_E$, $\|\cdot\|_V$ & weighted inner product and norms; $\|\cdot\|_E$ also the induced operator norm & \Cref{sec:problemSetting} \\
$A_\mu^*$, $B_\mu^*$ & adjoints with respect to $\langle\cdot,\cdot\rangle_E$ and $\langle\cdot,\cdot\rangle_V$; $A_\mu^*=A_\mu$ by \Cref{ass:selfAdjointDissipative} & \Cref{sec:problemSetting} \\
$c_E$, $C_E$ & constants of the equivalence of $\|\cdot\|_E$ and $\|\cdot\|_2$ & \Cref{eq:normEquivalenceE} \\
$C_\mu=B_\mu B_\mu^*$ & control-to-state Gram matrix ($C$ when $\mu$ is suppressed) & \Cref{sec:problemSetting} \\
$x_\mu(t)$, $x_\mu^{\mathrm{opt}}(t)$ & state, optimal state & \Cref{sec:problemSetting} \\
$\varphi_\mu(t)$, $\varphi_\mu^{\mathrm{opt}}(t)$ & adjoint, optimal adjoint & \Cref{sec:problemSetting} \\
$u$, $u_\mu^{\mathrm{opt}}$ & control, optimal control & \Cref{sec:problemSetting} \\
$x_\mu^0$, $x_\mu^T$ & initial condition, target state & \Cref{sec:problemSetting} \\
$\alpha>0$ & weight of the terminal penalty & \Cref{sec:problemSetting} \\
$J_\mu$ & cost functional & \Cref{sec:problemSetting} \\
$\Lambda_\mu$ & controllability Gramian ($\Lambda$ when $\mu$ is suppressed) & \Cref{eq:lambdaDef} \\
$b_\mu=\alpha(e^{A_\mu T}x_\mu^0-x_\mu^T)$ & right-hand side of the final-time adjoint system & \Cref{eq:linearSys} \\
$p_\mu^{\mathrm{opt}}=\varphi_\mu^{\mathrm{opt}}(T)$ & optimal final-time adjoint (solution of \Cref{eq:linearSys}); $p^{\mathrm{opt}}$ also solution of the generic system in \Cref{thm:Richardson-general} & \Cref{sec:problemSetting} \\
$\mathcal M$, $C_{\mathcal M}$ & solution manifold of final-time adjoints, uniform bound on it & \Cref{sec:problemSetting} \\
$\mathcal N_{p^{\mathrm{opt}}}$ & network approximating $\mu\mapsto p_\mu^{\mathrm{opt}}$ & \Cref{sec:problemSetting,lem:nnFinalAdjoint,thm:nnAdjointUNet,thm:cnnHeatAdjoint} \\
\midrule
\multicolumn{3}{@{}l}{\textbf{Richardson iteration}}\\[2pt]
$G$, $b$, $p^*$ & generic SPD system matrix, right-hand side, solution & \Cref{thm:Richardson-general} \\
$\lambda_1\le\dots\le\lambda_N$ & eigenvalues of $G$ & \Cref{thm:Richardson-general} \\
$p^{(k)}$, $\widetilde p^{(k)}$ & exact and inexact Richardson iterates & \Cref{thm:Richardson-general}, \Cref{eq:inexactRichardson} \\
$\omega$, $\omega_{\mathrm{opt}}$ & step size, optimal step size & \Cref{thm:Richardson-general} \\
$q_\omega$, $q_{\omega_{\mathrm{opt}}}$, $q$ & contraction factors ($q\coloneqq q_{\omega_{\mathrm{opt}}}$) & \Cref{thm:Richardson-general} \\
$C_\Lambda$ & (uniform) upper bound on $\|\Lambda_\mu\|_E$ & \Cref{thm:Richardson} \\
$e^{(k)}$ & Richardson error & \Cref{sec:proof:thm:Richardson} \\
$k$ & number of Richardson iterations & \Cref{lem:nnFinalAdjoint} \\
$\mathcal N_b$, $\mathcal N_\Lambda$ & networks approximating $b_\mu$ and $p\mapsto\Lambda_\mu p$ & \Cref{eq:inexactRichardson} \\
$\delta_b$, $\delta_\Lambda$ & accuracies of $\mathcal N_b$, $\mathcal N_\Lambda$ & \Cref{thm:inexactRichardson} \\
\midrule
\multicolumn{3}{@{}l}{\textbf{Time discretization}}\\[2pt]
$a$, $\beta$ & $a=\|A\|_E=\|A^*\|_E$, $\beta=\|C\|_E$ (suprema over $\mu$ in \Cref{thm:nnAdjointUNet}) & \Cref{sec:MultilevelApproximation} \\
$K$, $\Delta t=T/K$ & number of time steps, step size; stability condition $\Delta t\,a\leq1$ & \Cref{eq:EulerIter,eq:EulerStability} \\
$\varphi_j$, $x_j$ & Euler adjoint and state iterates & \Cref{eq:EulerIter} \\
$\Lambda_K(p)$ & Euler approximation of $\Lambda p$ & \Cref{eq:EulerIter} \\
$F=I+\Delta tA$ & Euler propagator & \Cref{lem:EulerApprox} \\
$C_{\mathrm{Euler}}(K)=T\beta(5+3\log K)$ & Euler constant for the Gramian & \Cref{eq:definitionConstantEuler} \\
\midrule
\multicolumn{3}{@{}l}{\textbf{Multilevel discretization}}\\[2pt]
$d\in\mathbb N$, $\Omega=(0,1)^d$ & spatial dimension, domain & \Cref{sec:levelwiseProjectedEulerIteration} \\
$V_0\subset\dots\subset V_L$ & nested $P_1$ FE spaces & \Cref{sec:levelwiseProjectedEulerIteration} \\
$L$, $\ell$ & finest level, level index & \Cref{sec:levelwiseProjectedEulerIteration} \\
$h_\ell=2^{-\ell}h_0$ & mesh width on level $\ell$ & \Cref{sec:levelwiseProjectedEulerIteration} \\
$N_\ell=\dim V_\ell$ & number of DoFs on level $\ell$ & \Cref{sec:levelwiseProjectedEulerIteration} \\
$\mathcal T_\ell$ & Freudenthal--Kuhn triangulation of $\Omega$ on level $\ell$ & \Cref{sec:levelwiseProjectedEulerIteration} \\
$\eta_i^\ell$, $v_\ell$ & Lagrange basis functions on level $\ell$, FE function of $v\in\mathbb R^{N_\ell}$ & \Cref{sec:FEMProofs} \\
$P_\ell^m$, $P_\ell=P_\ell^L$ & prolongation (interpolation) from level $\ell$ to $m$ & \Cref{sec:levelwiseProjectedEulerIteration} \\
$E_\ell=P_\ell^\top EP_\ell$, $\|\cdot\|_{E_\ell}$ & level inner product matrix and norm & \Cref{sec:levelwiseProjectedEulerIteration} \\
$R_\ell^m$, $R_\ell=R_\ell^L$ & restriction $E_\ell^{-1}(P_\ell^m)^\top E_m$, adjoint of $P_\ell^m$ ($M_\ell^{-1}(P_\ell^m)^\top M_m$ for FE) & \Cref{sec:levelwiseProjectedEulerIteration} \\
$Q_\ell^m=P_\ell^mR_\ell^m$, $Q_\ell$ & $E$-orthogonal projection onto the range of $P_\ell^m$ ($L^2$-projection for FE) & \Cref{sec:levelwiseProjectedEulerIteration} \\
$A_\ell$, $A_\ell^*$, $C_\ell$ & Galerkin operators $R_\ell AP_\ell$, $R_\ell A^*P_\ell$, $R_\ell CP_\ell$ & \Cref{sec:levelwiseProjectedEulerIteration} \\
$Z_\ell=A_\ell^{-1}R_\ell A$, $Q_\ell^A=P_\ell Z_\ell$ & energy (Ritz) projection to level $\ell$, its prolongation & \Cref{sec:levelwiseProjectedEulerIteration} \\
$k_n$, $\Phi_n$, $\mathcal N_n$ & levels, one-step maps and their approximations of the unforced iteration & \Cref{def:levelwiseUnforced} \\
$\overline y_n$, $\widetilde y_0$ & levelwise iterates without forcing, (perturbed) initial value & \Cref{def:levelwiseUnforced} \\
$\eta(\cdot,\cdot)$ & projection error quantity & \Cref{eq:levelwiseProjectionQuantity} \\
$\delta_{\mathrm{act}}$, $\delta_{\mathrm{tr}}$ & accuracy of the action of the level operators per unit time, additional accuracy of the transfer at level changes & \Cref{eq:levelwiseStepErrorUnforced,eq:levelwiseActionError} \\
$\ell_0\le\dots\le\ell_K=L$ & level sequence of the Gramian iteration & \Cref{def:levelwiseProjectedEuler} \\
$\Phi_j^\varphi$, $\Phi_j^x$, $\mathcal N_{\varphi,j}$, $\mathcal N_{x,j}$ & one-step maps of the adjoint and state iteration and their approximations & \Cref{def:levelwiseProjectedEuler} \\
$\overline\varphi_j$, $\overline x_j$ & levelwise Euler iterates & \Cref{def:levelwiseProjectedEuler,def:levelwiseProjectedEulerRHS} \\
$\overline\Lambda_K^{\mathrm{lev}}(p)$ & levelwise approximation of $\Lambda p$ & \Cref{def:levelwiseProjectedEuler} \\
$\eta_\varphi$, $\eta_x$, $\eta_{x^0}$ & projection error quantities of the adjoint, state and right-hand side iterations & \Cref{eq:levelwiseAdjointProjection,eq:levelwiseStateProjection,eq:levelwiseStateProjectionRHS} \\
$m_j=\ell_{K-j}$ & reversed level sequence for the right-hand side & \Cref{sec:levelwiseProjectedEulerIterationRHS} \\
$x^0$, $\widetilde x^0$ & generic initial value and its approximation & \Cref{def:levelwiseProjectedEulerRHS} \\
\midrule
\multicolumn{3}{@{}l}{\textbf{Neural networks}}\\[2pt]
$W(\mathcal N)$ & number of scalar parameters of $\mathcal N$ & \Cref{sec:NN} \\
$\varepsilon$ & target accuracy & \Cref{lem:nnFinalAdjoint} \\
$\mathcal N_{A_\ell}$, $\mathcal N_{A_\ell^*}$, $\mathcal N_{C_\ell}$ & level-action networks (arguments $(\mu,v)$) & \Cref{thm:nnAdjointUNet} \\
$\mathcal N_{R_\ell^m}$ & restriction networks & \Cref{thm:nnAdjointUNet} \\
$\mathcal N_{x^0}$, $\mathcal N_{x^T}$ & networks approximating $x_\mu^0$ and $x_\mu^T$ & \Cref{thm:nnAdjointUNet} \\
$C_{x^0}$, $\rho$ & uniform bound on $\|x_\mu^0\|_E$, radius $2C_{\mathcal M}+1$ of the Richardson iterates & \Cref{thm:nnAdjointUNet} \\
$\delta$, $R_{\mathrm{in}}$, $C_\delta$ & tolerance of the assumed networks, radius of their approximation domain, constant in the condition on $\delta$ & \Cref{thm:nnAdjointUNet} \\
$c_\varepsilon$, $K_\varepsilon$ & auxiliary constant, minimal number of time steps & \Cref{thm:nnAdjointUNet} \\
$\eta_K$ & uniform bound on the projection error quantities for $\|p\|_E\leq1$ & \Cref{thm:nnAdjointUNet} \\
$W_{\max}$, $W_P$ & maximal parameter count of the assumed networks, parameters of a prolongation layer & \Cref{thm:nnAdjointUNet} \\
$C_W$, $C_W'$ & constants in the parameter bounds & \Cref{thm:nnAdjointUNet}, \Cref{thm:cnnHeatAdjoint} \\
$\sigma$ & activation function & \Cref{thm:cnnHeatAdjoint} \\
$\operatorname{spec}(M)$ & spectrum of a matrix & \Cref{thm:cnnHeatAdjoint} \\
\midrule
\multicolumn{3}{@{}l}{\textbf{Heat equation}}\\[2pt]
$\kappa_\mu$, $\bfkappa_\mu$ & diffusion coefficient, its nodal image & \Cref{sec:applicationHeatEquation} \\
$\kappa_{\min}$, $\kappa_{\max}$, $\kappa_{\mathrm{Lip}}$ & uniform ellipticity and Lipschitz bounds & \Cref{eq:uniformEllipticity} \\
$M_\ell$, $\mathcal{K}_{\mu,\ell}$ & mass and stiffness matrices on level $\ell$, $\mathcal K_{\mu,\ell}=P_\ell^\top\mathcal K_{\mu,L}P_\ell$ & \Cref{sec:applicationHeatEquation} \\
$A_{\mu,\ell}=-M_\ell^{-1}\mathcal{K}_{\mu,\ell}$ & Galerkin system matrix on level $\ell$ ($A_\mu=A_{\mu,L}$) & \Cref{sec:applicationHeatEquation} \\
$\gamma$ & control weight, $C_\mu=\gamma I$ & \Cref{sec:applicationHeatEquation} \\
$C_R$ & constant of the Ritz approximation & \Cref{lem:ritzApproximation} \\
$a_\kappa$, $\mathcal R_k$ & bilinear form of the elliptic operator, Ritz projection onto $V_k$ & \Cref{sec:proof:lem:ritzApproximation} \\
$\varepsilon_h$, $C_h$ & tolerance of the level selection, logarithmic factor & \Cref{eq:heatLevelSelection,eq:defCh} \\
$C_{\mathrm{data}}$ & bound on $\|x_\mu^0\|_E+\|x_\mu^T\|_E$ & \Cref{thm:cnnHeatAdjoint} \\
$\widehat V_L$ & finite element space on the grid including boundary nodes & \Cref{thm:cnnHeatAdjoint} \\
$C_{\mathrm{proj}}$, $\overline C_h$ & uniform bound on the prefactors in \Cref{eq:heatProjectionBounds}, upper bound on $C_h$ for $\varepsilon_h\leq1$ & proof of \Cref{thm:cnnHeatAdjoint} \\
$M$, $h$, $D$ & mass matrix on a single uniform mesh, its mesh size, its diagonal & \Cref{lem:massMatrixRichardson} \\
\end{longtable}
}
\section{Proofs of \Cref{sec:Richardson}}\label{sec:RichardsonProofs}

\subsection{Proof of \Cref{thm:Richardson-general}}\label{sec:proof:thm:Richardson-general}
The proof makes use of Banach's fixed point theorem~\cite{banach1922operations}:
First, we observe that the linear system~$Gp=b$ can equivalently be written as fixed point problem for the operator~$T\colon\mathbb{R}^N\to\mathbb{R}^N$ defined for~$p\in\mathbb{R}^N$ as~$T(p)\coloneqq (I-\omega G)p+\omega b$, i.e.~$p^{\mathrm{opt}}\in\mathbb{R}^N$ fulfills~$Gp^{\mathrm{opt}}=b$ if and only if~$T(p^{\mathrm{opt}})=p^{\mathrm{opt}}$.
The Richardson iteration
\begin{align*}
    p^{(k+1)}
    =
    p^{(k)}
    +
    \omega
    \left(
    b-Gp^{(k)}
    \right)
    = T(p^{(k)})
    \qquad\text{for }k\in\mathbb{N}_0,
\end{align*}
starting from the initial guess~$p^{(0)}\in\mathbb{R}^N$, corresponds to the fixed point iteration for the operator~$T$.
By the fixed point theorem, this iteration converges if~$T$ is a contraction.
In order to show this, observe that~$I-\omega G$ is self-adjoint with respect to~$\langle\cdot,\cdot\rangle$ with eigenvalues~$1-\omega\lambda_i$ for~$i=1,\ldots,N$.
By the spectral theorem in the inner product space~$(\mathbb{R}^N,\langle\cdot,\cdot\rangle)$, the induced operator norm satisfies~$\lVert I-\omega G\rVert=\max\limits_{i=1,\ldots,N}|1-\omega\lambda_i|$ and~$T$ is a contraction if~$q_\omega=\max\limits_{i=1,\ldots,N}|1-\omega\lambda_i|<1$.
This is equivalent to~$0<\omega\lambda_i<2$ for every~$i=1,\ldots,N$ and since all eigenvalues are positive, this holds exactly if~$0<\omega<2/\lambda_i$ for~$i=1,\ldots,N$.
Due to the ordering of the eigenvalues, this condition is fulfilled if~$0<\omega<2/\lambda_N$.
Moreover, we can simplify the contraction constant to~$q_\omega=\max\left\{\left|1-\omega \lambda_1\right|,\left|1-\omega \lambda_N\right|\right\}<1$ and the contraction constant is smallest for the optimal step size~$\omega_\mathrm{opt}$ that fulfills~$1-\omega_\mathrm{opt}\lambda_1=\omega_\mathrm{opt}\lambda_N-1$.
This results in~$\omega_\mathrm{opt}=\frac{2}{\lambda_1+\lambda_N}$ and the contraction constant is then given by
\begin{align*}
    q_{\omega_\mathrm{opt}} = 1-\omega_\mathrm{opt}\lambda_1 = \frac{\lambda_N-\lambda_1}{\lambda_N+\lambda_1}.
\end{align*}
By the contraction property and the assumption that~$p^{\mathrm{opt}}$ is the fixed point of~$T$, this results for~$k\geq 1$ in the estimate
\begin{align*}
    \lVert p^{(k)}-p^{\mathrm{opt}}\rVert = \lVert T(p^{(k-1)})-T(p^{\mathrm{opt}})\rVert \leq q_\omega \lVert p^{(k-1)}-p^{\mathrm{opt}}\rVert.
\end{align*}
Iterating this estimate~$k$ times gives the desired result.

\subsection{Proof of \Cref{thm:Richardson}}\label{sec:proof:thm:Richardson}
We set~$G\coloneqq I+\alpha\Lambda$.
Since~$\Lambda$ is self-adjoint and positive semidefinite with respect to~$\langle\cdot,\cdot\rangle_E$, $\alpha>0$ and~$\left\|\Lambda\right\|_E\leq C_\Lambda$, the matrix~$G$ is self-adjoint with respect to~$\langle\cdot,\cdot\rangle_E$ and
\begin{align*}
    \left\|v\right\|_E^2 \leq
    \langle Gv,v\rangle_E
    \leq
    (1+\alpha C_\Lambda)\|v\|_E^2.
\end{align*}
Hence, the spectrum of~$G$ is contained in~$[1,1+\alpha C_\Lambda]$.
Define~$e^{(k)}\coloneqq p^{(k)}-p^{\mathrm{opt}}$.
Since~$Gp^{\mathrm{opt}}=b$, the Richardson iteration yields
\begin{align*}
    e^{(k+1)}
    =
    p^{(k)}
    + \omega\left(b-\left(I+\alpha\Lambda\right)p^{(k)}\right)
    - p^{\mathrm{opt}}
    =
    \left(I-\omega G\right)e^{(k)}.
\end{align*}
Because~$G$ is self-adjoint with respect to~$\langle\cdot,\cdot\rangle_E$, the spectral theorem gives
\begin{align}\label{eq:estimateNormIdentityMinusG}
    \left\|I-\omega G\right\|_E
    &\leq
    \max_{\lambda\in[1,1+\alpha C_\Lambda]}
    |1-\omega\lambda|
    =
    \max\left\{
    |1-\omega|,
    \left|1-\omega(1+\alpha C_\Lambda)\right|
    \right\}
    =
    q_\omega.
\end{align}
In contrast to the proof of~\Cref{thm:Richardson-general} in~\Cref{sec:proof:thm:Richardson-general} we only get an upper bound here on the norm of~$I-\omega G$ instead of equality.
The condition~$0<\omega<\frac{2}{1+\alpha C_\Lambda}$ implies $q_\omega<1$.
Therefore,
\begin{align*}
    \left\|e^{(k)}\right\|_E
    \leq
    q_\omega^k
    \left\|e^{(0)}\right\|_E.
\end{align*}
The optimal constant step size~$\omega_\mathrm{opt}$ is obtained by balancing the endpoint values, that is
\begin{align*}
    1-\omega_\mathrm{opt}
    =
    -\left(1-\omega_\mathrm{opt}(1+\alpha C_\Lambda)\right).
\end{align*}
This gives
\begin{align*}
    \omega_{\mathrm{opt}}
    =
    \frac{2}{2+\alpha C_\Lambda}
    \qquad\text{and}\qquad
    q_{\omega_{\mathrm{opt}}}
    =
    \frac{\alpha C_\Lambda}{\alpha C_\Lambda+2}.
\end{align*}

\subsection{Proof of \Cref{thm:inexactRichardson}}\label{sec:proof:thm:inexactRichardson}
Set~$G\coloneqq I+\alpha\Lambda$ and define the error~$e^{(k)}\coloneqq\widetilde p^{(k)}-p^{\mathrm{opt}}$.
Since~$Gp^{\mathrm{opt}}=b$, the inexact Richardson iteration gives, by adding and subtracting~$\omega G e^{(k)} = \omega (\widetilde p^{(k)} + \alpha\Lambda\widetilde p^{(k)} - b)$, the relation
\begin{align*}
    e^{(k+1)}
    &=
    \left(I-\omega G\right)e^{(k)}
    +
    \omega\left(\mathcal{N}_b-b\right)
    -
    \omega \alpha\left(
    \mathcal{N}_{\Lambda}
    \left(
    \widetilde p^{(k)}
    \right)
    -
    \Lambda\widetilde p^{(k)}\right).
\end{align*}
According to the approximation assumption in~\Cref{thm:inexactRichardson} we have~$\left\|\mathcal{N}_b-b\right\|_E\leq\delta_b$ and~$\left\|\mathcal{N}_{\Lambda}\left(\widetilde p^{(k)}\right)-\Lambda\widetilde p^{(k)}\right\|_E\leq\delta_\Lambda$.
By~\Cref{eq:estimateNormIdentityMinusG} there further holds~$\left\|I-\omega G\right\|_E\leq q_\omega$.
It follows that
\begin{align*}
    \left\|e^{(k+1)}\right\|_E
    &\leq
    q_\omega
    \left\|e^{(k)}\right\|_E
    +
    \omega
    \left(
    \delta_b
    +
    \alpha\delta_{\Lambda}
    \right).
\end{align*}
Iterating this estimate gives
\begin{align*}
    \left\|e^{(k)}\right\|_E
    \leq
    q_\omega^k
    \left\|e^{(0)}\right\|_E
    +
    \omega
    \sum_{j=0}^{k-1}q_\omega^j
    \left(
    \delta_b
    +
    \alpha\delta_{\Lambda}
    \right)
    =
    q_\omega^k
    \left\|e^{(0)}\right\|_E
    +
    \omega
    \frac{1-q_\omega^k}{1-q_\omega}
    \left(
    \delta_b
    +
    \alpha\delta_{\Lambda}
    \right).
\end{align*}
The second estimate follows from~$1-q_\omega^k\leq 1$ and the formula for partial sums of the geometric series.
\par
For the optimal step size we further have
\begin{align*}
    1-q_{\omega_\mathrm{opt}}
    =
    \frac{2}{\alpha C_\Lambda+2}
    =
    \omega_{\mathrm{opt}},
\end{align*}
which finishes the proof of the result.
\section{Derivations related to the finite element method}\label{sec:FEMProofs}
Throughout this section, $\mathcal T_0,\ldots,\mathcal T_L$ are the Freudenthal--Kuhn triangulations of~$\Omega=(0,1)^d$ from~\Cref{sec:levelwiseProjectedEulerIteration}, $V_0\subset\cdots\subset V_L$ the corresponding~$P_1$ spaces, and~$\eta_i^\ell$ for~$i=1,\ldots,N_\ell$ the Lagrange basis functions of~$V_\ell$ associated with the interior vertices~$x_i^\ell$ of~$\mathcal T_\ell$.
For~$v\in\mathbb R^{N_\ell}$, we denote by~$v_\ell\coloneqq\sum_{i=1}^{N_\ell}v_i\eta_i^\ell\in V_\ell$ the corresponding finite element function, and by~$M_\ell\in\mathbb R^{N_\ell\times N_\ell}$, $(M_\ell)_{ik}=\int_\Omega\eta_i^\ell\eta_k^\ell\,dx$, the mass matrix on level~$\ell$, such that~$\|v_\ell\|_{L^2(\Omega)}^2=v^\top M_\ell v$.

\begin{lemma}[Properties of the transfer operators]\label{lem:transferOperatorProperties}
    Let~$E\in\mathbb R^{N_L\times N_L}$ be symmetric positive definite, let~$E_\ell$, $R_\ell^m$ and~$Q_\ell^m$ be defined as in~\Cref{sec:levelwiseProjectedEulerIteration}, and let~$0\leq\ell\leq m\leq n\leq L$.
    Then the following statements hold:
    \begin{enumerate}
        \item[(a)] $P_\ell^n=P_m^nP_\ell^m$, $E_\ell=(P_\ell^m)^\top E_mP_\ell^m$ and~$R_\ell^n=R_\ell^mR_m^n$.
        \item[(b)] $\|P_\ell^mv\|_{E_m}=\|v\|_{E_\ell}$ for all~$v\in\mathbb R^{N_\ell}$, $R_\ell^mP_\ell^m=I$, and~$Q_\ell^m$ is the~$\langle\cdot,\cdot\rangle_{E_m}$-orthogonal projection onto the range of~$P_\ell^m$.
        In particular, $\|R_\ell^mw\|_{E_\ell}\leq\|w\|_{E_m}$ for all~$w\in\mathbb R^{N_m}$.
        \item[(c)] For every~$O\in\mathbb R^{N_L\times N_L}$, we have~$\|R_\ell OP_\ell\|_{E_\ell}\leq\|O\|_E$ and~$\langle R_\ell OP_\ell v,w\rangle_{E_\ell}=\langle OP_\ell v,P_\ell w\rangle_E$ for all~$v,w\in\mathbb R^{N_\ell}$.
        In particular, if~$O$ is self-adjoint and negative semidefinite (negative definite) with respect to~$\langle\cdot,\cdot\rangle_E$, then~$R_\ell OP_\ell$ is self-adjoint and negative semidefinite (negative definite) with respect to~$\langle\cdot,\cdot\rangle_{E_\ell}$.
        \item[(d)] If~$E=h_L^{-d}M_L$, then~$E_\ell=h_L^{-d}M_\ell$, $\|v\|_{E_\ell}=h_L^{-d/2}\|v_\ell\|_{L^2(\Omega)}$ for all~$v\in\mathbb R^{N_\ell}$, and~$R_\ell^m=M_\ell^{-1}(P_\ell^m)^\top M_m$.
        Moreover, $(Q_\ell w)_L=\Pi_\ell w_L$ for all~$w\in\mathbb R^{N_L}$, where~$\Pi_\ell\colon V_L\to V_\ell$ denotes the~$L^2$-orthogonal projection.
        \item[(e)] $(d+2)^{-1/2}h_\ell^{d/2}\|v\|_2\leq\|v_\ell\|_{L^2(\Omega)}\leq h_\ell^{d/2}\|v\|_2$ for all~$v\in\mathbb R^{N_\ell}$.
    \end{enumerate}
\end{lemma}

\begin{proof}
    (a) Since~$V_\ell\subset V_m$, interpolating~$v_\ell\in V_\ell$ on~$\mathcal T_m$ reproduces~$v_\ell$, i.e.~$P_\ell^m$ is the coefficient representation of the embedding~$V_\ell\hookrightarrow V_m$.
    The composition of the embeddings~$V_\ell\hookrightarrow V_m\hookrightarrow V_n$ gives~$P_\ell^n=P_m^nP_\ell^m$.
    In particular, $P_\ell=P_mP_\ell^m$, and hence~$E_\ell=(P_\ell^m)^\top P_m^\top EP_mP_\ell^m=(P_\ell^m)^\top E_mP_\ell^m$.
    Using this identity for the levels~$\ell,m$ and~$m,n$, we obtain
    \begin{align*}
        R_\ell^mR_m^n
        =
        E_\ell^{-1}(P_\ell^m)^\top E_mE_m^{-1}(P_m^n)^\top E_n
        =
        E_\ell^{-1}(P_m^nP_\ell^m)^\top E_n
        =
        R_\ell^n.
    \end{align*}
    \par
    (b) By~(a), $\|P_\ell^mv\|_{E_m}^2=v^\top(P_\ell^m)^\top E_mP_\ell^mv=v^\top E_\ell v=\|v\|_{E_\ell}^2$ and~$R_\ell^mP_\ell^m=E_\ell^{-1}(P_\ell^m)^\top E_mP_\ell^m=I$.
    Consequently, $(Q_\ell^m)^2=P_\ell^m(R_\ell^mP_\ell^m)R_\ell^m=Q_\ell^m$, and~$E_mQ_\ell^m=E_mP_\ell^mE_\ell^{-1}(P_\ell^m)^\top E_m$ is symmetric since~$E_\ell$ is symmetric, i.e.~$Q_\ell^m$ is self-adjoint with respect to~$\langle\cdot,\cdot\rangle_{E_m}$.
    Thus, $Q_\ell^m$ is the~$\langle\cdot,\cdot\rangle_{E_m}$-orthogonal projection onto its range~$\operatorname{ran}(Q_\ell^m)$.
    We now observe that~$\operatorname{ran}(Q_\ell^m)=\operatorname{ran}(P_\ell^mR_\ell^m)\subseteq\operatorname{ran}(P_\ell^m)$ by definition and since~$Q_\ell^mP_\ell^m=P_\ell^m$ also~$\operatorname{ran}(P_\ell^m)\subseteq\operatorname{ran}(Q_\ell^m)$.
    Therefore, the range of~$Q_\ell^m$ coincides with the range of~$P_\ell^m$.
    Finally, $\|R_\ell^mw\|_{E_\ell}=\|P_\ell^mR_\ell^mw\|_{E_m}=\|Q_\ell^mw\|_{E_m}\leq\|w\|_{E_m}$ for all~$w\in\mathbb{R}^{N_m}$ since~$Q_\ell^m$ is a projector.
    \par
    (c) By~(b) with~$m=L$, we have~$\|R_\ell OP_\ell v\|_{E_\ell}\leq\|OP_\ell v\|_E\leq\|O\|_E\|P_\ell v\|_E=\|O\|_E\|v\|_{E_\ell}$.
    Moreover, there holds
    \begin{align*}
        \langle R_\ell OP_\ell v,w\rangle_{E_\ell}=v^\top P_\ell^\top O^\top R_\ell^\top E_\ell w=v^\top P_\ell^\top O^\top EP_\ell w=\langle OP_\ell v,P_\ell w\rangle_E,
    \end{align*}
    where we used that~$R_\ell^\top=EP_\ell E_\ell^{-1}$.
    If~$O$ is self-adjoint with respect to~$\langle\cdot,\cdot\rangle_E$, the right-hand side is symmetric in~$v$ and~$w$, and for~$w=v$ it is nonpositive if~$O$ is negative semidefinite, and negative for~$v\neq0$ if~$O$ is negative definite, since~$P_\ell$ is injective.
    \par
    (d) Since~$P_\ell$ represents the embedding~$V_\ell\hookrightarrow V_L$, we have~$v^\top P_\ell^\top M_LP_\ell w=\int_\Omega v_\ell w_\ell\,dx=v^\top M_\ell w$ for all~$v,w\in\mathbb R^{N_\ell}$, i.e.~$P_\ell^\top M_LP_\ell=M_\ell$ and therefore~$E_\ell=h_L^{-d}M_\ell$.
    This gives~$\|v\|_{E_\ell}^2=h_L^{-d}v^\top M_\ell v=h_L^{-d}\|v_\ell\|_{L^2(\Omega)}^2$ as well as~$R_\ell^m=(h_L^{-d}M_\ell)^{-1}(P_\ell^m)^\top h_L^{-d}M_m=M_\ell^{-1}(P_\ell^m)^\top M_m$.
    Since~$\langle v,w\rangle_E=h_L^{-d}\int_\Omega v_Lw_L\,dx$ for~$v,w\in\mathbb R^{N_L}$ and the range of~$P_\ell$ represents~$V_\ell$, the~$\langle\cdot,\cdot\rangle_E$-orthogonal projection~$Q_\ell$ from~(b) represents the~$L^2$-orthogonal projection onto~$V_\ell$.
    \par
    (e) We have~$\|v_\ell\|_{L^2(\Omega)}^2=v^\top M_\ell v$, and the spectrum of~$M_\ell$ is contained in~$[h_\ell^d/(d+2),h_\ell^d]$ as shown in the proof of~\Cref{lem:massMatrixRichardson}.
\end{proof}
\section{Proofs of \Cref{sec:MultilevelApproximation}}\label{sec:MultilevelProofs}
Throughout this section, $\|\cdot\|_E$ and~$\|\cdot\|_{E_\ell}$ denote the norms from~\Cref{sec:problemSetting,sec:levelwiseProjectedEulerIteration} and their induced operator norms.

\subsection{Proof of \Cref{lem:EulerApprox}}\label{sec:proof:lem:EulerApprox}
Since~$A$ is self-adjoint and negative definite with respect to~$\langle\cdot,\cdot\rangle_E$, there is an $E$-orthonormal basis of eigenvectors of~$A$ with eigenvalues~$-\lambda_1,\ldots,-\lambda_N$, where~$0<\lambda_i\leq a$ for~$i=1,\ldots,N$.
Let~$S$ be the matrix with these eigenvectors as columns, so that~$S^\top ES=I$ and~$A=SDS^{-1}$ with~$D\coloneqq\operatorname{diag}(-\lambda_1,\ldots,-\lambda_N)$.
For a function~$f\colon(-\infty,0)\to\mathbb{R}$, we define~$f(A)\coloneqq S\operatorname{diag}(f(-\lambda_1),\ldots,f(-\lambda_N))S^{-1}$.
Since~$A^k=SD^kS^{-1}$, this coincides with the usual definition for polynomials and for the matrix exponential, which will be used below.
Since~$Ef(A)=ESf(D)S^\top E$ is symmetric and~$\|Sy\|_E=\|y\|_2$ for all~$y\in\mathbb{R}^N$, the matrix~$f(A)$ is self-adjoint with respect to~$\langle\cdot,\cdot\rangle_E$ and~$\|f(A)\|_E=\max_i|f(-\lambda_i)|$.
By~\Cref{eq:EulerStability}, we have~$x_i\coloneqq\Delta t\lambda_i\in(0,1]$.
\par
Thus, $\|F^n\|_E=\max_i(1-x_i)^n\leq1$ for all~$n\in\mathbb{N}_0$ and~$\|e^{sA}\|_E=\max_ie^{-s\lambda_i}\leq1$ for all~$s\geq 0$.
\par
For~\Cref{eq:EulerPowerError}, let~$x\in(0,1]$, $\hat a\coloneqq e^{-x}$ and~$\hat b\coloneqq1-x$.
By convexity of the exponential, $0\leq\hat b\leq\hat a\leq1$, and hence
\begin{align*}
    0
    \leq
    \hat a^n-\hat b^n
    =
    (\hat a-\hat b)\sum_{k=0}^{n-1}\hat a^{n-1-k}\hat b^k
    \leq
    n\,\hat a^{n-1}(\hat a-\hat b).
\end{align*}
By Taylor's theorem, $e^{-x}=1-x+\frac{x^2}{2}e^{-\xi}$ for some~$\xi\in(0,x)$, hence~$\hat a-\hat b=e^{-x}-1+x\leq x^2/2$.
Inserting this and~$\hat a^{n-1}=e^{-(n-1)x}$ into the previous estimate gives~$0\leq e^{-nx}-(1-x)^n\leq\frac n2x^2e^{-(n-1)x}$.
For~$n\geq2$, the function~$x\mapsto x^2e^{-(n-1)x}$ attains its maximum on~$[0,\infty)$ at~$x=2/(n-1)$ with value~$4/(e^2(n-1)^2)$, and since~$n\leq2(n-1)$,
\begin{align*}
    0
    \leq
    e^{-nx}-(1-x)^n
    \leq
    \frac{2n}{e^2(n-1)^2}
    \leq
    \frac{8}{e^2n}.
\end{align*}
For~$n=1$, the bound~$x^2/2\leq1/2\leq8/e^2$ gives the same estimate.
Since~$e^{n\Delta tA}-F^n=f(A)$ with~$f(z)\coloneqq e^{n\Delta tz}-(1+\Delta tz)^n$ and~$f(-\lambda_i)=e^{-nx_i}-(1-x_i)^n$, applying this estimate with~$x=x_i$ for all~$i$ yields
\begin{align*}
    \left\|e^{n\Delta tA}-F^n\right\|_E
    =
    \max_i\left|e^{-nx_i}-(1-x_i)^n\right|
    \leq
    \frac{8}{e^2n},
\end{align*}
which is~\Cref{eq:EulerPowerError}.
\par
For~\Cref{eq:discreteSmoothing}, we use~$0\leq1-x_i\leq e^{-x_i}$ and obtain
\begin{align*}
    \|AF^n\|_E
    =
    \max_i\lambda_i(1-\Delta t\lambda_i)^n
    \leq
    \sup_{\lambda>0}\lambda e^{-n\Delta t\lambda}
    =
    \frac{1}{e\,n\Delta t},
    \qquad
    \|A^2F^n\|_E
    \leq
    \sup_{\lambda>0}\lambda^2e^{-n\Delta t\lambda}
    =
    \frac{4}{e^2(n\Delta t)^2}.
\end{align*}

\subsection{Proof of \Cref{thm:EulerLambda}}\label{sec:proof:thm:EulerLambda}
Since~$A^*=A$, substituting~$s\mapsto T-s$ in~\Cref{eq:lambdaDef} gives
\begin{align*}
    \Lambda
    =
    \int_0^T e^{sA}Ce^{sA}\,ds.
\end{align*}
We now set~$F\coloneqq I+\Delta tA$ and obtain~$\varphi_j=F^{K-j}p$ and~$x_{j+1}=Fx_j-\Delta tC\varphi_j$, which yield~$x_K=-\Delta t\sum_{j=0}^{K-1}F^{K-1-j}CF^{K-j}p$ by unrolling~\Cref{eq:EulerIter}.
This results in
\begin{align*}
    \Lambda_K
    =
    \Delta t\sum_{j=0}^{K-1}F^{K-1-j}CF^{K-j}
    =
    \Delta t\sum_{m=0}^{K-1}F^{m}CF^{m+1}.
\end{align*}
For~$s\in[m\Delta t,(m+1)\Delta t]$, we split
\begin{align*}
    e^{sA}Ce^{sA}-F^mCF^{m+1}
    =
    (e^{sA}-F^m)Ce^{sA}
    +F^mC(e^{sA}-F^{m+1}).
\end{align*}
Since~$\|C\|_E=\beta$ and~$\|e^{sA}\|_E,\|F^m\|_E\leq1$ by~\Cref{lem:EulerApprox}, this implies
\begin{align}\label{eq:EulerIntegrandSplit}
    \left\|e^{sA}Ce^{sA}-F^mCF^{m+1}\right\|_E
    \leq
    \beta\left(\|e^{sA}-F^m\|_E+\|e^{sA}-F^{m+1}\|_E\right).
\end{align}
For~$m=0$, the two differences are~$e^{sA}-I$ and~$e^{sA}-F$.
In the eigenvalue representation from the proof of~\Cref{lem:EulerApprox}, they have the eigenvalues~$e^{-s\lambda_i}-1$ and~$e^{-s\lambda_i}-(1-\Delta t\lambda_i)$, respectively, which are differences of two numbers in~$[0,1]$ since~$\Delta t\lambda_i\leq1$.
Hence both differences have norm at most one, and the right-hand side of~\Cref{eq:EulerIntegrandSplit} is at most~$2\beta$.
For~$m\geq1$, we use the eigenvalue representation from the proof of~\Cref{lem:EulerApprox}.
With~$1-e^{-y}\leq y$ for~$y\geq0$ and~$\sup_{y\geq0}ye^{-y}=1/e$, we obtain (using~$s-m\Delta t\leq\Delta t$) for every~$\lambda>0$ the estimate
\begin{align*}
    \left|e^{-s\lambda}-e^{-m\Delta t\lambda}\right|
    =
    e^{-m\Delta t\lambda}\left(1-e^{-(s-m\Delta t)\lambda}\right)
    \leq
    e^{-m\Delta t\lambda}\Delta t\lambda
    \leq
    \frac{1}{em},
\end{align*}
and analogously~$|e^{-s\lambda}-e^{-(m+1)\Delta t\lambda}|\leq e^{-s\lambda}\Delta t\lambda\leq1/(em)$.
Together with~\Cref{eq:EulerPowerError}, this gives
\begin{align*}
    \|e^{sA}-F^m\|_E
    \leq
    \frac{1}{em}+\frac{8}{e^2m}
    \qquad\text{and}\qquad
    \|e^{sA}-F^{m+1}\|_E
    \leq
    \frac{1}{em}+\frac{8}{e^2(m+1)}
    \leq
    \frac{1}{em}+\frac{8}{e^2m}.
\end{align*}
Inserting this into~\Cref{eq:EulerIntegrandSplit} gives~$\|e^{sA}Ce^{sA}-F^mCF^{m+1}\|_E\leq2(e^{-1}+8e^{-2})\beta/m\leq3\beta/m$.
Integrating over the subintervals of length~$\Delta t$ and using~$\sum_{m=1}^{K-1}m^{-1}\leq1+\log K$ yields
\begin{align*}
    \|\Lambda p-\Lambda_K(p)\|_E
    &\leq
    \sum\limits_{m=0}^{K-1}\int\limits_{m\Delta t}^{(m+1)\Delta t}\|e^{sA}Ce^{sA}-F^mCF^{m+1}\|_E\,ds\ \|p\|_E \\
    &\leq
    \Delta t\beta\Bigl(2+3\sum\limits_{m=1}^{K-1}\frac1m\Bigr)\|p\|_E
    \leq
    \frac{T\beta(5+3\log K)}{K}\|p\|_E.
\end{align*}

\subsection{Proof of \Cref{lem:ritzProperties}}\label{sec:proof:lem:ritzProperties}
(a) By definition, $A_\ell Z_\ell=A_\ell A_\ell^{-1}R_\ell A=R_\ell A$ and~$Z_\ell P_\ell=A_\ell^{-1}R_\ell AP_\ell=I$.
Since~$P_L=R_L=I$, we have~$A_L=A$ and therefore~$Z_L=I$ and~$Q_L^A=Q_L=I$.
\par
(b) Since~$Q_m^A$ is the orthogonal projection onto the range of~$P_m$ with respect to the energy inner product, and the range of~$P_\ell=P_m P_\ell^m$ is contained in the range of~$P_m$, we have~$Q_\ell^AQ_m^A=Q_\ell^A$.
Moreover, $R_\ell P_m=R_\ell^m R_m P_m=R_\ell^m$ by~\Cref{eq:levelwiseTransferComposition,eq:reducedOperatorBound}, and hence~$P_\ell R_\ell^m Z_m=P_\ell R_\ell P_m Z_m=Q_\ell Q_m^A$.
Finally, $P_m P_\ell^m Z_\ell=P_\ell Z_\ell=Q_\ell^A$.
\par
(c) By~\Cref{eq:levelwiseTransferStability}, $Q_\ell$ is the~$\langle\cdot,\cdot\rangle_E$-orthogonal projection onto the range of~$P_\ell$, which contains~$Q_\ell^Aw$.
Hence, we have~$\|(I-Q_\ell)w\|_E\leq\|w-Q_\ell^Aw\|_E$.
The second estimate follows from~$(Q_\ell-Q_\ell^A)w=(I-Q_\ell^A)w-(I-Q_\ell)w$ and by the triangle inequality together with the previous estimate we obtain
\begin{align*}
    \|(Q_\ell-Q_\ell^A)w\|_E \leq \|(I-Q_\ell^A)w\|_E+\|(I-Q_\ell)w\|_E \leq 2\|(I-Q_\ell^A)w\|_E.
\end{align*}

\subsection{Proof of \Cref{thm:levelwiseUnforced}}\label{sec:proof:thm:levelwiseUnforced}
Let~$e_n\coloneqq\overline y_n-Z_{k_n}y_n\in\mathbb{R}^{N_{k_n}}$.
Since~$k_0=L$ and~$Z_L=I$ by~\Cref{lem:ritzProperties}(a), we have~$\|e_0\|_{E_L}=\|\widetilde y_0-y_0\|_E$.
Fix~$n\in\{0,\ldots,K-1\}$ and set~$m\coloneqq k_n$ and~$\ell\coloneqq k_{n+1}\leq m$.
Using~$A_m Z_m=R_m A$ (see~\Cref{lem:ritzProperties}(a)) and~$\Delta tAy_n=y_{n+1}-y_n$, we obtain
\begin{align*}
    (I+\Delta tA_m)\overline y_n
    =
    (I+\Delta tA_m)e_n+Z_m y_n+\Delta tR_m Ay_n
    =
    (I+\Delta tA_m)e_n+Z_m y_n+R_m(y_{n+1}-y_n).
\end{align*}
Applying~$R_\ell^m$, using~$R_\ell^m R_m=R_\ell$, and subtracting~$Z_\ell y_{n+1}=Z_\ell y_n+Z_\ell(y_{n+1}-y_n)$ yields
\begin{align*}
    e_{n+1}
    =
    R_\ell^m(I+\Delta tA_m)e_n
    +(R_\ell-Z_\ell)(y_{n+1}-y_n)
    +(R_\ell^m Z_m-Z_\ell)y_n
    +\bigl(\mathcal{N}_n(\overline y_n)-\Phi_n\overline y_n\bigr).
\end{align*}
We bound the four terms separately.
First, observe that~$\|R_\ell^m(I+\Delta tA_m)e_n\|_{E_\ell}\leq\|e_n\|_{E_m}$ by~\Cref{eq:levelwiseTransferStability} and since~$\|I+\Delta tA_m\|_{E_m}\leq1$.
Second, since~$P_\ell$ is an isometry (see~\Cref{eq:levelwiseTransferStability} with~$\ell=L$) and~$P_\ell(R_\ell-Z_\ell)=Q_\ell-Q_\ell^A$, we have
\begin{align*}
    \|(R_\ell-Z_\ell)(y_{n+1}-y_n)\|_{E_\ell}
    =
    \|(Q_\ell-Q_\ell^A)(y_{n+1}-y_n)\|_E.
\end{align*}
Third, by~\Cref{lem:ritzProperties}(b), there holds~$P_\ell(R_\ell^m Z_m-Z_\ell)=Q_\ell Q_m^A-Q_\ell^A=(Q_\ell-Q_\ell^A)Q_m^A$.
This vanishes if~$\ell=m$, since~$Q_m Q_m^A=Q_m^A$.
Otherwise, \Cref{lem:ritzProperties}(b) and~(c) give
\begin{align*}
    \|(R_\ell^m Z_m-Z_\ell)y_n\|_{E_\ell}
    \leq
    2\|(I-Q_\ell^A)Q_m^Ay_n\|_E
    =
    2\|(Q_m^A-Q_\ell^A)y_n\|_E.
\end{align*}
Fourth, the last term is bounded by~$\Delta t\,\delta_{\mathrm{act}}$, plus~$\delta_{\mathrm{tr}}$ if~$\ell\neq m$, according to~\Cref{eq:levelwiseStepErrorUnforced}.
Combining the four estimates, we obtain~$\|e_{n+1}\|_{E_\ell}\leq\|e_n\|_{E_m}+d_n$ with
\begin{align*}
    d_n
    \coloneqq
    \Delta t\,\delta_{\mathrm{act}}
    +\|(Q_\ell-Q_\ell^A)(y_{n+1}-y_n)\|_E
    +\begin{cases}
        0 & \text{if }\ell=m,\\
        \delta_{\mathrm{tr}}+2\|(Q_m^A-Q_\ell^A)y_n\|_E & \text{otherwise}.
    \end{cases}
\end{align*}
Since~$d_n\geq0$, induction over~$n$ gives~$\|e_n\|_{E_{k_n}}\leq\|e_0\|_{E_L}+\sum_{i=0}^{K-1}d_i$ for all~$n=0,\ldots,K$.
Using~$K\Delta t=T$ and that the levels~$k_n$ are non-increasing, so that there are at most~$L$ level changes, yields
\begin{align*}
    \max_{0\leq n\leq K}\|e_n\|_{E_{k_n}}
    &\leq
    \|\widetilde y_0-y_0\|_E
    +T\delta_{\mathrm{act}}
    +L\delta_{\mathrm{tr}}
    +\sum_{n=0}^{K-1}\|(Q_{k_{n+1}}-Q_{k_{n+1}}^A)(y_{n+1}-y_n)\|_E
    \\
    &\quad+2\sum_{\substack{n=0\\k_{n+1}\neq k_n}}^{K-1}\|(Q_{k_n}^A-Q_{k_{n+1}}^A)y_n\|_E.
\end{align*}
Finally, we observe that~$P_{k_n}\overline y_n-y_n=P_{k_n}e_n-(I-Q_{k_n}^A)y_n$ and~$\|P_{k_n}e_n\|_E=\|e_n\|_{E_{k_n}}$ (see~\Cref{eq:boundsProjectionRestrictionToFinestLevel}), which proves~\Cref{eq:levelwiseUnforcedError}.

\subsection{Proof of \Cref{eq:boundGramianApplicationEulerVsLevelwise}}\label{sec:proof:eq:boundGramianApplicationEulerVsLevelwise}
Several of the steps of this proof are similar to the proof of~\Cref{thm:levelwiseUnforced} in~\Cref{sec:proof:thm:levelwiseUnforced} and we therefore leave out some of the details here.
\par
Let~$e_j\coloneqq\overline x_j-Z_{\ell_j}x_j\in\mathbb{R}^{N_{\ell_j}}$, such that~$e_0=0$ since~$\overline x_0=x_0=0$.
Fix~$j\in\{0,\ldots,K-1\}$ and set~$\ell\coloneqq\ell_j$ and~$m\coloneqq\ell_{j+1}\geq\ell$.
Using~$A_\ell Z_\ell=R_\ell A$ and~$\Delta tR_\ell Ax_j=R_\ell(x_{j+1}-x_j)+\Delta tR_\ell C\varphi_j$, we obtain
\begin{align*}
    (I+\Delta tA_\ell)\overline x_j-\Delta tC_\ell\overline\varphi_j
    &=
    (I+\Delta tA_\ell)e_j+Z_\ell x_j+R_\ell(x_{j+1}-x_j)+\Delta tR_\ell C\varphi_j-\Delta tR_\ell CP_\ell\overline\varphi_j\\
    &=
    (I+\Delta tA_\ell)e_j+Z_\ell x_{j+1}+(R_\ell-Z_\ell)(x_{j+1}-x_j)+\Delta tR_\ell C(\varphi_j-P_\ell\overline\varphi_j).
\end{align*}
Applying~$P_\ell^m$ and subtracting~$Z_mx_{j+1}$ yields
\begin{align*}
    e_{j+1}
    &=
    P_\ell^m(I+\Delta tA_\ell)e_j
    +P_\ell^m(R_\ell-Z_\ell)(x_{j+1}-x_j)
    +(P_\ell^mZ_\ell-Z_m)x_{j+1}\\
    &\qquad
    +\Delta tP_\ell^mR_\ell C(\varphi_j-P_\ell\overline\varphi_j)
    +\bigl(\mathcal{N}_{x,j}(\overline x_j,\overline\varphi_j)-\Phi_j^x(\overline x_j,\overline\varphi_j)\bigr).
\end{align*}
Since~$P_\ell^m$ and~$P_m$ are isometries, $\|I+\Delta tA_\ell\|_{E_\ell}\leq1$, $P_\ell(R_\ell-Z_\ell)=Q_\ell-Q_\ell^A$, $P_mP_\ell^mZ_\ell=Q_\ell^A$ and~$P_mZ_m=Q_m^A$ by~\Cref{lem:ritzProperties}, as well as~$\|R_\ell\|\leq1$ by~\Cref{eq:boundsProjectionRestrictionToFinestLevel} and~\Cref{eq:levelwiseActionError}, we obtain
\begin{align*}
    \|e_{j+1}\|_{E_m}
    \leq
    \|e_j\|_{E_\ell}
    +\|(Q_\ell-Q_\ell^A)(x_{j+1}-x_j)\|_E
    +\|(Q_\ell^A-Q_m^A)x_{j+1}\|_E
    +\Delta t\beta\|\varphi_j-P_\ell\overline\varphi_j\|_E
    +\Delta t\,\delta_{\mathrm{act}},
\end{align*}
where the third term vanishes if~$\ell=m$.
Summing over~$j$ and using~$e_0=0$, $Z_{\ell_K}=Z_L=I$ and~$K\Delta t=T$ gives~\Cref{eq:boundGramianApplicationEulerVsLevelwise} by means of a similar induction as in~\Cref{sec:proof:thm:levelwiseUnforced}.
\section{Proofs of \Cref{sec:applicationHeatEquation}}\label{sec:heatProofs}
\subsection{Proof of \Cref{lem:ritzApproximation}}\label{sec:proof:lem:ritzApproximation}
We fix~$\mu$ and denote by~$a_\kappa(v,w)\coloneqq\int_\Omega\kappa_\mu\nabla v\cdot\nabla w\,dx$ the bilinear form of the elliptic operator, which is symmetric and coercive on~$H_0^1(\Omega)$ by~\Cref{eq:uniformEllipticity}.
For~$k=0,\ldots,L$, let~$\mathcal R_k\colon H_0^1(\Omega)\to V_k$ denote the Ritz projection, that is~$a_\kappa(\mathcal R_ku,v)=a_\kappa(u,v)$ for all~$u\in H_0^1(\Omega)$ and~$v\in V_k$.
\par
For~$v,w\in\mathbb R^{N_L}$, we have~$-\langle Av,w\rangle_E=h_L^{-d}v^\top\mathcal K_{\mu,L}w=h_L^{-d}a_\kappa(v_L,w_L)$.
Since~$Q_\ell^A$ is the orthogonal projection onto the range of~$P_\ell$ with respect to this inner product, see~\Cref{sec:levelwiseProjectedEulerIteration}, and the range of~$P_\ell$ represents~$V_\ell$, we obtain~$(Q_\ell^Aw)_L=\mathcal R_\ell w_L$.
Hence, by~\Cref{lem:transferOperatorProperties}(d),
\begin{align*}
    \|(I-Q_\ell^A)w\|_E
    =
    h_L^{-d/2}\|w_L-\mathcal R_\ell w_L\|_{L^2(\Omega)}.
\end{align*}
Let~$f\coloneqq-(Aw)_L\in V_L$.
Since~$-Aw=M_L^{-1}\mathcal K_{\mu,L}w$, we have~$(f,v_L)_{L^2(\Omega)}=v^\top\mathcal K_{\mu,L}w=a_\kappa(w_L,v_L)$ for all~$v\in\mathbb R^{N_L}$, and~$\|f\|_{L^2(\Omega)}=h_L^{d/2}\|Aw\|_E$.
Let~$u\in H_0^1(\Omega)$ be the solution of~$a_\kappa(u,v)=(f,v)_{L^2(\Omega)}$ for all~$v\in H_0^1(\Omega)$.
Then~$a_\kappa(u-w_L,v)=0$ for all~$v\in V_L$, i.e.~$w_L=\mathcal R_Lu$, and since~$V_\ell\subset V_L$, also~$\mathcal R_\ell w_L=\mathcal R_\ell u$.
Consequently, using the triangle inequality we obtain
\begin{align*}
    \|w_L-\mathcal R_\ell w_L\|_{L^2(\Omega)}
    \leq
    \|\mathcal R_Lu-u\|_{L^2(\Omega)}
    +\|u-\mathcal R_\ell u\|_{L^2(\Omega)}.
\end{align*}
Since~$\Omega$ is convex and~$\kappa_\mu$ is Lipschitz continuous, the solution~$u$ belongs to~$H^2(\Omega)$ with~$\|u\|_{H^2(\Omega)}\leq C_{\mathrm{reg}}\|f\|_{L^2(\Omega)}$, where~$C_{\mathrm{reg}}$ depends only on~$d$, $\kappa_{\min}$, $\kappa_{\max}$ and~$\kappa_{\mathrm{Lip}}$, see~\cite[Thm.~B.1]{schmitz2025dynamical}.
The~Aubin--Nitsche duality argument, applied to the symmetric bilinear form~$a_\kappa$ with the same regularity estimate for the dual problem, gives~$\|u-\mathcal R_ku\|_{L^2(\Omega)}\leq C_{\mathrm{AN}}h_k^2\|u\|_{H^2(\Omega)}$ for~$k\in\{\ell,L\}$, see for instance~\cite[Chapter~II,\S7]{braess2007finite}.
Here, $C_{\mathrm{AN}}$ depends only on~$\kappa_{\min}$, $\kappa_{\max}$, $C_{\mathrm{reg}}$, $d$, and the shape regularity of the triangulations, which depends only on~$d$ for the~Freudenthal--Kuhn triangulations.
Using~$h_L\leq h_\ell$, we conclude
\begin{align*}
    \|(I-Q_\ell^A)w\|_E
    \leq
    h_L^{-d/2}\,2C_{\mathrm{AN}}C_{\mathrm{reg}}h_\ell^2\|f\|_{L^2(\Omega)}
    =
    2C_{\mathrm{AN}}C_{\mathrm{reg}}h_\ell^2\|Aw\|_E,
\end{align*}
i.e.~the assertion holds with~$C_R\coloneqq2C_{\mathrm{AN}}C_{\mathrm{reg}}$.

\subsection{Proof of \Cref{eq:heatStateRepresentation}}\label{sec:proof:eq:heatStateRepresentation}
We omit~$\mu$ and recall~$F=I+\Delta tA$, $C=\gamma I$ and~$\varphi_j=F^{K-j}p$ from~\Cref{eq:EulerIter}, using~$A^*=A$.
We first show by induction that
\begin{align*}
    x_j
    =
    -\Delta t\gamma F^{K-j+1}\sum_{s=0}^{j-1}F^{2s}p
    \qquad\text{for }
    j=0,\ldots,K.
\end{align*}
For~$j=0$, both sides vanish.
If the identity holds for some~$0\leq j\leq K-1$, then
\begin{align*}
    x_{j+1}
    =
    Fx_j-\Delta t\gamma\varphi_j
    =
    -\Delta t\gamma F^{K-j}\Bigl(\sum_{s=1}^{j}F^{2s}+I\Bigr)p
    =
    -\Delta t\gamma F^{K-(j+1)+1}\sum_{s=0}^{j}F^{2s}p.
\end{align*}
Since the spectrum of~$F$ is contained in~$[0,1)$, the operator~$I+F$ is invertible, and~$(I-F)(I+F)\sum_{s=0}^{j-1}F^{2s}=I-F^{2j}$ yields
\begin{align*}
    (I-F)\sum_{s=0}^{j-1}F^{2s}
    =
    (I-F^{2j})(I+F)^{-1}.
\end{align*}
With~$\Delta tA=-(I-F)$ and since all operators involved are functions of~$A$ and therefore commute, we obtain
\begin{align*}
    Ax_j
    =
    \gamma F^{K-j+1}(I-F)\sum_{s=0}^{j-1}F^{2s}p
    =
    \gamma F^{K-j+1}(I-F^{2j})(I+F)^{-1}p.
\end{align*}
Finally, this yields
\begin{align*}
    Ax_j-C\varphi_j
    =
    \gamma F^{K-j}\bigl(F(I-F^{2j})-(I+F)\bigr)(I+F)^{-1}p
    =
    -\gamma F^{K-j}(I+F^{2j+1})(I+F)^{-1}p,
\end{align*}
which proves~\Cref{eq:heatStateRepresentation}.

\subsection{Proof of \Cref{lem:massMatrixRichardson}}\label{sec:proof:lem:massMatrixRichardson}

For the spectrum of the diagonally preconditioned mass matrix, it has been shown in~\cite{wathen1987realistic,miller1992mass} that
\begin{align*}
    \operatorname{spec}\left(D^{-1/2}MD^{-1/2}\right) \subseteq \left[\frac{1}{2},1+\frac{d}{2}\right],
\end{align*}
where~$D=\operatorname{diag}(M)$.
For the considered triangulation, every interior vertex belongs to exactly~$(d+1)!$ simplices, each of volume~$h^d/d!$.
It is further well-known that every diagonal entry of the local mass matrix~$M_\tau$ associated to a simplex~$\tau$ of the triangulation is given as~$\frac{2|\tau|}{(d+1)(d+2)}$.
Summing the local contributions over all simplices gives therefore for any diagonal entry~$M_{ii}$ of the mass matrix that
\begin{align*}
    M_{ii} = (d+1)!\frac{2|\tau|}{(d+1)(d+2)} = d!\frac{2h^d}{(d+2)d!} = \frac{2h^d}{d+2}.
\end{align*}
Hence, we have that~$D=\frac{2h^d}{d+2}I$, where~$I\in\mathbb{R}^{N\times N}$ denotes the~$N\times N$ identity matrix.
This implies in particular that~$D^{-1/2}MD^{-1/2}=\frac{d+2}{2h^d}M$ and therefore
\begin{align*}
    \operatorname{spec}\left(M\right) = \operatorname{spec}\left(\frac{2h^d}{d+2}D^{-1/2}MD^{-1/2}\right) \subseteq \left[\frac{h^d}{d+2},h^d\right].
\end{align*}
We choose the Richardson parameter~$\omega$ according to the optimal parameter for this enclosing spectral interval, namely
\begin{align*}
    \omega = \frac{2}{\frac{h^d}{d+2}+h^d} = \frac{2d+4}{h^d(d+3)}.
\end{align*}
Since~$M$ is symmetric positive definite, the error propagation matrix satisfies
\begin{align*}
    \left\|I-\omega M\right\|_2 = \max_{\lambda\in\operatorname{spec}(M)}|1-\omega\lambda| \leq \frac{h^d-h^d/(d+2)}{h^d+h^d/(d+2)} = \frac{d+1}{d+3}.
\end{align*}
The asserted convergence estimate follows.
For~$M=M_\ell$, we have~$E_\ell=h_L^{-d}M_\ell$ by~\Cref{lem:transferOperatorProperties}(d). Since~$M_\ell$ commutes with~$E_\ell^{1/2}$, we obtain
\begin{align*}
    \|I-\omega M_\ell\|_{E_\ell}
    &=\|E_\ell^{1/2}(I-\omega M_\ell)E_\ell^{-1/2}\|_2
    =\|I-\omega M_\ell\|_2
    \leq\frac{d+1}{d+3}.
\end{align*}

\end{document}